\documentclass[11pt]{amsart}
\usepackage[margin=1in]{geometry}
\usepackage{amssymb,amsmath,txfonts,mathrsfs,mathtools,titletoc, tikz, stmaryrd}
\usepackage{subcaption}
\usepackage{color}
\usepackage{xcolor} 
\usepackage{graphicx}
\usepackage{float}
\usepackage{appendix}
\usepackage{hyperref}

\usepackage[alphabetic,nobysame]{amsrefs}
\newtheorem{theorem}{Theorem}[section]
\newtheorem{prop}[theorem]{Proposition}
\newtheorem{lemma}[theorem]{Lemma}
\newtheorem{remark}[theorem]{Remark}

\newtheorem{question}[theorem]{Question}

\newtheorem{definition}[theorem]{Definition}
\newtheorem{cor}[theorem]{Corollary}

\numberwithin{equation}{section}

\begin{document}
	
	\title[Rigidity and Quantitative Stability for a Partially Overdetermined CMC Problem ]{Rigidity and Quantitative Stability for a Partially Overdetermined CMC Problem}
	\author{Weiying Li}
	
	\address{Weiying Li\\ Department of Mathematical Sciences\\Tsinghua University, Beijing\\P. R. China}
	\email{wy-li24@mails.tsinghua.edu.cn}

	\date{\today}
	\date{\today}
	
	\begin{abstract}
		In this paper, we prove  Serrin-type and Alexandrov-type rigidity results for a partially overdetermined constant mean curvature (CMC) problem in a half-space, characterizing capillary spherical caps on a hyperplane  and capillary CMC graphs in a right wedge. We also prove the existence of classical solutions and global gradient Hölder estimates for a mixed-boundary CMC equation on domains with suitable geometric conditions.  On such domains, we establish quantitative stability results for the overdetermined problem and for hypersurfaces with almost constant mean curvature and contact angle. Moreover, we get Hausdorff estimates comparing CMC graphs with the corresponding model spherical caps.
	\end{abstract}

	\maketitle
	
	\titlecontents{section}[0em]{}{\hspace{.5em}}{}{\titlerule*[1pc]{.}\contentspage}
	\titlecontents{subsection}[1.5em]{}{\hspace{.5em}}{}{\titlerule*[1pc]{.}\contentspage}
	\tableofcontents

	\section{Introduction}\label{Introduction}
		The celebrated soap bubble theorem of Alexandrov \cite{Alex58,Alex62}, proved by the method of moving planes, establishes a remarkable connection between the mean curvature and the shape of a closed hypersurface.
		\begin{theorem}\label{intro:alexandrov}
			Every smooth,  connected, embedded closed hypersurface  in $\mathbb R^{n+1}$ with constant mean curvature is a round sphere.
		\end{theorem}
	
		In analogy with the results for embedded closed hypersurfaces, it's natural to ask the following question in the presence of a boundary.
	\begin{question}\label{intro:question}
		Let $M\subseteq\mathbb R^{n+1}$ be a smooth, compact, connected, embedded hypersurface with boundary $\partial M$ lying on a prescribed supporting hypersurface $S\subseteq\mathbb R^{n+1}$. Under what geometric conditions must $M$ be a portion of an $n$-dimensional sphere?
	\end{question}
In 1805, Thomas Young \cite{You05} first introduced the notion of mean curvature and the boundary contact angle condition of capillarity.  The variational formulation of capillary phenomena is described by the following variational problem (see \cite{RS97}), which goes back to Gauss \cite{Gau30}; see also Finn's monograph \cite{Fin86}.
	\begin{definition}\label{intro:capillary}
		Let $M$ be a smooth, compact, embedded hypersurface with boundary on a smooth supporting hypersurface $S$, and suppose that $M$, together with a portion of $S$, bounds a region $E$ on one side of $S$. For a prescribed angle $\vartheta\in(0,\pi)$, define the capillary energy by
		\[
		\mathcal E_{\vartheta}(M)=\mathcal H^n(M)-\cos\vartheta\,\mathcal H^n(\bar E\cap S).
		\]
		A capillary CMC hypersurface is a critical point of $\mathcal E_{\vartheta}$ under volume-preserving variations for which the boundary is free to move on $S$.
	\end{definition}
	Equivalently, a capillary hypersurface is a constant mean curvature hypersurface with boundary which intersects the support hypersurface $S$ at a constant angle $\theta$. In what follows, we use the term \emph{capillary hypersurface} for a hypersurface satisfying the constant contact angle condition.
	
	The Alexandrov-type theorem for capillary CMC hypersurfaces in a half-space was established by Wente \cite{Wen80}.  McCuan \cite{McC97} studied embedded annular CMC surfaces spanning the two faces of a wedge in $\mathbb R^3$. Park \cite{Par05} proved that every embedded ring-type capillary CMC spanner in a wedge is a portion of a sphere. L\'opez \cite{Lop14} studied compact free boundary CMC hypersurfaces in a wedge. Pyo \cite{Pyo19} established corresponding free boundary rigidity results in wedges in space forms. The general capillary case for compact embedded hypersurfaces intersecting the edge of a classical wedge was treated by Jia, Wang, Xia and Zhang \cite{JWXZ25}.  Ma, Ma and Yang \cite{MMY24} investigate anisotropic capillary hypersurfaces within a wedge in Euclidean space. 
	
	In this work, we revisit the rigidity problem for capillary CMC hypersurfaces in a right wedge from the viewpoint of elliptic partial differential equations. We focus on hypersurfaces that admit a graphical representation. In this setting, the geometric boundary conditions can be expressed in terms of the boundary data of a quasilinear elliptic equation. Although such a rigidity result has been covered by the geometric classification in \cite{JWXZ25}, the graphical formulation gives a different approach based on the equation itself. 
	
	Let $n\ge2,\ \mathbb{R}^n_+=\{x=(x',x_n)\in\mathbb{R}^n|x_n>0\}$.  Let $\Omega\subset\mathbb{R}^n_+$ be a bounded connected domain with piecewise smooth boundary.
	\begin{align}
		&\partial\Omega=\bar\Sigma\cup\bar T,\  \bar\Sigma=\overline{\partial\Omega\cap\mathbb{R}^n_+},\ \bar T=\partial\Omega\cap\partial\mathbb{R}^n_+.\nonumber\\
		&\Sigma\cap T=\emptyset,\ \bar{\Sigma}\pitchfork\bar{T},\  \Gamma:=\bar\Sigma\cap \bar T=\partial\Sigma=\partial T.\nonumber
	\end{align}     
	 \(\bar\Sigma\) is a compact, smoothly embedded
	hypersurface with boundary, \(T\) is a bounded smooth domain
	in \(\partial\mathbb R^n_+\).    $\Gamma$ is a compact, smooth \((n-2)\)-dimensional submanifold.
	
	For a function $u:\bar{\Omega}\rightarrow\mathbb{R}$, 
	consider the mixed boundary value problem in $\Omega$:
	\begin{align}\label{CMC equ}
		\left\{\begin{array}{rl}
		&\mathrm{div}(\frac{Du}{\sqrt{1+|Du|^2}})=nH\ \text{in}\ \Omega,\\
		&u=0\ \text{on}\ \bar\Sigma,\\
		&\frac{D u}{\sqrt{1+|Du|^2}}\cdot\eta=\beta\ \text{on}\ \bar T.
		\end{array}\right.
	\end{align}
	Here $H>0$ is a constant, $\eta=-e_n$ is the exterior unit normal vector of $\bar T$, and $\beta\in(-1,1)$ is a constant. A function $u\in C^2(\bar\Omega\setminus\Gamma)\cap C^1(\bar\Omega)$ that satisfies (\ref{CMC equ}) is called a classical solution of (\ref{CMC equ}).
	
	Define the space
	\begin{align}
		W^{1,1}_\Sigma(\Omega):=\{\varphi\in W^{1,1}(\Omega)|\mathrm{Tr}\varphi=0,\ \mathcal{H}^{n-1}\text{-a.e.\ on}\  \Sigma\}.\nonumber
	\end{align}
	Here $\mathrm{Tr}:W^{1,1}(\Omega)\rightarrow L^1(\partial\Omega,\mathcal{H}^{n-1})$ is the trace operator; see \cite[Theorem 4.6]{EG}.
	\begin{definition}\label{weak solution}
		We say that $u\in W^{1,1}_\Sigma(\Omega)$ is a weak solution of (\ref{CMC equ}) if for any $\varphi\in W^{1,1}_\Sigma(\Omega)$, there holds
		\begin{align}\label{weak solution identity}
			\int_\Omega\frac{D u}{\sqrt{1+|Du|^2}}\cdot D\varphi dx+nH\int_\Omega\varphi dx-\beta \int_{T}\mathrm{Tr}\varphi d\mathcal{H}^{n-1}=0.
		\end{align}
	\end{definition}
	
We now explain the geometric meaning of (\ref{CMC equ}). Denote the graph
$	M_u=\{(x,u(x))|x\in\Omega\}\subset\mathbb{R}^{n+1}.$
The upward unit normal vector of $M_u$ is $N=\frac{(-Du,1)}{\sqrt{1+|Du|^2}}$.
	If $u$ is a solution to (\ref{CMC equ}), then $M_u$ is a CMC hypersurface supported on $\bar{P}_1\cup\bar{P}_2$, where $P_1=\partial\mathbb{R}^n_+\times\mathbb{R}$ and $P_2=\mathbb{R}^n_+\times\{0\}$. The oblique boundary condition on $T$ prescribes  that $M_u$ intersects $P_1$ at the constant angle $\arccos(-\beta)$.
	\begin{figure}[htbp]
		\centering
		\includegraphics[width=.58\textwidth]{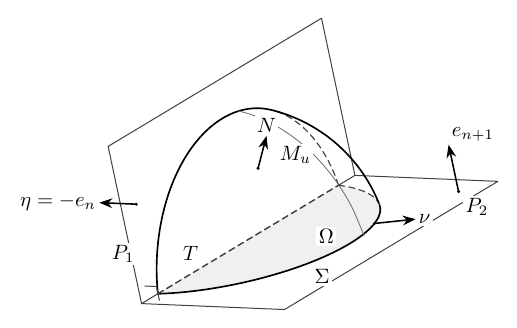}
		\caption{CMC graph on a right wedge.}\label{intro:wedge}
	\end{figure}
	
	If we further require that the graph meet $P_2$ at a constant angle along the boundary over $\bar\Sigma$, we obtain an additional boundary condition. Denote $\nu$ to be the exterior unit normal vector of $\bar\Sigma$. Indeed, the homogeneous Dirichlet condition implies that $Du=D_\nu u\cdot\nu$ on $\bar\Sigma$. Setting
	\[
	V=\frac{Du}{\sqrt{1+|Du|^2}},\qquad q=V\cdot\nu\quad\text{on }\bar\Sigma,
	\]
	we have
	\[
	\langle N,e_{n+1}\rangle=\frac{1}{\sqrt{1+|Du|^2}}=\sqrt{1-q^2}\quad\text{on }\bar\Sigma.
	\]
	The angle between $M_u$ and $P_2$ is constant precisely when $|q|$ is constant; this is equivalent to requiring that
	\begin{equation}\label{overdetermined condition}
		\frac{Du}{\sqrt{1+|Du|^2}}\cdot\nu=\gamma\quad\text{on }\bar\Sigma,
	\end{equation}
	where $\gamma\in(-1,1)$ is a constant. 
	
		The  mixed boundary value problem (\ref{CMC equ})  with the condition (\ref{overdetermined condition}) is called a partially overdetermined problem. In 1971, Serrin \cite{Ser71} proposed the overdetermined boundary value problem for the Laplace equation in a bounded domain $\Omega\subset\mathbb{R}^n$:
	\begin{align}\label{Laplace}
		\left\{\begin{array}{rl}
			&\Delta u=1\ \text{in}\ \Omega,\\
			&u=0\ \text{on}\ \partial\Omega,\\
			&D_{\vec{n}}u=\beta\ \text{on}\ \partial\Omega.
		\end{array}\right.
	\end{align}
	for some $\beta\in\mathbb{R}$. Applying Alexandrov's moving plane method, he proved that (\ref{Laplace}) admits a  solution if and only if $\partial\Omega$ is a round sphere; besides, the solution is radial. Shortly afterwards, Weinberger \cite{Wei71} gave an integral proof for the Poisson equation. 
	
	A closely related integral approach to Alexandrov's theorem via the Laplace equation was developed by Reilly \cite[Theorem~5]{Rei77} and  Ros \cite{Ros87}. In this sense, prescribing the mean curvature of the zero level hypersurface provides an Alexandrov-type counterpart of the additional Neumann condition in Serrin's problem; see also the survey \cite{Mag17}.
	
	For the partially overdetermined problem, Guo and Xia \cite{GX19} characterized spherical caps meeting the boundary of a ball. Pacella and Tralli \cite{PT20} established rigidity for the mixed Dirichlet--Neumann torsion problem in convex cones. Jia, Lu, Xia and Zhang \cite{JLXZ24} proved a rigidity result for the torsion problem in the half-space.

	 Concerning developments in overdetermined problems for geometric quasilinear equations,  Serrin \cite{Ser71} also proved the rigidity result for the classical capillary overdetermined problem. Cui \cite{Cui22} proved that a domain with connected boundary admitting a positive solution of the overdetermined minimal surface equation must be a half-plane or the exterior of a disk, corresponding respectively to a half-plane graph or a portion of a vertical catenoid. Lian and Sicbaldi \cite{LS25} obtained the half-plane rigidity results of the general capillary overdetermined problem for $\Omega\subset\mathbb{R}^2$ with unbounded boundary under suitable structural and boundedness assumptions. Chen-Deng-Xie-Yin \cite{CDXY} established the rigidity  results for the overdetermined CMC problem with $\Omega\subset\mathbb{R}^n$ in the Minkowski space. Recently, Lai \cite{Lai26} studied the maximal surface equation, proving rigidity for exterior domains with connected boundary and for certain unbounded planar domains.
	 
	 In our work, we study both the Serrin-type rigidity and the Alexandrov-type rigidity results for the Euclidean CMC equation with mixed Dirichlet and capillary boundary conditions via the integral identity method of \cite{JLXZ24}. Our first result is the Serrin-type rigidity:
	 \begin{theorem}\label{S rigidity}
		If the mixed boundary problem (\ref{CMC equ}) together with 
		\begin{align}
			\frac{D u}{\sqrt{1+|Du|^2}}\cdot\nu=\gamma\ \text{on}\ \Sigma\nonumber
		\end{align}
		admits a solution $u\in  C^2(\bar{\Omega}\backslash\Gamma)\cap C^1(\bar{\Omega})\cap W^{2,2}(\Omega)\cap W^{2,1}(T)$ with $u\le 0$ and a constant $\gamma\in(-1,1)$, then the following hold:
		
		(1)  $\gamma=\frac{nH|\Omega|-\beta|T|}{|\Sigma|}\in(0,1)$.
		
		(2) $u=\frac{\sqrt{1-\gamma^2}}{H}-\frac{\sqrt{1-H^2|x-z|^2}}{H}$, where $z=(z',\frac{\beta}{H})$ for some $z'\in\mathbb{R}^{n-1} $.
		
		(3) $\Omega=B^n_z\big(\frac{\gamma}{H}\big)\cap \mathbb{R}^n_+$,  $\Sigma=\partial B^n_z\big(\frac{\gamma}{H}\big)\cap \mathbb{R}^n_+$.
		
		(4) The contact angle of $\Sigma$ with the plane $\partial\mathbb{R}^n_+$ is a constant $\theta\in(0,\pi)$ characterized by  $\cos\theta=-\frac{\beta}{\gamma}$.
		
		(5) The graph $M_u$ is a spherical cap in a right wedge, that is $$M_u=\partial B^{n+1}_{\bar{z}}\big(\frac{1}{H}\big)\cap\big\{(x_1,...,x_n,x_{n+1})\in\mathbb{R}^{n+1}|x_n>0,x_{n+1}<0\big\},$$ where $\bar{z}=(z',\frac{\beta}{H},\frac{\sqrt{1-\gamma^2}}{H})\in\mathbb{R}^{n+1}$.
		
	\end{theorem}
	
	For the study of Alexandrov-type rigidity, we should assume that $\beta\in(-1,\min\{1,\frac{nH|\Omega|}{|T|}\})$, which enables us to define the reference geometric quantities.
	
Recall that we have denoted  $q=\frac{D_\nu u}{\sqrt{1+|Du|^2}}$ on $\Sigma$. For any constant $\beta\in(-1,\min\{1,\frac{nH|\Omega|}{|T|}\})$, define
	\begin{align}
		&\bar{q}_\beta=\frac{1}{|\Sigma|}\int_\Sigma qd\mathcal{H}^{n-1}=\frac{nH|\Omega|-\beta|T|}{|\Sigma|}.\nonumber\\
		&H_\beta=\frac{H}{\bar{q}_\beta}=\frac{H|\Sigma|}{nH|\Omega|-\beta|T|}.\nonumber\\
		&	\theta_\beta=	\left\{\begin{array}{rl}
			&\arctan(-\frac{(n-1)H|T|}{|\Gamma|\beta}),\ -1<\beta<0\\
			&\arctan(-\frac{(n-1)H|T|}{|\Gamma|\beta})+\pi,\ 0<\beta<\min\{1,\frac{nH|\Omega|}{|T|}\}\\
			&\frac{\pi}{2},\ \beta=0
		\end{array}\right.\nonumber
	\end{align}
	
	\begin{remark}
		For equation (\ref{CMC equ}) with   a nonpositive solution $u\in C^2(\bar{\Omega}\backslash\Gamma)\cap C^1(\bar{\Omega})\cap W^{2,2}(\Omega)\cap W^{2,1}(T)$ and boundary value $\beta\in(-1,1)$ on $T$, when $q$ equals a constant  on $\Sigma$, from Theorem \ref{S rigidity}, there holds $q\equiv\bar{q}_\beta\in(0,1)$, and then $\Sigma$ becomes a spherical cap centered at some $z=(z_1,...,z_{n-1},\frac{\beta}{H})\in\mathbb{R}^n$ whose radius is $R_\Sigma=\frac{\bar{q}_\beta}{H}$ and whose mean curvature is $H_\Sigma=\frac{H}{\bar{q}_\beta}$.  The contact angle of $\Sigma$ with the plane $\partial\mathbb{R}^n_+$ is a constant $\theta$. Denote the radius of $T$ to be $R_T=\frac{(n-1)|T|}{|\Gamma|}$. As the figure shows, we have
		$$\tan\theta=\frac{R_T}{-\frac{\beta}{H}}=-\frac{(n-1)H|T|}{|\Gamma|\beta}=\tan\theta_\beta.$$
		when $\beta\not=0$, and $\theta=\frac{\pi}{2}$ when $\beta=0$.
		
		\begin{figure}[htbp]
			\centering
			\begin{subfigure}[t]{0.48\textwidth}
				\centering
				\includegraphics[width=\textwidth]{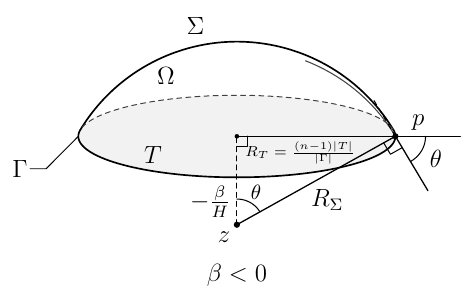}
				\caption{The case $\beta<0$.}
				\label{fig:remark36-negative}
			\end{subfigure}
			\hfill
			\begin{subfigure}[t]{0.48\textwidth}
				\centering
				\includegraphics[width=\textwidth]{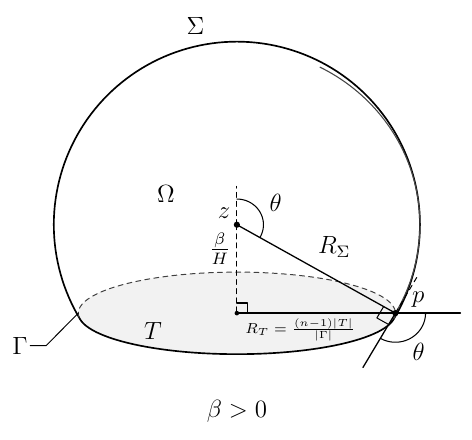}
				\caption{The case $\beta>0$.}
				\label{fig:remark36-positive}
			\end{subfigure}
			\caption{The rigidity cases}
			\label{fig:remark36-standard-configurations}
		\end{figure}

	\end{remark}
	Then we can state our Alexandrov-type  result.
\begin{theorem}\label{keyAlexandrov-type rigidity}
	Fix $\beta\in(-1,\min\{1,\frac{nH|\Omega|}{|T|}\})$; assume $\Sigma$ is a capillary hypersurface that meets $\partial\mathbb{R}^n_+$ with the constant contact angle $\theta\equiv\theta_\beta$ and the constant mean curvature $H_\Sigma$.  If (\ref{CMC equ}) admits a solution $u\in  C^2(\bar{\Omega}\backslash\Gamma)\cap C^1(\bar{\Omega})\cap W^{2,2}(\Omega)\cap W^{2,1}(T)$,   then the following hold:
	
	(1) $H_\Sigma\equiv H_\beta$.
	
	(2)  $\frac{D_\nu u}{\sqrt{1+|Du|^2}}=\bar{q}_\beta$ on $\Sigma$.
	
	(3) $u=\frac{\sqrt{1-\bar{q}_\beta^2}}{H}-\frac{\sqrt{1-H^2|x-z|^2}}{H}$, where $z=(z',\frac{\beta}{H})$ for some $z'\in\mathbb{R}^{n-1} $. 
	
	(4) $\Omega=B^n_z\big(\frac{\bar{q}_\beta}{H}\big)\cap \mathbb{R}^n_+$, $\Sigma=\partial B^n_z\big(\frac{\bar{q}_\beta}{H}\big)\cap \mathbb{R}^n_+$.

	(5) The graph $M_u$ is a spherical cap in a right wedge, that is $$M_u=\partial B^{n+1}_{\bar{z}}\big(\frac{1}{H}\big)\cap\{(x_1,...,x_n,x_{n+1})\in\mathbb{R}^{n+1}|x_n>0,x_{n+1}<0\},$$ where $\bar{z}=(z',\frac{\beta}{H},\frac{\sqrt{1-\bar{q}_\beta^2}}{H})\in\mathbb{R}^{n+1}$.
\end{theorem}
	We also study quantitative stability of the Serrin-type theorem and the Alexandrov-type theorem. For Serrin's problem, Aftalion, Busca and Reichel \cite{ABR99} obtained a logarithmic stability estimate for the first time. Brandolini, Nitsch, Salani and Trombetti \cite{BNST08b} studied perturbations of the torsion problem by integral methods of Weinberger. From 2019,  Magnanini-Poggesi \cite{MP19,MP20a,MP20b} revisited the integral proofs and obtained estimates for the difference of the outer and inner radii of the domain's boundary from suitable integral deficits.   Jia-Lu-Xia-Zhang \cite{JLXZ24} extended the above results to   the partially overdetermined problem in the half-space. And Chen-Deng-Xie-Yin \cite{CDXY}  proved the quantitative stability corresponding to the Minkowski CMC overdetermined rigidity results  by the same method.

But we encounter an essential difficulty when applying the radial stability argument to the Euclidean CMC equation. The philosophy of Magnanini-Poggesi \cite{MP19,MP20a,MP20b} is to estimate the oscillation of the difference between  the  solution and a model function, then to bound the difference of the outer and inner radii by this oscillation. However, our appropriate model function is no longer a quadratic polynomial as in Magnanini-Poggesi, but a spherical graph function. So we lack a global gradient bound for the model function in general. To overcome this, we need a global gradient H\"older estimate for the classical solution of (\ref{CMC equ}). Besides, to prove the Alexandrov-type quantitative stability, we should establish the existence of the classical solution to (\ref{CMC equ}) as in \cite[Theorem A.3]{JXZ23}. So we need to establish the following existence theorem, which is proved by the  method of continuity (see \cite[Section 17.2]{GT}).
		\begin{theorem}\label{existence}
		Assume $\Omega\subset\mathbb{R}^n_+$ is a domain satisfying the following conditions: 
		
		(1) There exists a constant $\delta_0>0$ with
		\begin{align}\label{Serrin Condition}
			(n-1)H_\Sigma(x)\ge nH+\delta_0,\ \forall x\in\bar{\Sigma}.
		\end{align}
		
		(2)	There exists a constant angle $\theta_0\in(0,\frac{\pi}{2})$ such that
		\begin{align}\label{acute angle}
			& 0<\theta(p)\le\theta_0,\forall p\in\Gamma.
		\end{align}
		Then for any boundary value $\beta\in(-\cos\theta_0,0)$, (\ref{CMC equ}) admits a unique solution $u\in C^2(\bar{\Omega}\backslash\Gamma)\cap C^{1}(\bar{\Omega})$.  What's more, there are constants $\alpha_0\in(0,1)$ and $M>0$ depending on $n,H,\beta,\delta_0,\theta_0,\Omega$,	with
		\begin{align}\label{1,alpha0 estimation}
			|u|_{1,\alpha_0;\Omega}\le M.
		\end{align}	
		
	\end{theorem}
	\begin{remark}
(1)	The geometric condition (\ref{Serrin Condition}) is closely related to the classical Serrin condition for the Dirichlet problem of the prescribed mean curvature equation (see \cite[(93)]{Ser69}). Under this boundary curvature hypothesis, a corresponding boundary gradient estimate is given in \cite[Corollary 14.8]{GT}. Spruck (\cite{Spr07}) also employed the strict version of this condition to obtain  existence results for CMC graphs. 

(2) Condition (\ref{acute angle})  is helpful in constructing barrier functions on the Dirichlet boundary and near the edge. And it is related to Lieberman's regularity results \cite{Lie89}.
	
(3) For the solution $u$ obtained in Theorem \ref{existence}, we can prove that $u\in W^{2,2}(\Omega)\cap W^{2,1}(T)$. See Section \ref{A' priori Estimates} for details.
	\end{remark}
For the analytic background of Theorem \ref{existence},	Miller \cite{Mil67} constructed barriers for uniformly elliptic operators on cones, using functions of the form $r^\lambda\omega(\zeta)$ in polar coordinates. Lieberman \cite{Lie86} established existence and regularity results for linear equations with mixed Dirichlet and oblique derivative boundary conditions and developed weighted H\"older spaces appropriate for these problems. His subsequent work \cite{Lie89} provided optimal H\"older estimates for the mixed problem, with the admissible regularity depending on the opening angles, the ellipticity and the oblique direction. Gradient regularity for capillary-type equations at corners was also studied by Lieberman \cite{Lie88}; see his monograph \cite{Lieberman} for the oblique derivative theory. For quasilinear mixed Dirichlet--oblique problems, Tang \cite{Tang13} investigated boundary gradient estimates and edge regularity.
	
We prove quantitative stability results for domains with (\ref{Serrin Condition}) and (\ref{acute angle}).   For any $\beta\in(-\cos\theta_0,0)$, with the corresponding unique solution $u\in C^2(\bar{\Omega}\backslash\Gamma)\cap C^{1}(\bar{\Omega})\cap W^{2,2}(\Omega)\cap W^{2,1}(T)$ to (\ref{CMC equ}), define the Serrin-type and the Alexandrov-type deficits:
	\begin{align}
		&\mathcal{D}_S=|\bar{q}_\beta^2-q^2|_{L^1(\Sigma)},\ \ \mathcal{D}_A=|H_\Sigma-H_\beta|_{L^1(\Sigma)}+|\tan\theta-\tan\theta_\beta|_{L^1(\Gamma)}.\nonumber
	\end{align}
	In the sequel, we would write $\mathcal{D}_*$ to represent either $\mathcal{D}_S$ or $\mathcal{D}_A$.
	
	We begin by following the radial stability approach developed by Magnanini and Poggesi (\cite{MP19}, \cite{MP20a}, \cite{MP20b}), which has subsequent extensions to mixed Serrin-type linear Laplace problems  (\cite{MP24}, \cite{JLXZ24}).
	Following \cite{CDXY}, denote
	\begin{align}
	&z_0=\frac{1}{|\Omega|}\big(\int_\Omega xdx-\frac{1}{H}\int_\Omega\frac{Du}{\sqrt{1+|Du|^2}}dx\big),\nonumber\\
	&\rho_e=\max_{x\in\bar{\Sigma}}|x-z_0|,\ \rho_i= \min_{x\in\bar{\Sigma}}|x-z_0|.\nonumber
	\end{align}
	Our first stage	for proving the stability is to show that $\Sigma$ is nearly spherical, which is done by showing that $\rho_e-\rho_i$ can be controlled by a small quantity related to $\mathcal{D}_*$. We can obtain the Serrin-type and Alexandrov-type radial stability.

	\begin{theorem}\label{Serrin-Type Radial Stability}
	Let $\Omega\subset\mathbb{R}_+^n$ satisfy (\ref{Serrin Condition}) and (\ref{acute angle}). Let $u\in C^2(\bar{\Omega}\backslash\Gamma)\cap C^{1}(\bar{\Omega})$ be a solution to (\ref{CMC equ}) with some $\beta\in(-\cos\theta_0,0)$. Then there exists a constant $C$ depending on $n,H,\beta,\delta_0,\theta_0,\Omega$, such that
	\begin{align}
		\rho_e-\rho_i\le C\left\{\begin{array}{rl}
			&\mathcal{D}_S^\frac{1+\alpha_0}{n+2\alpha_0},\ \ n\ge3,\nonumber\\
			&\mathcal{D}_S^\frac{1}{2}\max\{1,\ln\mathcal{D}_S^\frac{-1}{2+2\alpha_0}\},\  \ n=2.\nonumber
		\end{array}\right.
	\end{align}
\end{theorem}
\begin{theorem}\label{Alexandrov-Type Radial Stability}
	Let $\Omega\subset\mathbb{R}_+^n$ satisfy (\ref{Serrin Condition}) and (\ref{acute angle}). Then there exists a constant $C$ depending on $n,H,\beta,\delta_0,\theta_0,\Omega$, such that
	\begin{align}
		\rho_e-\rho_i\le C\left\{\begin{array}{rl}
			&\mathcal{D}_A^\frac{1+\alpha_0}{n+2\alpha_0},\ \ n\ge3,\nonumber\\
			&\mathcal{D}_A^\frac{1}{2}\max\{1,\ln\mathcal{D}_A^\frac{-1}{2+2\alpha_0}\},\  \ n=2.\nonumber
		\end{array}\right.
	\end{align}
\end{theorem}
	\begin{remark}\label{the improvement of expential}
	The stability rate obtained in Theorem \ref{Serrin-Type Radial Stability} and Theorem \ref{Alexandrov-Type Radial Stability} improves the corresponding power in \cite{JLXZ24}. The improvement here relies on the global $C^{1,\alpha_0}$-estimate for the solution, which plays an important role in controlling the global gradient bound of the model function by interpolation when the deficits are small.
\end{remark}

The radial stability estimates concern the geometry of the base domain $\Omega$. From the geometric interpretation of (\ref{CMC equ}), we also ask how close the CMC graph $M_u$ is to a spherical graph supported on the right wedge. The Hausdorff distance is a natural measure for this purpose. Recall the definition of Hausdorff distance (see \cite[3.3]{Gromov-book}).
\begin{definition}\label{Hausdorff distance}
	$Z$ is a metric space, $A,B\subset Z$. The Hausdorff distance between $A$ and $B$ in $Z$ is defined by
	\begin{align}
		d_H(A,B)=\inf\{\epsilon>0:B\subset\mathrm{U}_\epsilon(A),A\subset\mathrm{U}_\epsilon(B)\}.\nonumber
	\end{align}
	Here $\mathrm{U}_\epsilon(A):=\{z\in Z:\mathrm{dist}_Z(z,A)\le\epsilon\}$.
\end{definition}

 For the purpose of quantifying the stability of the CMC graph hypersurface, we further assume (\ref{moreover beta}); under this condition the model spherical graph  (\ref{modal graph}) is well-defined. We get the theorem that controls the Hausdorff distance between the graphs by the Serrin-type and the Alexandrov-type deficits.

\begin{theorem}
	Let $\Omega\subset\mathbb{R}_+^n$ satisfy (\ref{Serrin Condition}) and (\ref{acute angle}). Let $u\in C^2(\bar{\Omega}\backslash\Gamma)\cap C^{1}(\bar{\Omega})$ be a solution to (\ref{CMC equ}) with some $\beta\in(\max\{-\cos\theta_0,\frac{nH|\Omega|}{|T|-|\Sigma|}\},0)$. Then there exists a constant $C$ depending on $n,H,\beta,\delta_0,\theta_0,\Omega$, such that
	\begin{align}
		d_H(M_u,M_{u_\beta})\le& C(|\bar{q}_\beta^2-|V|^2|_{L^1(\Sigma)})^\frac{\alpha_0}{n+2\alpha_0};\nonumber\\
		d_H(M_u,M_{u_\beta})\le& C(|H_\Sigma-H_\beta|_{L^1(\Sigma)}+|\tan\theta-\tan\theta_\beta|_{L^1(\Gamma)})^\frac{\alpha_0}{n+2\alpha_0}.\nonumber
	\end{align}
	Here $M_{u_\beta}$ is given by (\ref{modal graph}).
\end{theorem}
To get this result, we define the model domain $\Omega_\beta$ in (\ref{modal domain}) and prove that when the deficits are sufficiently small, the domain $\Omega$ is quantitatively trapped between an inner and an outer perturbation of the model domain $\Omega_\beta$. Then we can control $d_H(\Omega,\Omega_\beta)$ by  the Hausdorff distance between the inner and the outer domains. Next, for the model function $u_\beta$ defined in (\ref{modal function}), we bound $|u-u_\beta|_{L^\infty(\Omega)}$ via the maximum principle. Finally,  we combine these estimates and the gradient bound for $u_\beta$ in a neighborhood of the domains to give the Hausdorff distance estimate for the graphs.

\medskip\noindent\textbf{Organization of the paper.} 
In Section \ref{Preliminaries}, we introduce the geometry of the graph and the base domain, especially the cylindrical coordinate construction around $\Gamma$. We also state the divergence theorems needed for  integration by parts and recall the interpolation inequalities used in the stability analysis. 

Part \ref{Part 1} focuses on the rigidity and quantitative stability results for the overdetermined problem attached to  (\ref{CMC equ}). In Section \ref{Integral Identities and Rigidity}, we introduce the $P$-function, derive a Pohozaev-type identity and prove the two integral identities analogous to \cite{JLXZ24}. They  give the Serrin-type and Alexandrov-type rigidity theorems, respectively. 

In Section \ref{Quantitative Stability}, under the assumptions of Theorem \ref{existence}, we first control the deviation of the horizontal normal field of $M_u$ from that of the comparison sphere. The $L^2$ and $L^\infty$ smallness estimates lead to the radial stability bounds. We subsequently carry out the comparison stages  to obtain the Hausdorff estimates. 

Part \ref{Part 2} contributes to proving the existence of classical solutions with the needed a priori estimates.  In Section \ref{A' priori Estimates}, we establish three a priori estimates along the continuity family. First, a global $C^1$ estimate  guarantees uniform ellipticity of the linearized operators associated with (\ref{CMC t equ}). Second, a global gradient Hölder estimate is what we need in the proof of quantitative stability, and it also
provides  coefficient regularity  and compactness  for the continuity argument. Finally, a weighted Hessian estimate shows the Sobolev regularity for the classical solution, which will be essential for justifying the integral identities in Section \ref{Integral Identities and Rigidity}.

In Section \ref{Existence of Classical Solutions}, we carry out the method of continuity in partially interior weighted H\"older spaces. The solvability and Schauder estimates of the linear mixed boundary value problem and the Fredholm alternative argument yield the invertibility of the linearized operator. The implicit function theorem provides openness, and the uniform estimates from Section \ref{A' priori Estimates} yield closedness.

\medskip\noindent\textbf{Acknowledgement.}  The author would like to express her sincere gratitude to  Professor Hui Ma, who is the author's advisor, and Professor Chao Xia, Professor Jiabin Yin, Professor Mingxuan Yang and Doctor Xuwen Zhang, for their interests and helpful suggestions. This paper was prepared with the assistance of ChatGPT, which was used to develop and check arguments, search the literature, and draft and edit the text. The author has verified all AI-assisted content and takes full responsibility for the final manuscript.

\section{Preliminaries}\label{Preliminaries}
\subsection{Geometry of Graph and Domain}\label{Geometry of Graph and Domain}
For a function $u:\bar{\Omega}\rightarrow\mathbb{R}$,
 direct calculation  gives that the canonical metric of $\mathbb{R}^{n+1}$ restricted to the graph $M_u$ is $g_{M_u}=\sum\limits_{i,j=1}^ng_{ij}dx_idx_j$ with
\begin{align}
	g_{ij}=\delta_{ij}+\partial_iu\partial_ju,\ g^{ij}=\delta_{ij}-\frac{\partial_iu\partial_ju}{1+|Du|^2}.\nonumber
\end{align}
And the determinant of  $(g_{ij})$ is $\det g_{M_u}=1+|Du|^2.$

Let
\[
X:\Omega\longrightarrow M_u,\qquad X(x)=(x,u(x))
\]
be the graph parametrization.  Whenever a function
$\phi$ is written in the base variables $x=(x_1,...,x_n)\in\Omega$, we identify it with the
function
\[
\widetilde\phi=\phi\circ X^{-1}
\]
on $M_u$.  Accordingly, the notation $\Delta_{M_u}\phi$ means
$(\Delta_{M_u}\widetilde\phi)\circ X$.  In the graph coordinates,
\[
\Delta_{M_u}\phi
=
\frac{1}{\sqrt{\det g_{M_u}}}
\partial_i\!\left(
\sqrt{\det g_{M_u}}\,g^{ij}\partial_j\phi
\right).
\]

Denote the second fundamental form of $M_u$ by
\begin{align}
	A:\mathfrak{X}(M_u)\times\mathfrak{X}(M_u)\rightarrow\mathbb{R},\ A(X,Y)=\langle D^{\mathbb{R}^{n+1}}_XY,N \rangle.\nonumber
\end{align}
With respect to the basis $\{X_i=e_i+(\partial_iu)e_{n+1}\}_{i=1}^n$, we denote
\begin{align}
	&h_{ij}=A(X_i,X_j)=\langle D^{\mathbb{R}^{n+1}}_{e_i+(\partial_iu)e_{n+1}}(e_j+(\partial_ju)e_{n+1}),N \rangle=\langle (\partial_{ij}u)e_{n+1},N\rangle=\frac{\partial_{ij}u}{\sqrt{1+|Du|^2}}.\nonumber
\end{align}
And the mean curvature of $M_u$ is
\begin{align}
	H_{M_u}=\frac{\mathrm{tr}_{g_{M_u}}A}{n}=\frac{g^{ij}h_{ij}}{n}.\nonumber
\end{align}
When $u$ solves (\ref{CMC equ}), we have $H_{M_u}=H$.

Denote the traceless second fundamental form of $M_u$ to be $$\mathring{A}=A-\frac{\mathrm{tr}_{g_{M_u}}A}{n}g_{M_u}=A-H_{M_u}g_{M_u}.$$

Next we turn to the geometric setting of the base domain $\Omega$. Let $\eta=-e_n$ be the outward unit normal vector of $\bar T$ and $\nu$ be the outward unit normal vector of $\bar \Sigma$; let $\xi$ be the outward unit co-normal to $\Gamma\subset\bar\Sigma$ and $\mu$ be the outward unit co-normal to $\Gamma\subset \bar T$. Denote $\vec{n}$ to be the outward unit normal vector of $\partial\Omega$. $\vec{n}|_{\bar T}=\eta$, $\vec{n}|_{\bar \Sigma}=\nu$. We have $\eta\perp\mu$, $\xi\perp\nu$.
Along $\Gamma$, there is
	\begin{align}\label{contact angle}
		&\xi=\sin\theta(p) \eta+\cos\theta(p) \mu,\ \nu=-\cos\theta(p)\eta+\sin\theta(p)\mu.\ p\in\Gamma.
	\end{align}
Here $\theta:\Gamma\rightarrow(0,\pi)$ is a smooth function.

Set $V=\frac{Du}{\sqrt{1+|Du|^2}}$. Since $u=0$ on $\bar\Sigma$, we have $Du=u_\nu \nu$ on $\bar\Sigma$; thus $V=(V\cdot\nu)\nu$ on $\bar\Sigma$. Combining this with the boundary value condition $V\cdot\eta=\beta$ on $\bar T$,  we have the compatibility on the edge $\Gamma=\bar\Sigma\cap \bar T$ :
\begin{align}\label{compatibility at the edge}
	\beta=V\cdot\eta=(V\cdot\nu)\nu\cdot\eta=-(V\cdot\nu)\cos\theta(p),\ p\in \Gamma.
\end{align}
	\begin{figure}[htbp]
	\centering
	\includegraphics[width=.58\textwidth]{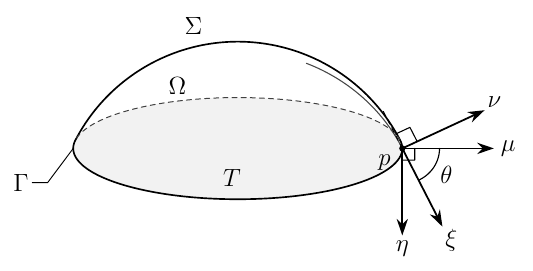}
	\caption{The geometry of $\Omega$}
\end{figure}

Denote $V_T=V-(V\cdot\eta)\eta$. Then there is
\begin{align}\label{compatibility at the edge 2}
V_T\cdot\mu=V\cdot\mu-(V\cdot\eta)\eta\cdot\mu=(V\cdot\nu)\nu\cdot\mu=(V\cdot\nu)\sin\theta(p),\ p\in\Gamma.
\end{align}


Denote
\begin{align}
	H_\Sigma=\frac{1}{n-1}\mathrm{div}_\Sigma\nu\nonumber
\end{align}
to be the  mean curvature of $\Sigma$ with respect to $\nu$.

	For any $x\in\bar{\Omega}$ and any compact subset $K\subset\bar{\Omega},$ we denote $d_{K}(x):=\mathrm{dist}(x,K)$ throughout the text.

We construct cylindrical coordinates around the edge $\Gamma$. Since $\Gamma$ is a compact smooth \((n-2)\)-dimensional submanifold in $\mathbb{R}^n$, we denote the normal bundle of $\Gamma$ to be
 \begin{align}
 	&N\Gamma=\{(p,v)\in\Gamma\times\mathbb{R}^n|v\in(T_p\Gamma)^\perp\}.\nonumber
 \end{align}
By the Tubular Neighborhood Theorem (see \cite[Chapter 2, Section 3]{GP}), there exists $\rho_0>0$, such that 
\begin{align}\label{tubular Gamma}
	\mathcal{E}:N\Gamma_{\rho_0}\rightarrow U_{\rho_0}(\Gamma),\ (p,v)\mapsto p+v
\end{align}
is a smooth diffeomorphism, where
\begin{align}
	&N\Gamma_{\rho_0}=\{(p,v)\in N\Gamma,|v|<\rho_0\},\nonumber\\
	&U_{\rho_0}(\Gamma)=\{x\in\mathbb{R}^n,d_\Gamma(x)<\rho_0\}.\nonumber
\end{align}
What's more, for any $x\in U_{\rho_0}(\Gamma)$, there is $\mathcal{E}^{-1}(x)=(\mathcal{P}_\Gamma(x), x-\mathcal{P}_\Gamma(x))$, and $\mathcal{E}^{-1}$ is smooth. Here $\mathcal{P}_\Gamma:U_{\rho_0}(\Gamma)\rightarrow\Gamma$ maps $x\in U_{\rho_0}(\Gamma)$ to  the unique point $p_x\in\Gamma$ with $$\mathrm{dist}(x,p_x)=d_\Gamma(x).$$

For any $p\in\Gamma$, there exist an $\epsilon_p\in(0,\rho_0)$ and a coordinate chart $(V_p,\phi_p,\{y_i\}_{i=1}^{n})$ in $\mathbb{R}^n$ centered at $p$ with
\begin{align}
	\phi_p(V_p\cap\Gamma)=\phi_p(V_p)\cap(\mathbb{R}^{n-2}\times\{0\}\times\{0\}),\nonumber
\end{align} such that the map
\begin{align}
	\Psi_p:  (y',r,\zeta)\mapsto&\phi_p^{-1}(y',0,0)-r\cos\zeta\mu\big|_{\phi_p^{-1}(y',0,0)}-r\sin\zeta\eta\big|_{\phi_p^{-1}(y',0,0)}\nonumber
\end{align}
is a diffeomorphism from $\pi(\phi_p(V_p\cap\Gamma))\times(0,\epsilon_p)\times\mathbb{S}^1$ to its image in $U_{\rho_0}(\Gamma)$.
 Here $$\pi:\mathbb{R}^n\rightarrow\mathbb{R}^{n-2},(y_1,...,y_{n-2},0,0)\mapsto(y_1,...,y_{n-2}).$$

For any $x=\Psi_p(y',r,\zeta)$, there is $\mathcal{P}_\Gamma(x)=\phi_p^{-1}(y',0,0)$; thus
\begin{align}
	d_\Gamma(x)=\mathrm{dist}(x,\phi_p^{-1}(y',0,0))=r.\nonumber
\end{align}

 Denote $$\mathcal{V}_p=\mathrm{Image}\Psi_p=\{q-r\cos\zeta\mu|_q-r\sin\zeta\eta|_q:q\in V_p\cap\Gamma,0<r<\epsilon_p,\zeta\in\mathbb{S}^1\}.$$ Since $\Gamma$ is compact, there exist $\{p_i\}_{i=1}^m\subset\Gamma$, such that $\Gamma\subset\mathop{\cup}\limits_{i=1}^mV_{p_i}$. Choose $\epsilon_0\in(0,\mathop{\min}\limits_{i}\{\epsilon_{p_i}\}_{i=1}^m)$. For any $x\in\mathbb{R}^n$ with $0<d_\Gamma(x)<\epsilon_0$, there is some $i_0\in\{1,...,m\}$ satisfying
 \begin{align}
 	 \mathcal{P}_\Gamma(x)\in V_{p_{i_0}}\cap\Gamma,\  (\mathcal{P}_\Gamma(x),x-\mathcal{P}_\Gamma(x))\in N\Gamma_{\epsilon_{p_{i_0}}},\  |x-\mathcal{P}_\Gamma(x)|=d_\Gamma(x)<\epsilon_{p_{i_0}}.\nonumber
 \end{align} This implies that
 \begin{align}\label{coordinate chart}
 	\{x\in\mathbb{R}^n|0<d_\Gamma(x)<\epsilon_0\}\subset\mathop{\cup}\limits_{i=1}^m\mathcal{V}_{p_i}.
 \end{align}
 
 Globally, we can define 
 \begin{align}\label{global tubular}
 	\Psi:\Gamma\times(0,\epsilon_0)\times\mathbb{S}^1\rightarrow U_{\epsilon_0}(\Gamma),\ (p,r,\zeta)\mapsto p-r\cos\zeta\mu|_p-r\sin\zeta\eta|_p
 \end{align}
 \begin{align}\label{global tubular frame}
 	e_r=-\cos\zeta\mu|_p-\sin\zeta\eta|_p,\ e_\zeta=\sin\zeta\mu\big|_p-\cos\zeta\eta\big|_p.\ p\in\Gamma,\zeta\in\mathbb{S}^1.
 \end{align}
  In each coordinate chart, we have 
 \begin{align}
 	\partial_{y_i}\Psi_p=\partial_{y_i}\phi_p^{-1}+r\partial_{y_i}e_r,\ i=1,...,n-2.\ \partial_r\Psi_p=e_r,\ \partial_\zeta\Psi_p=re_\zeta.\nonumber
 \end{align}
 And
 \begin{align}
 	|\det D\Psi_p|=&|\det(\partial_{y_1}\Psi_p,...,\partial_{y_{n-2}}\Psi_p,\partial_r\Psi_p,\partial_\zeta\Psi_p)|\nonumber\\
 	=&r|\det(\partial_{y_1}\phi_p^{-1}+r\partial_{y_1}e_r,...,\partial_{y_{n-2}}\phi_p^{-1}+r\partial_{y_{n-2}}e_r,e_r,e_\zeta)|\nonumber\\
 	=&rJ_p(y',r,\zeta).\nonumber
 \end{align}
 Here $J_p(y',r,\zeta):=|\det(\partial_{y_1}\phi_p^{-1}+r\partial_{y_1}e_r,...,\partial_{y_{n-2}}\phi_p^{-1}+r\partial_{y_{n-2}}e_r,e_r,e_\zeta)|$.

 We premise the following geometric definition, which guarantees that we can apply some interpolation inequalities when deriving quantitative stability results.
 \begin{definition}[$(\zeta,a)$-uniform interior cone condition,\cite{MP24}]\label{uniform interior cone condition}
 	Given $\zeta\in(0,\frac{\pi}{2}]$ and $a>0$, $\Omega\subset\mathbb{R}^n_+$ is said to satisfy the $(\zeta,a)$-uniform interior cone condition, if for every $x\in\partial\Omega$, there exists a unit vector $\omega_x$, such that the cone with vertex at the origin, axis $\omega_x$, opening angle $\zeta$, and height $a$, defined as
 	\begin{align}
 		C_{\omega_x,\zeta,a}=\{y:\langle y,\omega_x\rangle>|y|\cos\zeta,|y|<a\}\nonumber
 	\end{align}
 	is such that 
 	\begin{align}
 		v+C_{\omega_x,\zeta,a}\subset\Omega,\ \forall v\in B_x(a)\cap\bar{\Omega}.\nonumber
 	\end{align}
 \end{definition}
The uniform interior cone condition is equivalent to the Lipschitz regularity of the domain $\Omega$; see \cite[Section 3]{MP24} and the references therein for details.

\subsection{Analysis Basics}\label{Analysis Basics}
	
We include the analysis preliminaries here, which are fundamental to get the rigidity and quantitative stability results.

\subsubsection{Divergence Theorems}\label{Divergence Theorems}
To ensure the legitimacy of integration by parts when deriving integral identities, we need suitable versions of divergence theorems. First is the classical form.
\begin{theorem}\cite[Theorem 1.5.3.1]{Gri}\label{divergence theorem 1}
	Let $U\subset\mathbb{R}^m$ be a bounded Lipschitz domain, let $\vec{n}$ be the unit outward normal vector field of $\partial U$, and let $F\in W^{1,1}(U;\mathbb{R}^m)$. Then there is
	\begin{align}
		\int_U\mathrm{div}Fdx=\int_{\partial U}F\cdot\vec{n}d\mathcal{H}^{m-1}.\nonumber
	\end{align}
\end{theorem}

However, the regularity of  classical solutions to (\ref{CMC equ}) may not be enough for applying Theorem \ref{divergence theorem 1} to some relevant vector fields. Following the method of \cite[Lemma 2.1]{PT20},  we prove a special version of the divergence theorem for domains with an edge.
\begin{theorem}\label{divergence theorem 2}
	For the domain $\Omega$ with our assumptions, let $F:\Omega\rightarrow\mathbb{R}^n$ be a vector field satisfying 
	\begin{align}
		&F\in C^1(\Omega;\mathbb{R}^n)\cap C^0(\bar{\Omega}\backslash\Gamma;\mathbb{R}^n)\cap L^2(\Omega;\mathbb{R}^n),\nonumber\\ &\mathrm{div}F\in L^1(\Omega),\ F\cdot\nu\in L^1(\Sigma),\ F\cdot\eta\in L^1(T).\nonumber
	\end{align}
	Then there is
	\begin{align}
		\int_\Omega\mathrm{div}Fdx=\int_\Sigma F\cdot \nu d\mathcal{H}^{n-1}+\int_T F\cdot \eta d\mathcal{H}^{n-1}.\nonumber
	\end{align}
	
\end{theorem}
\begin{proof}
	For $\epsilon_0$ defined in Subsection \ref{Geometry of Graph and Domain}, for any $\epsilon\in(0,\epsilon_0)$, define 
	\begin{align}
		\Omega_\epsilon=\{x\in\Omega:d_\Gamma(x)>\epsilon\}. \nonumber
	\end{align}
	Then $F\in C^1(\Omega_\epsilon;\mathbb{R}^n)\cap C^0(\bar{\Omega}_\epsilon;\mathbb{R}^n)$. Apply \cite[Main Theorem]{Pfe09}, we get
	\begin{align}
		\int_{\Omega_\epsilon}\mathrm{div}Fdx=\int_{\Sigma_\epsilon} F\cdot \nu d\mathcal{H}^{n-1}+\int_{T_\epsilon} F\cdot \eta d\mathcal{H}^{n-1}+\int_{S_\epsilon} F\cdot n_0 d\mathcal{H}^{n-1}.\nonumber
	\end{align}
Where 
\begin{align}
	&\Sigma_\epsilon=\{x\in\Sigma:d_\Gamma(x)>\epsilon\},\ T_\epsilon=\{x\in T:d_\Gamma(x)>\epsilon\},\ S_\epsilon=\{x\in\Omega:d_\Gamma(x)=\epsilon\}.\nonumber
\end{align}
And $n_0$ is the unit outer normal vector of $S_\epsilon$.

Denote $f=|F|$. We know that $\rho\mapsto\int_{S_\rho}fd\mathcal{H}^{n-1}$ belongs to $L^1((0,\epsilon_0))$ from $F\in L^2(\Omega;\mathbb{R}^n)$, the co-area formula and the Hölder inequality. Now, for any $\{\delta_i\}_{i=1}^{+\infty}$ satisfying $\delta_{i+1}<\delta_i<\epsilon_0,\forall i\in\mathbb{N}$ and $\lim\limits_{i\rightarrow+\infty}\delta_i=0$, there exists $\epsilon_i\in(0,\delta_i)$, such that
\begin{align}
	&\int_{S_{\epsilon_i}}fd\mathcal{H}^{n-1}\le \frac{1}{\delta_i}\int_{0}^{\delta_i}\int_{S_\rho}fd\mathcal{H}^{n-1}d\rho=\frac{1}{\delta_i}\int_{\{x\in\Omega:0<d_\Gamma(x)<\delta_i\}}fdx\nonumber\\
	&\le\frac{\mathrm{Vol}(\{x\in\Omega:0<d_\Gamma(x)<\delta_i\})^\frac{1}{2}}{\delta_i}\cdot\big(\int_{\{x\in\Omega:0<d_\Gamma(x)<\delta_i\}}f^2dx\big)^\frac{1}{2}.\nonumber
\end{align}
Using the coordinate chart constructed in Section~\ref{Preliminaries}, we estimate that
\begin{align}
	&\mathrm{Vol}(\{x\in\Omega:0<d_\Gamma(x)<\delta_i\})
	=\int_{\{x\in\Omega:0<d_\Gamma(x)<\delta_i\}}1dx\nonumber\\
	&\le\sum_{k=1}^{m}\int_{0}^{\delta_i}dr\int_{0}^{2\pi}d\zeta\int_{\pi(\phi_{p_k}(V_{p_k}\cap\Gamma))}rJ_{p_k}(y',r,\zeta)dy'
	\le2\pi C_\Gamma \delta_i^2.\nonumber
\end{align}
$C_\Gamma$ is a constant depending only on $\Gamma$. 
	Thus 
	\begin{align}
		&\int_{S_{\epsilon_i}}fd\mathcal{H}^{n-1}\le C\big(\int_{\{x\in\Omega:0<d_\Gamma(x)<\delta_i\}}f^2dx\big)^\frac{1}{2}.\nonumber
	\end{align}
	Let $i\rightarrow+\infty$, then $\delta_i\rightarrow0$ and $\epsilon_i\rightarrow0$. Then from the Dominated Convergence Theorem, we have $\lim\limits_{i\rightarrow+\infty}\int_{\{x\in\Omega:0<d_\Gamma(x)<\delta_i\}}f^2dx=0$. Thus $\lim\limits_{i\rightarrow+\infty}\int_{S_{\epsilon_i}}fd\mathcal{H}^{n-1}=0$.

	From $\mathrm{div}F\in L^1(\Omega),F\cdot\nu\in L^1(\Sigma), F\cdot\eta\in L^1(T)$ and the Dominated Convergence Theorem, we know
	\begin{align}
		&\lim\limits_{i\rightarrow+\infty}\int_{\Omega_{\epsilon_i}}\mathrm{div}Fdx=\int_{\Omega}\mathrm{div}Fdx,\nonumber\\ &\lim\limits_{i\rightarrow+\infty}\int_{\Sigma_{\epsilon_i}} F\cdot \nu d\mathcal{H}^{n-1}=\int_{\Sigma} F\cdot \nu d\mathcal{H}^{n-1},\nonumber\\
		&\lim\limits_{i\rightarrow+\infty}\int_{T_{\epsilon_i}} F\cdot \eta d\mathcal{H}^{n-1}=\int_{T} F\cdot \eta d\mathcal{H}^{n-1}.\nonumber
	\end{align} 
	This completes the proof of the desired identity. 
	
\end{proof}

\subsubsection{Interpolation Inequalities}\label{Interpolation Inequalities}
We recall the following PDE lemmas that are essentially used in the radial stability analysis; they are slightly simplified versions of \cite[Lemma 3.1, Lemma 3.4]{MP24} (by taking $s=0,1$; $p=r=2$; $q=\infty$).
\begin{lemma}\cite[Lemma 3.1]{MP24}\label{Lemma 3.1}
	Let $\Omega\subset\mathbb{R}^n$ be a bounded domain satisfying the $(\zeta,a)$-uniform interior cone condition for some $\zeta\in(0,\frac{\pi}{2}]$, $a>0$. Let $s=0$ or $1$. For any function $f\in L^1_\mathrm{loc}(\Omega)$ with $d_{\partial\Omega}^s Df\in L^2(\Omega)$ and $\int_\Omega fdx=0$, it holds that 
	\begin{align}
		|f|_{L^2(\Omega)}\le C(n,\mathrm{diam}(\Omega),\zeta,a)|d_{\partial\Omega}^s Df|_{L^2(\Omega)}.\nonumber
	\end{align}  
\end{lemma}

\begin{lemma}\cite[Lemma 3.4]{MP24}\label{Lemma 3.4}
	Let $\Omega\subset\mathbb{R}^n$ be a bounded domain satisfying the $(\zeta,a)$-uniform interior cone condition for some $\zeta\in(0,\frac{\pi}{2}]$, $a>0$.  For any $f\in W^{1,\infty}(\Omega)$, there holds
	\begin{align}
		\max_{x\in\bar{\Omega}}f-\min_{x\in\bar{\Omega}}f\le C(n,\mathrm{diam}(\Omega),\zeta,a)\left\{\begin{array}{rl}
			&|Df|^\frac{2}{n}_{L^2(\Omega)}|Df|^\frac{n-2}{n}_{L^\infty(\Omega)},\ \ n\ge3,\nonumber\\
			&|Df|_{L^2(\Omega)}\ln(e|\Omega|^\frac{1}{2}\frac{|Df|_{L^\infty(\Omega)}}{|Df|_{L^2(\Omega)}}),\ \ n=2.\nonumber
		\end{array}\right.
	\end{align}
\end{lemma}

A main difficulty for us in applying Lemma \ref{Lemma 3.4} is to control the $L^\infty$ norm of the gradient field. To overcome this,  we need the following interpolation inequality, which makes use of the Hölder regularity of the function.
\begin{lemma}\cite[Theorem 1.2]{AL}\label{interpolation}
	Let $\Omega\subset\mathbb{R}^n$ be a bounded domain satisfying the $(\zeta,a)$-uniform interior cone condition for some $\zeta\in(0,\frac{\pi}{2}]$, $a>0$. Given $\alpha\in(0,1)$,  for any $f\in C^{0,\alpha}(\bar{\Omega})\cap L^2(\Omega)$, there holds\begin{align}
		|f|_{L^\infty(\Omega)}\le C(n,\alpha,\mathrm{diam}(\Omega),\zeta,a)|f|^\frac{n}{n+2\alpha}_{0,\alpha;\Omega}|f|^\frac{2\alpha}{n+2\alpha}_{L^2(\Omega)}.\nonumber
	\end{align}
\end{lemma}
And imitating the proof of Lemma \ref{interpolation}, we get the interpolation inequality on compact manifolds.
\begin{lemma}\label{interpolation on mfd}
	Let	$(N^m,g)$ be an $m$-dimensional compact Riemannian manifold with or without boundary. Given $\alpha\in(0,1)$,  for any $f\in C^{0,\alpha}(\bar{N})\cap L^2(N)$, there holds\begin{align}
		|f|_{L^\infty(N)}\le C(N,m,\alpha)|f|^\frac{m}{m+2\alpha}_{0,\alpha;N}|f|^\frac{2\alpha}{m+2\alpha}_{L^2(N)}.\nonumber
	\end{align}
\end{lemma}
\begin{proof}
	Because $(N^m,g)$ is a compact manifold, there exists $r_0,c_m>0$, such that for any $x\in N$, any $r\in(0,r_0)$, there is
	\begin{align}
		\mathrm{Vol}(B^N_x(r))\ge c_mr^m.\nonumber
	\end{align}
Here $B^N_x(r)=\{y\in N|d_N(x,y)<r\}$, $d_N(x,y)$ is the intrinsic distance between $x$ and $y$.

For any $x\in N$, any $r\in (0,r_0)$, any $y\in B_x(r)\cap N$, we have
\begin{align}
	|f(x)|\le \frac{|f(x)-f(y)|}{d_N(x,y)^\alpha}\cdot d_N(x,y)^\alpha+|f(y)|\le|f|_{0,\alpha;N}\cdot d_N(x,y)^\alpha+|f(y)|. \nonumber
\end{align}
Integrating over $B_x(r)$, we get 
\begin{align}
	\mathrm{Vol}(B^N_x(r))\cdot|f(x)|\le&|f|_{0,\alpha;N}\cdot \int_{B^N_x(r)}d_N(x,y)^\alpha dV_g+\int_{B^N_x(r)}|f(y)|dV_g\nonumber\\
	\le&|f|_{0,\alpha;N}\cdot\mathrm{Vol}(B^N_x(r))\cdot r^\alpha+\mathrm{Vol}(B^N_x(r))^\frac{1}{2}\cdot |f|_{L^2(N)}.\nonumber
\end{align}
Thus for any $x\in N$, any $r\in (0,r_0)$, there is
\begin{align}
	|f(x)|\le|f|_{0,\alpha;N}\cdot r^\alpha+\frac{1}{c_m^\frac{1}{2}r^\frac{m}{2}}|f|_{L^2(N)}.\nonumber
\end{align}
	If $(\frac{|f|_{L^2(N)}}{|f|_{0,\alpha;N}})^\frac{2}{2\alpha+m}<r_0$, then take $r=(\frac{|f|_{L^2(N)}}{|f|_{0,\alpha;N}})^\frac{2}{2\alpha+m}$ to get
	\begin{align}
		|f(x)|\le (1+\frac{1}{c_m^\frac{1}{2}})\cdot|f|^\frac{m}{m+2\alpha}_{0,\alpha;N}|f|^\frac{2\alpha}{m+2\alpha}_{L^2(N)}.\nonumber
	\end{align}
	If $(\frac{|f|_{L^2(N)}}{|f|_{0,\alpha;N}})^\frac{2}{2\alpha+m}\ge r_0$, we have
	\begin{align}
			|f(x)|\le|f|_{0,\alpha;N}^\frac{m}{m+2\alpha}|f|_{0,\alpha;N}^\frac{2\alpha}{m+2\alpha}\le r_0^{-\alpha}\cdot|f|^\frac{m}{m+2\alpha}_{0,\alpha;N}|f|^\frac{2\alpha}{m+2\alpha}_{L^2(N)}.\nonumber
	\end{align}
Taking $C(N,m,\alpha)=\max\{(1+\frac{1}{c_m^\frac{1}{2}}),r_0^{-\alpha}\}$, it follows 
\begin{align}
	|f|_{L^\infty(N)}\le C(N,m,\alpha)|f|^\frac{m}{m+2\alpha}_{0,\alpha;N}|f|^\frac{2\alpha}{m+2\alpha}_{L^2(N)}.\nonumber
\end{align}
\end{proof}

\part{Rigidity and  Stability for the Overdetermined Problem}\label{Part 1}

\section{Integral Identities and Rigidity}\label{Integral Identities and Rigidity}
\subsection{$P$-function and Pohozaev Identity}\label{P-function and Pohozaev Identity}
Assume that $u\in C^2(\bar{\Omega}\backslash\Gamma)\cap C^1(\bar{\Omega})$ solves (\ref{CMC equ}). From \cite[Theorem 6.17]{GT}, we know $u\in C^3(\Omega)$. Define the $P-$function
\begin{align}
	P=Hu+\frac{1}{\sqrt{1+|Du|^2}}\ \ \text{in $\Omega$}.
\end{align}
This choice is closely related to the geometric identities for the height and angle functions of constant mean curvature hypersurfaces in product spaces; see \cite{AD07}; the authors of \cite{CDXY} use this kind of $P-$function to research  constant mean curvature graphical hypersurfaces in the Minkowski space.  This construction can also be viewed as a geometric analogue of the classical $P-$function method introduced by Weinberger in the study of Serrin's overdetermined problem (\cite{Wei71}).

\begin{lemma}\label{lpls P}
	Let $u\in C^2(\bar{\Omega}\backslash\Gamma)\cap C^1(\bar{\Omega})$ be a solution of (\ref{CMC equ}). Then 
	\begin{align}
		\Delta_{M_u}P=-\frac{|\mathring{A}|_{g_{M_u}}^2}{\sqrt{1+|Du|^2}}\ \ \text{in $\Omega$}.
	\end{align}
\end{lemma}
\begin{proof}
Here we follow the notation in \cite{AD07}.  Applying \cite[(3.1), (3.8)]{AD07} to the case $\rho=1,\mathbb{P}=\mathbb{R}^n$ and the angle function $\Theta(p)=\langle N(p),e_{n+1}\rangle,p\in M_u$, we see that the curvature terms in \cite[(3.8)]{AD07} vanish, and 
\begin{align}
	\Delta_{M_u}P=-\Theta\cdot(|A|_{g_{M_u}}^2-nH^2)=-\frac{|\mathring{A}|_{g_{M_u}}^2}{\sqrt{1+|Du|^2}}\ \ \text{in $\Omega$}.\nonumber
\end{align}
	
\end{proof}
Now we prove a Pohozaev-type identity. Such identities originate in \cite{Poh 65} and have played an important role in the study of overdetermined  problems.
\begin{lemma}\label{Pohozaev}
	Let $u\in C^2(\bar{\Omega}\backslash\Gamma)\cap C^1(\bar{\Omega})$ be a solution of (\ref{CMC equ}).	Set $S=(S_{ij})_{n\times n}$, where 
	\begin{align}
		&S_{ij}=(\sqrt{1+|Du|^2}+nHu)\delta_{ij}-\frac{\partial_iu\partial_ju}{\sqrt{1+|Du|^2}}.\nonumber
	\end{align}
Then there is
\begin{align}
	n\int_\Omega Pdx=\int_{\partial\Omega}S(x-z)\cdot\vec{n}d\mathcal{H}^{n-1}-(n-1)\int_{\partial\Omega}u\langle\frac{Du}{\sqrt{1+|Du|^2}},\vec{n} \rangle d\mathcal{H}^{n-1}
\end{align}
for any $z\in\mathbb{R}^n$.
\end{lemma}
\begin{proof}
	Taking the derivative and using the fact that $\mathrm{div}(\frac{Du}{\sqrt{1+|Du|^2}})=nH$, we get 
	\begin{align}
		\partial_jS_{ij}=\partial_i(\sqrt{1+|Du|^2})+nH\partial_iu-\frac{\partial_{ij}u\partial_ju}{\sqrt{1+|Du|^2}}-\partial_iu\partial_j(\frac{\partial_ju}{\sqrt{1+|Du|^2}})=0.\nonumber
	\end{align}
	Thus for any $z\in\mathbb{R}^n$,
	\begin{align}
		\mathrm{div}(S(x-z))=&\partial_i(S_{ij}(x_j-z_j))=(\partial_iS_{ij})(x_j-z_j)+S_{ij}\delta_{ij}=\sum\limits_{i=1}^nS_{ii}\nonumber\\
		=&n\sqrt{1+|Du|^2}+n^2Hu-\frac{|Du|^2}{\sqrt{1+|Du|^2}}.\nonumber
	\end{align}
	Besides, 
	\begin{align}
		\mathrm{div}(u\frac{Du}{\sqrt{1+|Du|^2}})=&\frac{|Du|^2}{\sqrt{1+|Du|^2}}+nHu.\nonumber
	\end{align}
	So we have 
	\begin{align}
		\mathrm{div}(S(x-z))-(n-1)\mathrm{div}(u\frac{Du}{\sqrt{1+|Du|^2}})=nP.\nonumber
	\end{align}
	Integrating over $\Omega$, we can apply Theorem \ref{divergence theorem 2} to  get
	\begin{align}
		&	n\int_\Omega Pdx=\int_{\partial\Omega}S(x-z)\cdot\vec{n}d\mathcal{H}^{n-1}-(n-1)\int_{\partial\Omega}u\langle\frac{Du}{\sqrt{1+|Du|^2}},\vec{n} \rangle d\mathcal{H}^{n-1}.\nonumber
	\end{align}

\end{proof}
\begin{remark}\label{about the def of S}
	The tensor $S$ is naturally associated with the variational structure of the constant mean curvature graph equation. Indeed, the equation $\mathrm{div}(\frac{Du}{\sqrt{1+|Du|^2}})=nH$ is the Euler--Lagrange equation of the functional $ I[u]=\int_\Omega
	\left(\sqrt{1+|Du|^2}+nHu\right)dx$; see \cite{Spr07}. For a Lagrangian $ L(u,Du)$, the associated stress-energy tensor is given by
	$
	S_{ij}= L\delta_{ij}
	-D_i u\frac{\partial L}{\partial(D_j u)}.
	$
	This is the tensor arising from domain variations of the variational functional, as in the general variational identity of Pucci and Serrin \cite{PS86}. The Euler--Lagrange equation then implies that $\partial_jS_{ij}=0.$
\end{remark}

\subsection{Serrin-Type Rigidity}\label{Serrin-Type Rigidity}
We prove the following  integral identity analogous to \cite[Proposition 3.3]{JLXZ24}, which is  crucial for getting the Serrin-type rigidity. Such an integral identity was first derived in \cite{MP19} for Serrin's classical problem. 

\begin{prop}\label{identity of N bdry}
Let $u\in C^2(\bar{\Omega}\backslash\Gamma)\cap C^1(\bar{\Omega})\cap W^{2,2}(\Omega)\cap W^{2,1}(T)$ be a solution of (\ref{CMC equ}). Set $V=\frac{Du}{\sqrt{1+|Du|^2}}$. For any constant $\gamma\in(-1,1)$, there is
	\begin{align}\label{bdry identity}
		\int_\Omega(-u)|\mathring{A}|_{g_{M_u}}^2dx=\int_{\Sigma}\frac{\gamma^2-|V|^2}{\sqrt{1-|V|^2}+\sqrt{1-\gamma^2}}\langle H(x-z)-V,\nu \rangle d\mathcal{H}^{n-1}.
	\end{align}
	Here $z\in\mathbb{R}^n$ satisfies $z_n=\frac{\beta}{H}$.
\end{prop}
\begin{proof}
	\textbf{Step 1}:  From Lemma \ref{lpls P},
\begin{align}\label{T1}
	\int_\Omega(-u)|\mathring{A}|_{g_{M_u}}^2dx=&\int_\Omega u(\Delta_{M_u}P)\sqrt{1+|Du|^2}dx\nonumber\\
	=&\int_\Omega u\partial_i(\sqrt{1+|Du|^2}g^{ij}\partial_jP)dx\nonumber\\
	=&\int_{\partial\Omega}u\sqrt{1+|Du|^2}g^{ij}\partial_jP\vec{n}_id\mathcal{H}^{n-1}-\int_\Omega\sqrt{1+|Du|^2}g^{ij}\partial_jP\partial_iudx\nonumber\\
	=&\int_{T}u\sqrt{1+|Du|^2}g^{ij}\partial_jP\vec{n}_id\mathcal{H}^{n-1}-\int_\Omega\sqrt{1+|Du|^2}g^{ij}\partial_jP\partial_iudx.
\end{align}  
The third equality comes from Theorem \ref{divergence theorem 2}. 
  
	Substituting $g^{ij}=\delta_{ij}-\frac{\partial_iu\partial_ju}{1+|Du|^2}$ into the second term of (\ref{T1}), apply Theorem \ref{divergence theorem 1} to get
	\begin{align}
		\int_\Omega\sqrt{1+|Du|^2}g^{ij}\partial_jP\partial_iudx=&\int_\Omega\frac{\langle DP,Du\rangle}{\sqrt{1+|Du|^2}}dx\nonumber\\
		=&\int_{\partial\Omega}P\langle\frac{Du}{\sqrt{1+|Du|^2}},\vec{n} \rangle d\mathcal{H}^{n-1}-\int_\Omega P\mathrm{div}(\frac{Du}{\sqrt{1+|Du|^2}})dx\nonumber\\
		=&\int_{\partial\Omega}P\langle\frac{Du}{\sqrt{1+|Du|^2}},\vec{n} \rangle d\mathcal{H}^{n-1}-nH\int_\Omega Pdx.\nonumber
	\end{align}

\textbf{Step 2}: Using Lemma \ref{Pohozaev} and $u=0$ on $\Sigma$, $\frac{D u}{\sqrt{1+|Du|^2}}\cdot\eta=\beta\ \text{on}\ T$, continue the calculation of Step 1: 
	\begin{align}\label{T2}
	\int_\Omega\sqrt{1+|Du|^2}g^{ij}\partial_jP\partial_iudx
	=&\int_{\Sigma}P\langle\frac{Du}{\sqrt{1+|Du|^2}},\vec{n} \rangle d\mathcal{H}^{n-1}+\beta\int_{T}P d\mathcal{H}^{n-1}\nonumber\\
	-&H\int_{\Sigma}S(x-z)\cdot\vec{n}d\mathcal{H}^{n-1}-H\int_{T}S(x-z)\cdot\vec{n}d\mathcal{H}^{n-1}+(n-1)H\beta\int_{T}u d\mathcal{H}^{n-1}.
	\end{align}
Here we can take any $z\in\mathbb{R}^n$.	
	
For the integrals on $\Sigma$, there is
\begin{align}
	&\int_{\Sigma}P\langle\frac{Du}{\sqrt{1+|Du|^2}},\vec{n} \rangle d\mathcal{H}^{n-1}-H\int_{\Sigma}S(x-z)\cdot\vec{n}d\mathcal{H}^{n-1}\nonumber\\
	=&\int_{\Sigma}\frac{1}{\sqrt{1+|Du|^2}}\langle\frac{Du}{\sqrt{1+|Du|^2}},\nu \rangle d\mathcal{H}^{n-1}-H\int_{\Sigma}[(\sqrt{1+|Du|^2}+nHu)\delta_{ij}-\frac{\partial_iu\partial_ju}{\sqrt{1+|Du|^2}}](x_j-z_j)\nu_id\mathcal{H}^{n-1}.\nonumber
\end{align}	
	On $\Sigma$, by $u=0$ and $Du=\langle Du,\nu\rangle\nu$,
	\begin{align}
		&[(\sqrt{1+|Du|^2}+nHu)\delta_{ij}-\frac{\partial_iu\partial_ju}{\sqrt{1+|Du|^2}}](x_j-z_j)\nu_i\nonumber\\
		=&\sqrt{1+|Du|^2}\langle x-z,\nu\rangle-\frac{\langle Du,\nu\rangle\langle Du,x-z\rangle}{\sqrt{1+|Du|^2}}\nonumber\\
		=&\frac{1}{\sqrt{1+|Du|^2}}\langle x-z,\nu\rangle\nonumber.
	\end{align}
	Thus
	\begin{align}
		&\int_{\Sigma}P\langle\frac{Du}{\sqrt{1+|Du|^2}},\vec{n} \rangle d\mathcal{H}^{n-1}-H\int_{\Sigma}S(x-z)\cdot\vec{n}d\mathcal{H}^{n-1}=\int_{\Sigma}\frac{1}{\sqrt{1+|Du|^2}}\langle\frac{Du}{\sqrt{1+|Du|^2}}-H(x-z),\nu \rangle d\mathcal{H}^{n-1}.\nonumber
	\end{align}
	
	\textbf{Step 3}: Collecting the integral terms on $T$ appearing in (\ref{T1}) and (\ref{T2}) yields
	\begin{align}
	I_T:=	&\int_{T}u\sqrt{1+|Du|^2}g^{ij}\partial_jP\vec{n}_id\mathcal{H}^{n-1}-\beta\int_{T}P d\mathcal{H}^{n-1}+H\int_{T}S(x-z)\cdot\vec{n}d\mathcal{H}^{n-1}-(n-1)H\beta\int_{T}u d\mathcal{H}^{n-1}\nonumber.
	\end{align}
	
From now on we take some $z\in\mathbb{R}^n$ satisfying $z_n=\frac{\beta}{H}$. Combining this with $\beta=\frac{D u}{\sqrt{1+|Du|^2}}\cdot\eta$, we have for $x\in T$, 
	\begin{align}
		&HS(x-z)\cdot\vec{n}-\beta P-(n-1)H\beta u\nonumber\\
		=&H[\delta_{ij}\sqrt{1+|Du|^2}-\frac{\partial_iu\partial_ju}{\sqrt{1+|Du|^2}}](x_j-z_j)\eta_i+nH^2u\langle x-z,\eta\rangle-\beta P-(n-1)H\beta u\nonumber\\
		=&H[\sqrt{1+|Du|^2}\cdot\langle x-z,\eta\rangle-\frac{\langle Du,\eta\rangle\langle Du,x-z\rangle}{\sqrt{1+|Du|^2}}]+nH\beta u-\beta(Hu+\frac{1}{\sqrt{1+|Du|^2}})-(n-1)H\beta u\nonumber\\
		=&\beta \sqrt{1+|Du|^2}-\beta H\langle Du,x-z\rangle-\frac{\beta}{\sqrt{1+|Du|^2}}.\nonumber\\
		=&\beta\langle Du,\frac{Du}{\sqrt{1+|Du|^2}}-H(x-z)\rangle\nonumber.
	\end{align} 
	We note that 
	\begin{align}\label{tangential}
		\langle\frac{Du}{\sqrt{1+|Du|^2}}-H(x-z),\eta\rangle=\beta+H(x_n-z_n)=0.
	\end{align}
So 
\begin{align}
	HS(x-z)\cdot\vec{n}-\beta P-(n-1)H\beta u=&\beta \sum_{i=1}^{n-1}\partial_iu\cdot\big(\frac{\partial_iu}{\sqrt{1+|Du|^2}}-H(x_i-z_i)\big).\nonumber
\end{align}

\textbf{Step 4}: To deal with the first term in $I_T$, compute that 
\begin{align}
		\sqrt{1+|Du|^2}g^{ij}\partial_jP\vec{n}_i=&\big[H\frac{\partial_iu}{\sqrt{1+|Du|^2}}+[-\frac{\partial_ku\partial_{ki}u}{1+|Du|^2}+\frac{\partial_iu\partial_ju\partial_ku\partial_{kj}u}{(1+|Du|^2)^2}]\big]\eta_i\nonumber\\
		=&\big[H\frac{\partial_iu}{\sqrt{1+|Du|^2}}-\frac{\partial_ju}{\sqrt{1+|Du|^2}}\partial_j(\frac{\partial_iu}{\sqrt{1+|Du|^2}})\big]\eta_i\nonumber\\
		=&H\beta+\frac{\partial_ju}{\sqrt{1+|Du|^2}}\partial_j(\frac{\partial_nu}{\sqrt{1+|Du|^2}}).\nonumber
	\end{align}
	Since $\frac{\partial_nu}{\sqrt{1+|Du|^2}}\equiv-\beta$ on $T$, we have for any $j=1,...,n-1$,
	\begin{align}
		\partial_j(\frac{\partial_nu}{\sqrt{1+|Du|^2}})=0\ \ \text{on $T$.}\nonumber
	\end{align}   
	Then on $T$ there is
	\begin{align}
		\sqrt{1+|Du|^2}g^{ij}\partial_jP\vec{n}_i=&H\beta+\frac{\partial_nu}{\sqrt{1+|Du|^2}}\partial_n(\frac{\partial_nu}{\sqrt{1+|Du|^2}})\nonumber\\
		=&H\beta-\beta\big[nH-\sum_{i=1}^{n-1}\partial_i(\frac{\partial_iu}{\sqrt{1+|Du|^2}})\big].\nonumber\\
		=&\beta\big(\sum_{i=1}^{n-1}\partial_i(\frac{\partial_iu}{\sqrt{1+|Du|^2}})-(n-1)H\big).\nonumber\\
		=&\beta \sum_{i=1}^{n-1}\partial_i(\frac{\partial_iu}{\sqrt{1+|Du|^2}}-H(x_i-z_i)).\nonumber
	\end{align}
	Now we apply Theorem \ref{divergence theorem 1} on $T\subset\mathbb{R}^{n-1}$ to get
	\begin{align}
		I_T=&\int_T\beta  \sum_{i=1}^{n-1}u\partial_i(\frac{\partial_iu}{\sqrt{1+|Du|^2}}-H(x_i-z_i))d\mathcal{H}^{n-1}+\int_T\beta \sum_{i=1}^{n-1}\partial_iu\cdot\big(\frac{\partial_iu}{\sqrt{1+|Du|^2}}-H(x_i-z_i)\big)d\mathcal{H}^{n-1}\nonumber\\
		=&\beta\sum_{i=1}^{n-1}\int_T\partial_i\big(u\big(\frac{\partial_iu}{\sqrt{1+|Du|^2}}-H(x_i-z_i)\big)\big)d\mathcal{H}^{n-1}\nonumber\\
		=&\beta\sum_{i=1}^{n-1}\int_\Gamma u\big(\frac{\partial_iu}{\sqrt{1+|Du|^2}}-H(x_i-z_i))\mu_id\mathcal{H}^{n-2}\nonumber\\
		=&0.\nonumber
	\end{align}
The last equality just comes from $u=0$ on $\Gamma$.

	\textbf{Step 5}: Finally,
	from (\ref{tangential}) and Theorem \ref{divergence theorem 1}, we have 
	\begin{align}
		&\int_\Sigma \langle H(x-z)-\frac{Du}{\sqrt{1+|Du|^2}},\nu \rangle d\mathcal{H}^{n-1}\nonumber\\
		=&	\int_\Sigma \langle H(x-z)-\frac{Du}{\sqrt{1+|Du|^2}},\nu \rangle d\mathcal{H}^{n-1}+	\int_T \langle H(x-z)-\frac{Du}{\sqrt{1+|Du|^2}},\eta \rangle d\mathcal{H}^{n-1}\nonumber\\
		=&\int_{\partial\Omega}\langle H(x-z)-\frac{Du}{\sqrt{1+|Du|^2}},\vec{n} \rangle d\mathcal{H}^{n-1}\nonumber\\
		=&\int_\Omega\mathrm{div}(H(x-z)-\frac{Du}{\sqrt{1+|Du|^2}})dx\nonumber\\
		=&0.\nonumber
	\end{align}
	Thus for any constant $\gamma\in(-1,1)$, there is
	\begin{align}
		\int_\Omega(-u)|\mathring{A}|_{g_{M_u}}^2dx=&\int_{\Sigma}\frac{1}{\sqrt{1+|Du|^2}}\langle H(x-z)-\frac{Du}{\sqrt{1+|Du|^2}},\nu \rangle d\mathcal{H}^{n-1}\nonumber\\
		=&\int_{\Sigma}(\sqrt{1-|V|^2}-\sqrt{1-\gamma^2})\langle H(x-z)-V,\nu \rangle d\mathcal{H}^{n-1}\nonumber\\
		=&\int_{\Sigma}\frac{\gamma^2-|V|^2}{\sqrt{1-|V|^2}+\sqrt{1-\gamma^2}}\langle H(x-z)-V,\nu \rangle d\mathcal{H}^{n-1}.\nonumber
	\end{align}
	Here $z\in\mathbb{R}^n$ satisfies $z_n=\frac{\beta}{H}$.	
\end{proof}

We are able to derive the Serrin-type rigidity.
\begin{theorem}\label{Rigidity}
	If the mixed boundary problem (\ref{CMC equ}) together with 
	\begin{align}
		\frac{D u}{\sqrt{1+|Du|^2}}\cdot\nu=\gamma\ \text{on}\ \Sigma\nonumber
	\end{align}
	admits a solution $u\in  C^2(\bar{\Omega}\backslash\Gamma)\cap C^1(\bar{\Omega})\cap W^{2,2}(\Omega)\cap W^{2,1}(T)$ with $u\le 0$ and a constant $\gamma\in(-1,1)$, then the following hold:
	
	(1) $\gamma\in(0,1)$, and $\gamma=\frac{nH|\Omega|-\beta|T|}{|\Sigma|}$.
	
	(2) $u=\frac{\sqrt{1-\gamma^2}}{H}-\frac{\sqrt{1-H^2|x-z|^2}}{H}$, where $z=(z',\frac{\beta}{H})$ for some $z'\in\mathbb{R}^{n-1} $.
	
	(3) $\Omega=B^n_z\big(\frac{\gamma}{H}\big)\cap \mathbb{R}^n_+$, $\Sigma=\partial B^n_z\big(\frac{\gamma}{H}\big)\cap \mathbb{R}^n_+$.
	
	(4) The contact angle of $\Sigma$ with the plane $\partial\mathbb{R}^n_+$ is a constant $\theta\in(0,\pi)$ characterized by  $\cos\theta=-\frac{\beta}{\gamma}$.
	
	(5) The graph $M_u$ is a spherical cap in a right wedge, that is $$M_u=\partial B^{n+1}_{\bar{z}}\big(\frac{1}{H}\big)\cap\big\{(x_1,...,x_n,x_{n+1})\in\mathbb{R}^{n+1}|x_n>0,x_{n+1}<0\big\},$$ where $\bar{z}=(z',\frac{\beta}{H},\frac{\sqrt{1-\gamma^2}}{H})\in\mathbb{R}^{n+1}$.
	
\end{theorem}
\begin{proof}
	\textbf{Step 1}: While $\frac{D u}{\sqrt{1+|Du|^2}}\cdot\nu=\gamma$ holds on $\Sigma$, since $Du=\langle Du,\nu\rangle\nu$ on $\Sigma$, there is
	\begin{align}
		\gamma^2=(\frac{\langle Du,\nu\rangle\nu}{\sqrt{1+|Du|^2}}\cdot\nu)^2=\frac{|Du|^2}{1+|Du|^2}\ \ \text{on $\Sigma$}.\nonumber
	\end{align}
	In this case the integral identity (\ref{bdry identity}) becomes $\int_\Omega(-u)|\mathring{A}|_{g_{M_u}}^2dx=0$. Under the condition $u\le0$, we get $u|\mathring{A}|_{g_{M_u}}^2\equiv0$ in $\Omega$. However, the maximum principle yields that $u<0$ in $\Omega$, so $|\mathring{A}|_{g_{M_u}}^2\equiv0$ in $\Omega$.
	
	Then
	\begin{align}
		&A\equiv Hg_{M_u}.\nonumber
	\end{align}
	Thus $h_{jk}=Hg_{jk}$ for $j,k=1,...,n$, which follows
	\begin{align}
		g^{ij}h_{jk}=Hg^{ij}g_{jk}=H\delta^i_k.\nonumber
	\end{align}
	Since
	\begin{align}
		g^{ij}h_{jk}=(\delta_{ij}-\frac{\partial_iu\partial_ju}{1+|Du|^2})\frac{\partial_{jk}u}{\sqrt{1+|Du|^2}}=\frac{\partial_{ik}u}{\sqrt{1+|Du|^2}}-\frac{\partial_iu\partial_ju\partial_{jk}u}{(1+|Du|^2)^\frac{3}{2}}=\partial_k(\frac{\partial_iu}{\sqrt{1+|Du|^2}}),\nonumber
	\end{align}
	we get $\partial_k(\frac{\partial_iu}{\sqrt{1+|Du|^2}})=H\delta^i_k$. So for each $i=1,...,n$, it holds that $\frac{\partial_iu}{\sqrt{1+|Du|^2}}=H(x_i-z_i)$, where $z_i\in\mathbb{R}$ is a constant. Denoting $z=(z_1,...,z_n)\in\mathbb{R}^n$, there is
	\begin{align}
		\frac{Du}{\sqrt{1+|Du|^2}}=H(x-z),\ x\in\Omega.\nonumber
	\end{align}
	It follows $|H(x-z)|=|\frac{Du}{\sqrt{1+|Du|^2}}|<1$.  And then
	\begin{align}
		Du=\frac{H(x-z)}{\sqrt{1-H^2|x-z|^2}},\ x\in\Omega.\nonumber
	\end{align}
	Integrating, we get 
	\begin{align}
		u(x)=a-\frac{1}{H}\sqrt{1-H^2|x-z|^2},\ x\in\Omega.\nonumber
	\end{align}
	Here $a\in\mathbb{R}$ is a constant. 
	When $x\in T$,\begin{align}
		\beta=\frac{D u}{\sqrt{1+|Du|^2}}\cdot\eta=-\frac{\partial_n u}{\sqrt{1+|Du|^2}}=-H(x_n-z_n)=Hz_n.\nonumber
	\end{align}
	Thus $z_n=\frac{\beta}{H}$.

	\textbf{Step 2}: We have
	\begin{align}
		u(x)=0\Rightarrow|x-z|^2=\frac{1}{H^2}-a^2.\nonumber
	\end{align}
	From $\Sigma\subset\{x\in\mathbb{R}^n_+,u(x)=0\}\subset\{x\in\mathbb{R}^n_+ ,|x-z|^2=\frac{1}{H^2}-a^2\}$, we get $\frac{1}{H^2}>a^2$ because $\Sigma$ is not a single point.
	And if $x\in \Sigma$, then $|x-z|=\sqrt{\frac{1}{H^2}-a^2}$. Thus $u(x)=a-|a|=0.$ So $a\ge0.$
	
	Besides, by $u<0$ in $\Omega$ and $u=0$ on $\Sigma$, there is $D_\nu u\ge0$ on $\Sigma$. Thus $\nu=\frac{x-z}{\sqrt{\frac{1}{H^2}-a^2}}$, and then
	\begin{align}
		\gamma=\frac{D u}{\sqrt{1+|Du|^2}}\cdot\nu=\langle H(x-z),\frac{x-z}{\sqrt{\frac{1}{H^2}-a^2}}\rangle=H\sqrt{\frac{1}{H^2}-a^2}\in(0,1).\nonumber
	\end{align}
	It follows $a=\frac{\sqrt{1-\gamma^2}}{H}$. 	Also we can get
	\begin{align}
		\gamma|\Sigma|=&\int_\Sigma\frac{D u}{\sqrt{1+|Du|^2}}\cdot\nu d\mathcal{H}^{n-1}\nonumber\\
		=&\int_\Omega\mathrm{div}(\frac{D u}{\sqrt{1+|Du|^2}})dx-\int_T\frac{D u}{\sqrt{1+|Du|^2}}\cdot\eta d\mathcal{H}^{n-1}=nH|\Omega|-\beta|T|.\nonumber
	\end{align}
	So it can be characterized that $\gamma=\frac{nH|\Omega|-\beta|T|}{|\Sigma|}$.

\textbf{Step 3}:	Since $u<0$ in $\Omega$, $u=0$ on $\bar{\Sigma}$, and $\partial\Omega=\bar{\Sigma}\cup\bar{T}$, we have
	\begin{align}
		&\Omega\subset B^n_z\big(\frac{\gamma}{H}\big)\cap \mathbb{R}^n_+,\ \partial\Omega\cap(B^n_z\big(\frac{\gamma}{H}\big)\cap \mathbb{R}^n_+)=\emptyset.\nonumber
	\end{align}  
	Then $\Omega$ is relatively open and closed in the connected set $B^n_z\big(\frac{\gamma}{H}\big)\cap \mathbb{R}^n_+$. Thus 
		\begin{align}
		&\Omega=B^n_z\big(\frac{\gamma}{H}\big)\cap \mathbb{R}^n_+,\ \ \Sigma=\{x\in\mathbb{R}^n_+ ,|x-z|=\frac{\gamma}{H}
		\}.\nonumber
	\end{align}
What's more,
	\begin{align}
		M_u=&\{(x,\frac{\sqrt{1-\gamma^2}}{H}-\frac{1}{H}\sqrt{1-H^2|x-z|^2})|x\in B^n_z\big(\frac{\gamma}{H}\big)\cap \mathbb{R}^n_+\}\nonumber\\
		=&\partial B^{n+1}_{(z,\frac{\sqrt{1-\gamma^2}}{H})}\big(\frac{1}{H}\big)\cap\big\{(x_1,...,x_n,x_{n+1})\in\mathbb{R}^{n+1}|x_n>0,x_{n+1}<0\big\}.\nonumber
	\end{align}

	By (\ref{compatibility at the edge}), the contact angle of $\Sigma$ with the plane $\partial\mathbb{R}^n_+$ is a constant $\theta$ characterized by $\cos\theta=-\frac{\beta}{\gamma}$. If $\beta\in(0,1)$, we get $\cos\theta<0$, then $\theta\in(\frac{\pi}{2},\pi)$. If $\beta=0$, then $\cos\theta=0$ and $\theta=\frac{\pi}{2}$. If $\beta\in(-1,0)$, it becomes $\cos\theta>0$ and $\theta\in(0,\frac{\pi}{2})$.
	Now we complete the proof.
\end{proof}

\subsection{Alexandrov-Type Rigidity}\label{Alexandrov-Type Rigidity}

Recall the definition of the reference geometric quantities $\bar{q}_\beta, H_\beta, \theta_\beta$ defined in Section \ref{Introduction}. We will derive another integral identity.
This integral identity connects the geometry of $M_u$ and $\Sigma$ and expresses a balance between the interior deviation from umbilicity, the oscillation of the boundary normal component, the mean curvature deficit, and the contact-angle deficit. It can be viewed as the CMC equation version of \cite[Proposition 3.4]{JLXZ24}.
\begin{prop}\label{integral identity concerns with the mean curvature}
Let $u\in C^2(\bar{\Omega}\backslash\Gamma)\cap C^1(\bar{\Omega})\cap W^{2,2}(\Omega)\cap W^{2,1}(T)$ be a solution of (\ref{CMC equ}). For any fixed $\beta\in(-1,\min\{1,\frac{nH|\Omega|}{|T|}\})$ with $\beta\not=0$, there is	\begin{align}
		\frac{1}{n-1}\int_\Omega|\mathring{A}|_{g_{M_u}}^2dx+H_\beta\int_\Sigma(q-\bar{q}_\beta)^2d\mathcal{H}^{n-1}=	\int_\Sigma(H_\beta-H_\Sigma)q^2d\mathcal{H}^{n-1}+\frac{\beta^2}{n-1}\int_\Gamma\tan\theta-\tan\theta_\beta d\mathcal{H}^{n-2}.\nonumber
	\end{align}
	While $\beta=0$, the same identity holds with the integral over $\Gamma$ omitted.
\end{prop}
\begin{proof}
\textbf{Step 1}: From Theorem \ref{divergence theorem 2}, we have
\begin{align}
	\int_\Omega|\mathring{A}|_{g_{M_u}}^2dx=&\int_\Omega-(\Delta_{M_u}P)\sqrt{1+|Du|^2}dx\nonumber\\
	=&\int_\Omega-\partial_i(\sqrt{1+|Du|^2}g^{ij}\partial_jP)dx\nonumber\\
	=&-\int_T\sqrt{1+|Du|^2}g^{ij}\partial_jP\eta_id\mathcal{H}^{n-1}-\int_\Sigma\sqrt{1+|Du|^2}g^{ij}\partial_jP\nu_id\mathcal{H}^{n-1}\nonumber.
\end{align}
From Step 4 in the proof of Proposition \ref{identity of N bdry}, we have on $T$,
\begin{align}
	\sqrt{1+|Du|^2}g^{ij}\partial_jP\eta_i=&\beta\big(\sum_{i=1}^{n-1}\partial_i(\frac{\partial_iu}{\sqrt{1+|Du|^2}})-(n-1)H\big).\nonumber
\end{align}
Thus by Theorem \ref{divergence theorem 1},
\begin{align}
	\int_T\sqrt{1+|Du|^2}g^{ij}\partial_jP\eta_id\mathcal{H}^{n-1}=&\beta\int_T\sum_{i=1}^{n-1}\partial_i(\frac{\partial_iu}{\sqrt{1+|Du|^2}})d\mathcal{H}^{n-1}-(n-1)H\beta|T|\nonumber\\
	=&\beta\int_\Gamma\sum_{i=1}^{n-1}\frac{\partial_iu}{\sqrt{1+|Du|^2}}\mu_id\mathcal{H}^{n-2}-(n-1)H\beta|T|\nonumber.
\end{align}
In addition, if $\beta\not=0$, we can  get
\begin{align}
		\int_T\sqrt{1+|Du|^2}g^{ij}\partial_jP\eta_id\mathcal{H}^{n-1}=-\beta^2\int_\Gamma\tan\theta d\mathcal{H}^{n-2}-(n-1)H\beta|T|\nonumber.
\end{align}	from (\ref{compatibility at the edge}) and (\ref{compatibility at the edge 2}).
	
\textbf{Step 2}: On $\Sigma$, since $Du=\langle Du,\nu\rangle\nu$, there is
\begin{align}
	\sqrt{1+|Du|^2}g^{ij}\partial_jP\nu_i
	=&\sqrt{1+|Du|^2}\langle DP,\nu\rangle-\frac{\langle DP,Du\rangle\langle Du,\nu\rangle}{\sqrt{1+|Du|^2}}
	=\frac{D_\nu P}{\sqrt{1+|Du|^2}}.\nonumber
\end{align}
Choose an orthonormal frame of $\Sigma$ and denote it to be $\{E_i\}^{n-1}_{i=1}$. On $\Sigma$, since $u=0$, there is $D_{E_i}u=0,i=1,...,n-1.$ Therefore
\begin{align}\label{Dnu u on Sigma}
	D_\nu(|Du|^2)=2[\sum\limits_{i=1}^{n-1}D_{E_i}uD_\nu D_{E_i}u+D_\nu uD_\nu D_\nu u]=2D_\nu uD_\nu D_\nu u.
\end{align} 
Thus on $\Sigma$,
\begin{align}
\frac{D_\nu P}{\sqrt{1+|Du|^2}}=\frac{1}{\sqrt{1+|Du|^2}}[HD_\nu u+D_\nu(\frac{1}{\sqrt{1+|Du|^2}})]
=\frac{HD_\nu u}{\sqrt{1+|Du|^2}}-\frac{D_\nu uD_\nu D_\nu u}{(1+|Du|^2)^2}.\nonumber
\end{align}
	
On the other hand, on $\Sigma$ there is
\begin{align}
	nH=&\mathrm{div}(\frac{Du}{\sqrt{1+|Du|^2}})\nonumber\\
	=&\sum\limits_{i=1}^{n-1}\langle D_{E_i}\frac{Du}{\sqrt{1+|Du|^2}},E_i\rangle+\langle D_\nu \frac{Du}{\sqrt{1+|Du|^2}},\nu\rangle\nonumber\\
	=&\langle\frac{Du}{\sqrt{1+|Du|^2}},\nu\rangle\sum\limits_{i=1}^{n-1}\langle D_{E_i}\nu,E_i \rangle+\langle D_\nu \frac{Du}{\sqrt{1+|Du|^2}},\nu\rangle\nonumber\\
	=&(n-1)\langle\frac{Du}{\sqrt{1+|Du|^2}},\nu\rangle H_\Sigma+\frac{D_\nu D_\nu u}{(1+|Du|^2)^\frac{3}{2}}.\nonumber
\end{align}
In the last equality we use (\ref{Dnu u on Sigma}) and $|Du|=|D_\nu u|$.

	So  on $\Sigma$ we have
	\begin{align}
		\frac{D_\nu P}{\sqrt{1+|Du|^2}}=&(n-1)[\frac{|D_\nu u|^2}{1+|Du|^2}H_\Sigma-\frac{D_\nu u}{\sqrt{1+|Du|^2}}H].\nonumber
	\end{align}
	
	Now, if $\beta\not=0$, we get
	\begin{align}
		\frac{1}{n-1}\int_\Omega|\mathring{A}|_{g_{M_u}}^2dx=\int_\Sigma[\frac{D_\nu u}{\sqrt{1+|Du|^2}}H-\frac{|D_\nu u|^2}{1+|Du|^2}H_\Sigma]d\mathcal{H}^{n-1}
		+\frac{\beta^2}{n-1}\int_\Gamma\tan\theta d\mathcal{H}^{n-2}+H\beta|T|.\nonumber
	\end{align}
	And $$\frac{1}{n-1}\int_\Omega|\mathring{A}|_{g_{M_u}}^2dx=\int_\Sigma[\frac{D_\nu u}{\sqrt{1+|Du|^2}}H-\frac{|D_\nu u|^2}{1+|Du|^2}H_\Sigma]d\mathcal{H}^{n-1}$$ when $\beta=0$.
	
	\textbf{Step 3}: 
	We have
	\begin{align}
		\int_\Sigma q^2d\mathcal{H}^{n-1}
		&=\int_\Sigma(q-\bar{q}_\beta)^2+\bar{q}_\beta^2+2\bar{q}_\beta(q-\bar{q}_\beta)d\mathcal{H}^{n-1}=\int_\Sigma(q-\bar{q}_\beta)^2d\mathcal{H}^{n-1}+\bar{q}_\beta\int_\Sigma qd\mathcal{H}^{n-1}.\nonumber
	\end{align}
	Then 
	\begin{align}
		H\int_\Sigma qd\mathcal{H}^{n-1}=H_\beta\int_\Sigma q^2d\mathcal{H}^{n-1}- H_\beta\int_\Sigma(q-\bar{q}_\beta)^2d\mathcal{H}^{n-1}.\nonumber
	\end{align}

Thus when $\beta\not=0$,
	\begin{align}
		\frac{1}{n-1}\int_\Omega|\mathring{A}|_{g_{M_u}}^2dx=&\int_\Sigma qH-q^2H_\Sigma d\mathcal{H}^{n-1}+\frac{\beta^2}{n-1}\int_\Gamma\tan\theta-\tan\theta_\beta d\mathcal{H}^{n-2}\nonumber\\
		=&\int_\Sigma(H_\beta-H_\Sigma)q^2d\mathcal{H}^{n-1}-H_\beta\int_\Sigma(q-\bar{q}_\beta)^2d\mathcal{H}^{n-1}+\frac{\beta^2}{n-1}\int_\Gamma\tan\theta-\tan\theta_\beta d\mathcal{H}^{n-2}.\nonumber
	\end{align}
	And when $\beta=0$, 
	\begin{align}
		\frac{1}{n-1}\int_\Omega|\mathring{A}|_{g_{M_u}}^2dx=\int_\Sigma(H_\beta-H_\Sigma)q^2d\mathcal{H}^{n-1}-H_\beta\int_\Sigma(q-\bar{q}_\beta)^2d\mathcal{H}^{n-1}.\nonumber
	\end{align}
	This yields the conclusion.
	
\end{proof}
From this identity, we can get the Alexandrov-type rigidity result.
\begin{theorem}
Fix $\beta\in(-1,\min\{1,\frac{nH|\Omega|}{|T|}\})$; assume $\Sigma$ is a capillary hypersurface that meets $\partial\mathbb{R}^n_+$ with the constant contact angle $\theta\equiv\theta_\beta$ and the constant mean curvature $H_\Sigma$.  If (\ref{CMC equ}) admits a solution $u\in  C^2(\bar{\Omega}\backslash\Gamma)\cap C^1(\bar{\Omega})\cap W^{2,2}(\Omega)\cap W^{2,1}(T)$,   then the following hold:

(1) $H_\Sigma\equiv H_\beta$.

(2)  $\frac{D_\nu u}{\sqrt{1+|Du|^2}}=\bar{q}_\beta$ on $\Sigma$.

(3) $u=\frac{\sqrt{1-\bar{q}_\beta^2}}{H}-\frac{\sqrt{1-H^2|x-z|^2}}{H}$, where $z=(z',\frac{\beta}{H})$ for some $z'\in\mathbb{R}^{n-1} $. 

(4) $\Omega=B^n_z\big(\frac{\bar{q}_\beta}{H}\big)\cap \mathbb{R}^n_+$, $\Sigma=\partial B^n_z\big(\frac{\bar{q}_\beta}{H}\big)\cap \mathbb{R}^n_+$.

(5) The graph $M_u$ is a spherical cap in a right wedge, that is $$M_u=\partial B^{n+1}_{\bar{z}}\big(\frac{1}{H}\big)\cap\{(x_1,...,x_n,x_{n+1})\in\mathbb{R}^{n+1}|x_n>0,x_{n+1}<0\},$$ where $\bar{z}=(z',\frac{\beta}{H},\frac{\sqrt{1-\bar{q}_\beta^2}}{H})\in\mathbb{R}^{n+1}$.
\end{theorem}
\begin{proof}
\textbf{Step 1}: If $\Sigma$ is a capillary surface that meets $\partial\mathbb{R}^n_+$ with the constant contact angle $\theta\equiv\theta_\beta$ and the constant mean curvature $H_\Sigma$, by \cite[Proposition 4.1]{JXZ23}, we have 
\begin{align}
	&\int_\Sigma\langle \nu,e_n\rangle d\mathcal{H}^{n-1}=|T|.\label{Mink-1}\\
	&\int_\Sigma(n-1)H_\Sigma\langle \nu,e_n\rangle d\mathcal{H}^{n-1}=\sin\theta_\beta |\Gamma|\label{Mink-2}.\\
	&\int_\Sigma1-\cos\theta_\beta\langle\nu,e_n\rangle-H_\Sigma\langle x,\nu\rangle d\mathcal{H}^{n-1}=0.\label{Mink-3}
\end{align}
Since $H_\Sigma$ is a constant, (\ref{Mink-1}) and (\ref{Mink-3}) give 
\begin{align}
	|\Sigma|=&\int_\Sigma\cos\theta_\beta\langle\nu,e_n\rangle+H_\Sigma\langle x,\nu\rangle d\mathcal{H}^{n-1}\nonumber\\
	=&\cos\theta_\beta\cdot|T|+H_\Sigma\int_{\partial\Omega}\langle x,\vec{n}\rangle d\mathcal{H}^{n-1}\nonumber\\
	=&\cos\theta_\beta\cdot|T|+H_\Sigma\int_{\Omega}\mathrm{div}x dx\nonumber\\
	=&\cos\theta_\beta\cdot|T|+nH_\Sigma |\Omega|.\nonumber
\end{align}
From (\ref{Mink-1}), (\ref{Mink-2}) and the definition of $\theta_\beta$, 
\begin{align}
	\cos\theta_\beta\cdot|T|=\cot\theta_\beta\cdot\sin\theta_\beta\cdot|T|
	=-\frac{|\Gamma|\beta}{(n-1)H|T|}\cdot\frac{(n-1)H_\Sigma|T|^2}{|\Gamma|}
	=-\frac{\beta H_\Sigma |T|}{H}.\nonumber
\end{align}
So  $H_\Sigma=\frac{H|\Sigma|}{nH|\Omega|-\beta|T|}=H_\beta$.

\textbf{Step 2}: Now we have $\theta\equiv\theta_\beta$ and $H_\Sigma\equiv H_\beta$. From Proposition \ref{integral identity concerns with the mean curvature}, it follows that $\frac{D_\nu u}{\sqrt{1+|Du|^2}}=\bar{q}_\beta$ on $\Sigma$, and $|\mathring{A}|_{g_{M_u}}^2=0$. Following Step 1 and Step 2 in the proof of Theorem \ref{Rigidity}, we get $\Sigma\subset\{x\in\mathbb{R}^n_+ ,|x-z|^2=\frac{1}{H^2}-a^2\}$, and  $u=	a-\frac{1}{H}\sqrt{1-H^2|x-z|^2}$, where $z=(z',\frac{\beta}{H})$ for some $z'\in\mathbb{R}^{n-1} $ and $a>0$.  Since $\frac{D_\nu u}{\sqrt{1+|Du|^2}}=\bar{q}_\beta>0$, we know $\nu=\frac{x-z}{\sqrt{\frac{1}{H^2}-a^2}}$. Then
\begin{align}
	\bar{q}_\beta=\frac{D u}{\sqrt{1+|Du|^2}}\cdot\nu=\langle H(x-z),\frac{x-z}{\sqrt{\frac{1}{H^2}-a^2}}\rangle=H\sqrt{\frac{1}{H^2}-a^2}.\nonumber
\end{align}
So $a=\frac{\sqrt{1-\bar{q}_\beta^2}}{H}.$

From (\ref{compatibility at the edge}), $|\beta|=|\bar{q}_\beta\cos\theta_\beta|<\bar{q}_\beta$. So we have $\partial B^n_z\big(\frac{\bar{q}_\beta}{H}\big)\cap \mathbb{R}^n_+\not=\emptyset$.  Because $\Sigma\subset\partial B^n_z\big(\frac{\bar{q}_\beta}{H}\big)\cap \mathbb{R}^n_+$ and $\Sigma=\bar{\Sigma}\cap\mathbb{R}^n_+$, $\Sigma$ is relatively open and closed in the connected set $\partial B^n_z\big(\frac{\bar{q}_\beta}{H}\big)\cap \mathbb{R}^n_+$. Thus $\Sigma=\partial B^n_z\big(\frac{\bar{q}_\beta}{H}\big)\cap \mathbb{R}^n_+$. By $\partial\Omega=\bar{\Sigma}\cup\bar{T}$ and $\nu=\frac{x-z}{\frac{\bar{q}_\beta}{H}}$, we get $\Omega=B^n_z\big(\frac{\bar{q}_\beta}{H}\big)\cap \mathbb{R}^n_+$. 

What's more,
\begin{align}
	M_u=&\{(x,\frac{\sqrt{1-\bar{q}_\beta^2}}{H}-\frac{1}{H}\sqrt{1-H^2|x-z|^2})|x\in B^n_z\big(\frac{\bar{q}_\beta}{H}\big)\cap \mathbb{R}^n_+\}\nonumber\\
	=&\partial B^{n+1}_{(z,\frac{\sqrt{1-\bar{q}_\beta^2}}{H})}\big(\frac{1}{H}\big)\cap\big\{(x_1,...,x_n,x_{n+1})\in\mathbb{R}^{n+1}|x_n>0,x_{n+1}<0\big\}.\nonumber
\end{align}

\end{proof}

	\section{Quantitative Stability}\label{Quantitative Stability}

In this section, we only focus on domains satisfying (\ref{Serrin Condition}) and (\ref{acute angle}), and set the boundary value $\beta\in(-\cos\theta_0,0)$ in (\ref{CMC equ}). 
	\begin{remark}\label{sign of u}
	The solution $u\in C^2(\bar{\Omega}\backslash\Gamma)\cap C^{1}(\bar{\Omega})\cap W^{2,2}(\Omega)\cap W^{2,1}(T)$ of (\ref{CMC equ}) satisfies Definition \ref{weak solution}. If $\beta<0$, then taking $\varphi=u_+=\max\{u,0\}$ in (\ref{weak solution identity}), we have  
	\begin{align}
		0\le	\int_{\{x\in\Omega,u(x)>0\}}\frac{|Du|^2}{\sqrt{1+|Du|^2}}dx+nH\int_{\{x\in\Omega,u(x)>0\}}udx-\beta \int_{\{x\in T,u(x)>0\}}ud\mathcal{H}^{n-1}=0.\nonumber
	\end{align}
Thus $\int_{\{x\in\Omega,u(x)>0\}}udx=0$,	which yields $u\le0$  in $\bar\Omega$ since $u$ is continuous in $\bar\Omega$.
\end{remark}

\subsection{A Geometric Bound for Classical Solution}\label{A Geometric Bound for Classical Solution}	
We begin with the following geometric lower bound estimate for $-u$, which is adapted from  \cite[Lemma 4.2]{MP24} and \cite[Proposition 4.4]{JLXZ24}.
\begin{lemma}\label{lower bound of -u}
	\begin{align}
		-u(x)\ge\frac{1}{2}Hd_{\partial\Omega}(x)^2,\ \forall x\in\bar{\Omega}.\nonumber
	\end{align}
\end{lemma}
\begin{proof}
	If $x\in\partial\Omega$, because $d_{\partial\Omega}(x)=0$, we get the conclusion trivially from $u\le0$  in $\Omega$. If $x\in\mathring{\Omega}$, take any $s\in(0,d_{\partial\Omega}(x))$, in $B_x(s)$ there is
	\begin{align}
		nH\mathcal{H}^n(B_x(s))=&\int_{B_x(s)}\mathrm{div}(\frac{Du}{\sqrt{1+|Du|^2}})dx\nonumber\\=&\int_{\partial B_x(s)}\frac{Du}{\sqrt{1+|Du|^2}}\cdot\vec{n}_{\partial B_x(s)}d\mathcal{H}^{n-1}< \mathcal{H}^{n-1}(\partial B_x(s)).\nonumber
	\end{align}
	Thus $Hs<1$. So we can define the function
	\begin{align}
		f(y)=\frac{\sqrt{1-H^2s^2}-\sqrt{1-H^2|y-x|^2}}{H},\ y\in B_x(s).\nonumber
	\end{align}
	It satisfies
	\begin{align}
		\mathrm{div}(\frac{Df}{\sqrt{1+|Df|^2}})=nH\ \text{in}\ B_x(s),\ \ f=0 \ \text{on}\ \partial B_x(s).\nonumber
	\end{align}
	Since $\mathrm{div}(\frac{Du}{\sqrt{1+|Du|^2}})=nH$ in $B_x(s)$, and $u\le0$ on $\partial B_x(s)$, from \cite[Theorem 10.1]{GT}  we get $u\le f$ in $\overline{B_x(s)}$. Especially $$-u(x)\ge\frac{1-\sqrt{1-H^2s^2}}{H}\ge\frac{1}{2}Hs^2.$$ 
	Let $s\rightarrow d_{\partial\Omega}(x)$, we get $-u(x)\ge \frac{1}{2}Hd_{\partial\Omega}(x)^2.$	
\end{proof}

\subsection{Control the Deviation of Horizontal Normal Vector Field}\label{Control the Deviation of Horizontal Normal Vector Field}
Imitating \cite{CDXY}, we	fix $$z_0=\frac{1}{|\Omega|}\big(\int_\Omega xdx-\frac{1}{H}\int_\Omega\frac{Du}{\sqrt{1+|Du|^2}}dx\big).$$
	Let
	\begin{align}
		V=\frac{Du(x)}{\sqrt{1+|Du(x)|^2}},\ W=H(x-z_0),\ x\in\mathbb{R}^n.\nonumber
	\end{align}
	$V$ represents the horizontal component of the unit outer normal vector of $M_u$, and $W$ is the horizontal component of the unit outer normal vector of the  spherical graph centered at $z_0$ with the radius $\frac{1}{H}$.
	
	\begin{prop}\label{interpolation for F}
		Denote $F=V-W$. Then there is
		\begin{align}
			&|F|_{L^2(\Omega)}\le C_1\mathcal{D}_*^\frac{1}{2},\ \ \ |F|_{L^\infty(\Omega)}\le C_2\mathcal{D}_*^\frac{\alpha_0}{n+2\alpha_0}.  \nonumber
		\end{align}
	$C_1$ depends on $n,\Omega,M,H$; $C_2$ depends on $n,\alpha_0,\Omega,M,H$.
	\end{prop}
	\begin{proof}
		\textbf{Step 1}: Write $F=(F_1,...,F_n)$, $\mathring{h}_{ij}=h_{ij}-Hg_{ij}$. The computation in the proof of Theorem \ref{Rigidity} shows that $\partial_jF_i=g^{ik}\mathring{h}_{kj}.$ Denoting $w=\sqrt{1+|Du|^2}$, there is
		\begin{align}
			|DF|^2=&\sum_{i,j=1}^{n}(\partial_jF_i)^2
			=\sum_{i,j=1}^{n}(\mathring{h}_{ij}-\frac{u_i}{w^2}(\sum_{k=1}^{n}u_k\mathring{h}_{kj}))^2
			=\sum_{j=1}^{n}\big[\sum_{i=1}^{n}\mathring{h}_{ij}^2-\frac{w^2+1}{w^4}(\sum_{k=1}^{n}u_k\mathring{h}_{kj})^2\big]\nonumber\\
			\le&\sum_{j=1}^{n}\big[\sum_{i=1}^{n}\mathring{h}_{ij}^2-\frac{1}{w^2}(\sum_{i=1}^{n}u_i\mathring{h}_{ij})^2\big]
			=\sum_{i,j,l=1}^{n}g^{il}\mathring{h}_{ij}\mathring{h}_{lj}.\label{|DF| norm}
		\end{align}
		Since $g^{-1}$ is a positive definite matrix, we can write $g^{il}=\sum\limits_{r=1}^{n}c_r^ic_r^l$. Then
		\begin{align}
			\sum_{i,j,l=1}^{n}g^{il}\mathring{h}_{ij}\mathring{h}_{lj}=\sum_{i,j,l=1}^{n}\sum\limits_{r=1}^{n}c_r^ic_r^l\mathring{h}_{ij}\mathring{h}_{lj}=\sum\limits_{r=1}^{n}\sum\limits_{j=1}^{n}(c_r^i\mathring{h}_{ij})^2.\nonumber
		\end{align}
		Denote $X_r=(X_{r1},...,X_{rn})$ with $X_{rj}=c_r^i\mathring{h}_{ij}$. We have 
		\begin{align}
			w^2g^{jm}X_{rj}X_{rm}=(1+|Du|^2)|X_r|^2-\langle Du,X_r\rangle^2\ge |X_r|^2.\label{Xr norm}
		\end{align}
		Thus from (\ref{|DF| norm}) and (\ref{Xr norm}),
		\begin{align}\label{DF and A}
			|DF|^2\le \sum\limits_{r=1}^{n}|X_r|^2\le \sum\limits_{r=1}^{n}w^2g^{jm}c_r^i\mathring{h}_{ij}c_r^l\mathring{h}_{lm}=w^2g^{jm}g^{il}\mathring{h}_{ij}\mathring{h}_{lm}=w^2|\mathring{A}|_{g_{M_u}}^2\le(1+M^2)|\mathring{A}|_{g_{M_u}}^2.
		\end{align}
		
		Under the choice of $z_0=\frac{1}{|\Omega|}\big(\int_\Omega xdx-\frac{1}{H}\int_\Omega\frac{Du}{\sqrt{1+|Du|^2}}dx\big)$, we have that 	
		\begin{align}
			\int_\Omega Fdx=\int_\Omega Vdx-H\int_\Omega xdx+H|\Omega|z_0=0.\nonumber
		\end{align}
		By Lemma \ref{Lemma 3.1}, there exists some constant $C(n,\Omega)$, such that
		\begin{align}
			&\int_\Omega |F|^2dx\le C(n,\Omega)\int_\Omega |d^s_{\partial\Omega}DF|^2dx,\  \ s=0,1.\nonumber
		\end{align}

		Combining with (\ref{DF and A}), we get 
		\begin{align}\label{L2 F and A}
			|F|_{L^2(\Omega)}\le C(n,\Omega,M)\big(\int_\Omega d^{2s}_{\partial\Omega}|\mathring{A}|_{g_{M_u}}^2dx\big)^\frac{1}{2},\  \ s=0,1.
		\end{align}
		
		\textbf{Step 2}: 
		Denote $\mathcal{A}(X)=\frac{X}{\sqrt{1+|X|^2}},\  X\in\mathbb{R}^n$. Then $$D\mathcal{A}(X)=\frac{1}{\sqrt{1+|X|^2}}I-\frac{1}{(1+|X|^2)^\frac{3}{2}}XX^T.$$
		For any $X\in\mathbb{R}^n$,
		\begin{align}
			||D\mathcal{A}(X)||:=\sup\limits_{Y\in \mathbb{R}^n\backslash\{0\},|Y|=1}|Y^TD\mathcal{A}(X)Y|=\sup\limits_{Y\in \mathbb{R}^n\backslash\{0\},|Y|=1} \frac{|Y|^2}{\sqrt{1+|X|^2}}-\frac{\langle Y,X\rangle^2}{(1+|X|^2)^\frac{3}{2}}\le\frac{1}{(1+|X|^2)^\frac{1}{2}}\le1.\nonumber
		\end{align}	
		
		For the constant $\alpha_0$,  for any $x,y\in\Omega$, $x\not=y$, there is 
		\begin{align}
			\frac{|V(x)-V(y)|}{|x-y|^{\alpha_0}}=\frac{|\mathcal{A}(Du(x))-\mathcal{A}(Du(y))|}{|x-y|^{\alpha_0}}\le\frac{|Du(x)-Du(y)|}{|x-y|^{\alpha_0}}\le [Du]_{0,\alpha_0;\Omega}\le M.\nonumber
		\end{align}
		And	\begin{align}
			\frac{|W(x)-W(y)|}{|x-y|^{\alpha_0}}=H|x-y|^{1-\alpha_0}\le H\cdot\mathrm{diam}(\Omega)^{1-\alpha_0}.\nonumber
		\end{align}			
		So we have
		\begin{align}
			[F]_{0,\alpha_0;\Omega}\le[V]_{0,\alpha_0;\Omega}+[W]_{0,\alpha_0;\Omega}\le M+H\cdot\mathrm{diam}(\Omega)^{1-\alpha_0}.\nonumber
		\end{align} 
		
	Since $\int_\Omega Fdx=0$, for any $x\in\Omega$, 
		\begin{align}
			|F(x)|=\big|\frac{1}{|\Omega|}\int_\Omega F(x)-F(y)dy\big|\le\frac{1}{|\Omega|}\int_\Omega\frac{|F(x)-F(y)|}{|x-y|^{\alpha_0}}dy\cdot\mathrm{diam}(\Omega)^{\alpha_0}\le \mathrm{diam}(\Omega)^{\alpha_0}\cdot[F]_{0,\alpha_0;\Omega}\nonumber.
		\end{align}
		This implies
		\begin{align}
			|F|_{0,\alpha_0;\Omega}=|F|_{L^\infty(\Omega)}+[F]_{0,\alpha_0;\Omega}\le(1+\mathrm{diam}(\Omega)^{\alpha_0}) [F]_{0,\alpha_0;\Omega}\le(1+\mathrm{diam}(\Omega)^{\alpha_0})(M+H\cdot\mathrm{diam}(\Omega)^{1-\alpha_0}).\nonumber
		\end{align}
	Apply Lemma \ref{interpolation} to $|F|$, we get
		\begin{align}\label{L inf F and A}
			|F|_{L^\infty(\Omega)}\le C(n,\alpha_0,\Omega)|F|_{0,\alpha_0;\Omega}^\frac{n}{n+2\alpha_0}|F|^\frac{2\alpha_0}{n+2\alpha_0}_{L^2(\Omega)}\le C(n,\alpha_0,\Omega,M,H)\big(\int_\Omega d^{2s}_{\partial\Omega}|\mathring{A}|_{g_{M_u}}^2dx\big)^\frac{\alpha_0}{n+2\alpha_0},\  \ s=0,1.
		\end{align}
		
		\textbf{Step 3}: 		Write $z_0=(z_0',(z_0)_n)$ with $z_0'\in\mathbb{R}^{n-1}$,
	and set $\hat{z}=(z_0',\frac{\beta}{H})$. From Proposition \ref{identity of N bdry}, we have
	
	\begin{align}
		\int_\Omega(-u)|\mathring{A}|_{g_{M_u}}^2dy=\int_{\Sigma}\frac{\bar{q}_\beta^2-|V|^2}{\sqrt{1-|V|^2}+\sqrt{1-\bar{q}_\beta^2}}\langle H(y-\hat{z})-V,\nu \rangle d\mathcal{H}^{n-1}.\nonumber
	\end{align}
	Here $V=\frac{Du}{\sqrt{1+|Du|^2}}$.	
	
	For any $y\in\Sigma$, there is
	\begin{align}
		&|H(y_i-\hat{z}_i)-V_i|
		\le\frac{H}{|\Omega|}\int_\Omega|y_i-x_i|dx+\frac{1}{|\Omega|}\int_\Omega|V_i|dx_i+|V_i|
		\le H\cdot\mathrm{diam}(\Omega)+2,\ \forall i=1,...,n-1.\nonumber\\
		&|H(y_n-\frac{\beta}{H})-V_n|\le H|y_n|+|\beta|+|V_n|\le H\cdot\mathrm{diam}(\Omega)+2.\nonumber
	\end{align}
	Because $|\bar{q}_\beta|\le |q|_{L^\infty(\Sigma)}\le\frac{M}{\sqrt{1+M^2}}$, then
	\begin{align}
		\int_{\Sigma}\frac{\bar{q}_\beta^2-|V|^2}{\sqrt{1-|V|^2}+\sqrt{1-\bar{q}_\beta^2}}\langle H(y-\hat{z})-V,\nu \rangle d\mathcal{H}^{n-1}\le n\sqrt{1+M^2}(H\cdot\mathrm{diam}(\Omega)+2)\cdot\mathcal{D}_S.\nonumber
	\end{align}

	From Lemma \ref{lower bound of -u}, we get
	\begin{align}\label{control traceless Hessian of Serrin case}
		&\int_\Omega d_{\partial\Omega}(x)^2|\mathring{A}|_{g_{M_u}}^2dy\le \frac{2}{H}\int_\Omega(-u)|\mathring{A}|_{g_{M_u}}^2dy\le \frac{2n\sqrt{1+M^2}(H\cdot\mathrm{diam}(\Omega)+2)}{H}\cdot\mathcal{D}_S.
	\end{align}
Since $\beta\in(-\cos\theta_0,0)$, there is $H_\beta>0$.	From Proposition \ref{integral identity concerns with the mean curvature}, we have 
	\begin{align}\label{control traceless Hessian of Alexandrov case}
		\int_\Omega|\mathring{A}|_{g_{M_u}}^2dx\le(n-1)\mathcal{D}_A.
	\end{align}
Now (\ref{L2 F and A}), (\ref{L inf F and A}), (\ref{control traceless Hessian of Serrin case}), (\ref{control traceless Hessian of Alexandrov case}) give the final conclusion.

	\end{proof}
	\begin{remark}\label{the meaning of F}
		We emphasize that the $L^\infty$-estimate for $F$ in Proposition \ref{interpolation for F} provides more than a uniform bound. It gives a quantitative smallness estimate in terms of the deficit. Here we make use of the global $C^{1,\alpha_0}$ bound for the solution, which is an additional ingredient compared with the gradient estimate arguments in \cite{MP24},\cite{JLXZ24} and \cite{CDXY}.
	\end{remark}

	\subsection{Radial Stability}\label{Radial Stability}
Set
\begin{align}
&v(x)=\frac{-\sqrt{1-H^2|x-z_0|^2}}{H},\ \ \phi=v-u.\nonumber
\end{align} 
Recall the definition of $\rho_e$ and $\rho_i$ in Section \ref{Introduction}.
	\begin{lemma}\label{control outer inner radius}
If $\mathop{\sup}\limits_{x\in\bar{\Omega}}H|x-z_0|<1$, then	it holds that
	\begin{align}
	\rho_e-\rho_i\le\frac{8}{H\cdot\mathrm{diam}(\Omega)} (\max_{x\in\bar{\Omega}}\phi-\min_{x\in\bar{\Omega}}\phi).\nonumber
	\end{align}	
	\end{lemma}
	\begin{proof}
		Since $u=0$ on $\bar{\Sigma}$, we have
		\begin{align}
		&\max_{x\in\bar{\Sigma}}\phi-\min_{x\in\bar{\Sigma}}\phi=\max_{x\in\bar{\Sigma}}v-\min_{x\in\bar{\Sigma}}v=\frac{\sqrt{1-H^2\rho_i^2}-\sqrt{1-H^2\rho_e^2}}{H}\nonumber\\
		&=\frac{H(\rho_e-\rho_i)(\rho_e+\rho_i)}{\sqrt{1-H^2\rho_i^2}+\sqrt{1-H^2\rho_e^2}}\ge\frac{H\rho_e(\rho_e-\rho_i)}{2}.\nonumber
		\end{align}
		From \cite[Lemma 4.4]{MP24}, we know $\rho_e\ge\frac{\mathrm{diam}(\Omega)}{4}$ since $T$ is a domain contained in a hyperplane. So we get
		$$\rho_e-\rho_i\le\frac{8}{H\cdot\mathrm{diam}(\Omega)} (\max_{x\in\bar{\Sigma}}\phi-\min_{x\in\bar{\Sigma}}\phi)\le \frac{8}{H\cdot\mathrm{diam}(\Omega)} (\max_{x\in\bar{\Omega}}\phi-\min_{x\in\bar{\Omega}}\phi).$$
		
	\end{proof}
	
	\begin{theorem}\label{radial stability}
		There exists a constant $C_3$ depending on $n,\alpha_0,\Omega,M,H$, such that
\begin{align}
		\rho_e-\rho_i\le C_3\left\{\begin{array}{rl}
		&\mathcal{D}_*^\frac{1+\alpha_0}{n+2\alpha_0},\ \ n\ge3,\nonumber\\
		&\mathcal{D}_*^\frac{1}{2}\max\{1,\ln\mathcal{D}_*^\frac{-1}{2+2\alpha_0}\},\  \ n=2.\nonumber
	\end{array}\right.
\end{align}

	\end{theorem}
	\begin{proof}
		\textbf{Step 1}: Fix  $\delta_*=\frac{1}{2}(1-\frac{M}{\sqrt{1+M^2}})$. Then $$|V|_{L^\infty(\Omega)}\le \frac{M}{\sqrt{1+M^2}}<1-\delta_*.$$ First, consider  the case 
		\begin{align}
			&\mathcal{D}_*< \big(\frac{\delta_*}{2C_2}\big)^\frac{n+2\alpha_0}{\alpha_0}\nonumber.
		\end{align}
	Here $C_2$ is the constant set in Proposition \ref{interpolation for F}, 
	
		We have for any $x\in\Omega$, 
		\begin{align}
			H|x-z|\le&|F|_{L^\infty(\Omega)}+|V|_{L^\infty(\Omega)}\le C_2\mathcal{D}_*^\frac{\alpha_0}{n+2\alpha_0}+\frac{M}{\sqrt{1+M^2}}< 1-\frac{\delta_*}{2}.\nonumber
		\end{align}
		So in this case, $v$ is well-defined in $\Omega$.
		
			Define
		\begin{align}
			\mathcal{G}(X)=\frac{X}{\sqrt{1-|X|^2}},\  X\in B_0^n(1).\nonumber
		\end{align}
		Then $D\mathcal{G}(X)=\frac{1}{\sqrt{1-|X|^2}}I+\frac{1}{(1-|X|^2)^\frac{3}{2}}XX^T$. And for any $X\in\mathbb{R}^n$ with $ |X|\le1-\frac{\delta_*}{2}$,
		\begin{align}
			||D\mathcal{G}(X)||:=\sup\limits_{Y\in \mathbb{R}^n\backslash\{0\},|Y|=1}|Y^TD\mathcal{G}(X)Y|\le \sup\limits_{Y\in \mathbb{R}^n\backslash\{0\},|Y|=1}\frac{|Y|^2}{\sqrt{1-|X|^2}}+\frac{\langle Y,X\rangle^2}{(1-|X|^2)^\frac{3}{2}}\le \frac{1}{(1-|X|^2)^\frac{3}{2}}\le \frac{1}{(\delta_*-\frac{\delta_*^2}{4})^\frac{3}{2}}.\nonumber
		\end{align}
		
		For any $x\in\Omega$, there is 
		\begin{align}
			|D\phi(x)|=|\frac{H(x-z)}{\sqrt{1-H^2|x-z|^2}}-Du(x)|=|\mathcal{G}(W)-\mathcal{G}(V)|\le\frac{1}{(\delta_*-\frac{\delta_*^2}{4})^\frac{3}{2}}|W-V|.\nonumber
		\end{align}
		From  Proposition \ref{interpolation for F}, we get 
		\begin{align}
			&|D\phi|_{L^2(\Omega)}\le \frac{1}{(\delta_*-\frac{\delta_*^2}{4})^\frac{3}{2}}|W-V|_{L^2(\Omega)}\le \frac{C_1}{(\delta_*-\frac{\delta_*^2}{4})^\frac{3}{2}}\mathcal{D}_*^\frac{1}{2},\nonumber\\
			&|D\phi|_{L^\infty(\Omega)}\le\frac{1}{(\delta_*-\frac{\delta_*^2}{4})^\frac{3}{2}}|W-V|_{L^\infty(\Omega)}\le \frac{C_2}{(\delta_*-\frac{\delta_*^2}{4})^\frac{3}{2}}\mathcal{D}_*^\frac{\alpha_0}{n+2\alpha_0}.\nonumber
		\end{align}
		By Lemma \ref{Lemma 3.4} and Lemma \ref{control outer inner radius}, there holds
		\begin{align}
		\rho_e-\rho_i\le C\left\{\begin{array}{rl}
				&\mathcal{D}_*^\frac{1+\alpha_0}{n+2\alpha_0},\ \ n\ge3,\nonumber\\
				&\mathcal{D}_*^\frac{1}{2}\max\{1,\ln\mathcal{D}_*^\frac{-1}{2+2\alpha_0}\},\  \ n=2.\nonumber
			\end{array}\right.
		\end{align}
		Here $C$ depends on $n,\alpha_0,\Omega,M,H$.
		
	\textbf{Step 2}: Consider the case
	\begin{align}
		&\mathcal{D}_*\ge \big(\frac{\delta_*}{2C_2}\big)^\frac{n+2\alpha_0}{\alpha_0}\nonumber.
	\end{align}

	From the definition of $\rho_e$ and $\rho_i$,  since $\bar{\Sigma}$ is compact, there exist $x_e,x_i\in \bar{\Sigma}$, with $\rho_e=|x_e-z_0|,\rho_i=|x_i-z_0|$. Then
	\begin{align}
		&\rho_e-\rho_i=|x_e-z_0|-|x_i-z_0|\le|x_e-x_i|\le \mathrm{diam}(\Omega)\nonumber\\
		\le&\left\{\begin{array}{rl}
			&\mathrm{diam}(\Omega)\cdot(\frac{2C_2}{\delta_*})^\frac{1+\alpha_0}{\alpha_0}\mathcal{D}_*^\frac{1+\alpha_0}{n+2\alpha_0},\ \ n\ge3,\nonumber\\
			&\mathrm{diam}(\Omega)\cdot(\frac{2C_2}{\delta_*})^\frac{n+2\alpha_0}{2\alpha_0}\mathcal{D}_*^\frac{1}{2}\max\{1,\ln\mathcal{D}_*^\frac{-1}{2+2\alpha_0}\},\  \ n=2.\nonumber
		\end{array}\right.
	\end{align}
	 Now we get 	
	 \begin{align}
	 	\rho_e-\rho_i\le C_3\left\{\begin{array}{rl}
	 		&\mathcal{D}_*^\frac{1+\alpha_0}{n+2\alpha_0},\ \ n\ge3,\nonumber\\
	 		&\mathcal{D}_*^\frac{1}{2}\max\{1,\ln\mathcal{D}_*^\frac{-1}{2+2\alpha_0}\},\  \ n=2.\nonumber
	 	\end{array}\right.
	 \end{align}
	 Here $C_3$ depends on $n,\alpha_0,\Omega,M,H$.

	\end{proof}

	\subsection{Confine the Domain Under Small Deficits}\label{Confine the Domain Under Small Deficits} 

	From (\ref{Mink-1}), we know
	\begin{align}
		&|T|\le\int_\Sigma|\langle \nu,e_n\rangle| d\mathcal{H}^{n-1}<|\Sigma|.\nonumber
	\end{align}
In the rest part of Section~\ref{Quantitative Stability}, we set in (\ref{CMC equ})
\begin{align}\label{moreover beta}
	\beta\in(\max\{-\cos\theta_0,\frac{nH|\Omega|}{|T|-|\Sigma|}\},0).
\end{align} 

We now introduce the geometric quantities associated with the model domain.	
Recall that we have defined $\hat{z}=(z_0',\frac{\beta}{H})$.
Denote \begin{align}\label{modal domain}
	& R_\beta=\frac{\bar{q}_\beta}{H},\ r_\beta=\frac{\sqrt{\bar{q}_\beta^2-\beta^2}}{H},\ \Omega_\beta=B_{\hat{z}}(R_\beta)\cap\mathbb{R}^n_+.
	\end{align}	
	Under the assumption (\ref{moreover beta}), we have $R_\beta>0$ and  $r_\beta>0$.

We first establish a radial estimate for the curved boundary portion.
	\begin{lemma}\label{dist to center for sigma}
While $\mathcal{D}_*<1$, there is   
    \begin{align}
     	&\sup\limits_{x\in\bar\Sigma}\big||x-\hat{z}|-R_\beta\big|\le C_4\mathcal{D}^\frac{\alpha_0}{n+2\alpha_0}_*.\nonumber
     \end{align}
     The constant  $C_4$ depends on $n,\alpha_0,\Omega,M,H,\beta$.
    \end{lemma}
	\begin{proof}
	 For any $x\in\bar\Sigma$, since $|V|=|q|$ on $\bar\Sigma$, there is
	\begin{align}
		\big||x-\hat{z}|-R_\beta\big|
		\le\frac{1}{H}\big(\big|H|x-\hat{z}|-q\big|+|q-\bar{q}_\beta|\big)
		\le\frac{1}{H}\big(\big|H(x-z_0)-V\big|+|q-\bar{q}_\beta|\big)+|z_0-\hat{z}|.\nonumber
	\end{align}
From Proposition \ref{interpolation for F},
	\begin{align}\label{vector field and center point}
	\frac{1}{H}\big|H(x-z_0)-V\big|+	|z_0-\hat{z}|\le\frac{1}{H}\big(\sup\limits_{x\in \bar \Omega}|H(x-z_0)-V|+\sup\limits_{x\in \bar T}|(H(x-z_0)-V)\cdot\eta|\big)\le \frac{2C_2}{H}\mathcal{D}^\frac{\alpha_0}{n+2\alpha_0}_*.
	\end{align}

Apply Lemma \ref{interpolation on mfd} to $\Sigma$ and $q-\bar{q}_\beta$, there is 
\begin{align}
	|q-\bar{q}_\beta|_{L^\infty(\Sigma)}\le C(\Sigma,n,\alpha_0)|q-\bar{q}_\beta|^\frac{n-1}{n-1+2\alpha_0}_{0,\alpha_0;\Sigma}|q-\bar{q}_\beta|^\frac{2\alpha_0}{n-1+2\alpha_0}_{L^2(\Sigma)}.\nonumber
\end{align} 
Since $u\le0$ in $\Omega$ and $u=0$ on $\Sigma$, we know $q\ge0$ on $\Sigma$. Because   $\bar{q}_\beta>0$, there is
\begin{align}
	|q-\bar{q}_\beta|^2_{L^2(\Sigma)}\le\int_\Sigma|q-\bar{q}_\beta|(q+\bar{q}_\beta)d\mathcal{H}^{n-1}=\mathcal{D}_S.\nonumber
\end{align}
And Proposition \ref{integral identity concerns with the mean curvature} gives $|q-\bar{q}_\beta|^2_{L^2(\Sigma)}\le \frac{1}{H_\beta}\mathcal{D}_A$.

Besides  we have
\begin{align}
	|q-\bar{q}_\beta|_{0,\alpha_0;\Sigma}=&|q-\bar{q}_\beta|_{L^\infty(\Sigma)}+\sup\limits_{x,y\in\Sigma,x\not=y}\frac{|V\cdot\nu(x)-V\cdot\nu(y)|}{d_\Sigma(x,y)^{\alpha_0}}\nonumber\\
	\le&2+\sup\limits_{x,y\in\Sigma,x\not=y}\frac{|V(x)-V(y)|}{|x-y|^{\alpha_0}}+\sup\limits_{x,y\in\Sigma,x\not=y}\frac{|\nu(x)-\nu(y)|}{d_\Sigma(x,y)^{\alpha_0}}\nonumber\\
	\le&2+M+[\nu]_{\alpha_0;\Sigma}.\nonumber
\end{align}	
Thus there exists a constant $C$ depending on $n,\alpha_0,\Omega,M,\beta$, such that
\begin{align}
	|q-\bar{q}_\beta|_{L^\infty(\Sigma)}\le C\mathcal{D}^\frac{\alpha_0}{n-1+2\alpha_0}_*\le C\mathcal{D}^\frac{\alpha_0}{n+2\alpha_0}_*.\nonumber
\end{align}
The last inequality comes from $\mathcal{D}_*<1$.

The above yields that there is a constant $C_4$ depending on $n,\alpha_0,\Omega,M,H,\beta$, with
\begin{align}
	&\sup\limits_{x\in\bar\Sigma}\big||x-\hat{z}|-R_\beta\big|\le C_4\mathcal{D}^\frac{\alpha_0}{n+2\alpha_0}_*.\nonumber
\end{align}

	\end{proof}
	
Now we get $\bar\Sigma$ is contained in the shell between two concentric spherical caps. Using this we give the following restriction for $\Omega$.

\begin{prop}\label{inner and outer contaning}
There exists a constant $\epsilon_1$, such that when $\mathcal{D}_*<\epsilon_1$, we denote $R_{\pm}=R_\beta\pm C_4\mathcal{D}^\frac{\alpha_0}{n+2\alpha_0}_*$ and  $\Omega_{\pm}=\mathbb{R}^n_+\cap B^n_{\hat{z}}(R_\pm)$, and the following holds:
 \begin{align}
 \emptyset\not=	\Omega_-\subset\Omega\subset  \Omega_+.\nonumber
 \end{align}
 Here $\epsilon_1^\frac{\alpha_0}{n+2\alpha_0}=\min\big\{1,\min\limits_{p\in\Gamma}\frac{-\beta\tan\theta(p)}{2C_2},\frac{\bar{q}_\beta-|\beta|}{2HC_4}\big\}.$
\end{prop}
\begin{proof}
	\textbf Step 1: The definition of $\epsilon_1$ yields $R_->\frac{|\beta|}{H}$, so $\Omega_-\not=\emptyset.$  From Lemma \ref{dist to center for sigma}, we know that for any $x=(x',0)\in\Gamma\subset\bar{\Sigma}$, there is $|x'-z_0'|^2+\frac{\beta^2}{H^2}\le R_+^2$. 
	
	Denote $f(x')=|x'-z_0'|^2,(x',0)\in\bar{T}$. Then $\Delta_{\mathbb{R}^{n-1}} f=2(n-1)\ge0$ in $T$. From \cite[Corollary 3.2]{GT}, there is
	\begin{align}\label{less than R+ on T}
	|x-\hat{z}|^2=	|x'-z_0'|^2+\frac{\beta^2}{H^2}\le\sup\limits_{(x',0)\in\Gamma}|x'-z_0'|^2+\frac{\beta^2}{H^2}\le R_+^2,\ x=(x',0)\in T.
	\end{align}
	So we get $|x-\hat{z}|\le R_+$ on $\partial\Omega$ from Lemma \ref{dist to center for sigma} and (\ref{less than R+ on T}).
	
	Similarly, denote $h(x)=|x-\hat{z}|^2$, $x\in\bar{\Omega}$. There is $\Delta_{\mathbb{R}^{n}} h=2n\ge0$ in $\Omega$. From  \cite[Corollary 3.2, Theorem 3.5]{GT},  it holds 
	\begin{align}
		|x-\hat{z}|^2< \sup\limits_{x\in\partial\Omega}h\le R_+^2,\ x\in\Omega.\nonumber
	\end{align}
	Now we know  $\Omega\subset \Omega_+.$ 
	
	\textbf{Step 2}: Also from Lemma \ref{dist to center for sigma}, for any $x\in \bar{\Sigma}$, there is $|x-\hat{z}|\ge R_-$.	
	So $$\Gamma\cap (\partial\mathbb{R}^n_+\cap B^n_{\hat{z}}(R_-))=\emptyset,\  \Sigma\cap\Omega_-=\emptyset.$$
	
Denote $\hat z_0=(z_0',0)$. From $V=q\nu$ and $(z_0-\hat z_0)\cdot\mu=0$, 
for any $x=(x',0)\in\Gamma$, by  (\ref{contact angle}), (\ref{compatibility at the edge}) and  Proposition \ref{interpolation for F},  we have 
	\begin{align}
		(x-\hat z_0)\cdot\mu
		=&\frac{1}{H}[(H(x-z_0)-V)\cdot\mu+V\cdot\mu]\nonumber\\
		\ge&\frac{1}{H}[q\nu\cdot\mu-\sup\limits_{x\in\bar{\Omega}}|H(x-z_0)-V|]\nonumber\\
		\ge&\frac{1}{H}[-\beta\tan\theta-C_2\mathcal{D}^\frac{\alpha_0}{n+2\alpha_0}_*]\nonumber\\
		>&0.\label{inner product positive}
	\end{align}
The last inequality comes from $\mathcal{D}_*<\epsilon_1$.

(\ref{inner product positive}) yields $\hat z_0\in T$. Indeed, if $\hat z_0\not\in T$, then take $x_0\in\Gamma$ to be a point satisfying $|x_0-\hat z_0|=\mathrm{dist}(\hat z_0,\Gamma)$. There is $(x_0-\hat z_0)\cdot\mu=-|x_0-\hat z_0|\le0$. 

Since 
$\Gamma\cap (\partial\mathbb{R}^n_+\cap B^n_{\hat{z}}(R_-))=\emptyset$, and $\hat z_0\in T\cap (\partial\mathbb{R}^n_+\cap B^n_{\hat{z}}(R_-)) $, we know $\partial\mathbb{R}^n_+\cap B^n_{\hat{z}}(R_-)\subset T$. 
	
 From $\Sigma\cap\Omega_-=\emptyset$, and $\bar{T}\subset\partial\mathbb{R}^n_+$, we get 
$$\partial\Omega\cap \Omega_-=\emptyset.$$ 
Since $\hat z_0\in T\subset\partial\Omega$, there exists $k>\frac{2}{(R_-+\frac{\beta}{H})}$, such that  $\hat z_0+\frac{1}{k}e_n\in\Omega$. Because $\hat z_0+\frac{1}{k}e_n\in \Omega_-$, we have $$\Omega\cap \Omega_-\not=\emptyset.$$ 
The above facts give $\Omega_-\subset\Omega$.
\end{proof}	

\subsection{Quantitative Estimates for Hausdorff Distance}\label{Quantitative Estimates for Hausdorff Distance}
We introduce the model spherical graph corresponding to the model domain $\Omega_\beta$. Denote
\begin{align}
&u_\beta(x)=\frac{\sqrt{1-\bar{q}_\beta^2}-\sqrt{1-H^2|x-\hat{z}|^2}}{H},x\in\bar\Omega_\beta,\label{modal function}\\
&	M_{u_\beta}=\{(x,u_\beta(x))|x\in \Omega_\beta\}\subset\mathbb{R}^{n+1}.\label{modal graph}
\end{align}

We begin by estimating the Hausdorff distance between $\Omega$ and the model domain $\Omega_\beta$.  The main idea is to exploit the domain confinement established in Proposition \ref{inner and outer contaning}.
\begin{theorem}\label{H distance of domain}
There exists a constant
\begin{align}
	C_5=\max\{\frac{4\sqrt{2}R_\beta C_4}{r_\beta},\frac{C_2}{H}+[\frac{4}{H}+\mathrm{diam}(\Omega)]\epsilon_2^\frac{-\alpha_0}{n+2\alpha_0}\},\nonumber
\end{align} 
where $\epsilon_2^\frac{\alpha_0}{n+2\alpha_0}=\min\big\{\epsilon_1^\frac{\alpha_0}{n+2\alpha_0},\frac{1}{8C_4}\frac{r_\beta^2}{R_\beta}\big\}$,
 such that 
\begin{align}
	d_H(\Omega,\Omega_\beta)\le C_5\mathcal{D}^\frac{\alpha_0}{n+2\alpha_0}_*.\nonumber
\end{align}	

\end{theorem}	
	\begin{proof} 
	\textbf{Step 1}: Recall the statement of Proposition \ref{inner and outer contaning}. For the case $\mathcal{D}_*<\epsilon_2$,
	 for any $\epsilon>d_H(\Omega_-,\Omega_+)$, by Definition \ref{Hausdorff distance} we have $\Omega_+\subset\mathrm{U}_\epsilon(\Omega_-)$. Since $\Omega_-\subset\Omega$ and $\Omega_-\subset\Omega_\beta$, there is $\mathrm{U}_\epsilon(\Omega_-)\subset \mathrm{U}_\epsilon(\Omega)$ and $\mathrm{U}_\epsilon(\Omega_-)\subset \mathrm{U}_\epsilon(\Omega_\beta)$. Thus
	 \begin{align}
	 	&\Omega_\beta\subset\Omega_+\subset\mathrm{U}_\epsilon(\Omega_-)\subset \mathrm{U}_\epsilon(\Omega).\nonumber\\
	 	&\Omega\subset\Omega_+\subset\mathrm{U}_\epsilon(\Omega_-)\subset \mathrm{U}_\epsilon(\Omega_\beta).\nonumber
	 \end{align} 
	Then $d_H(\Omega,\Omega_\beta)\le\epsilon $. Since this holds for any $\epsilon>d_H(\Omega_-,\Omega_+)$,  we get
	\begin{align}
		d_H(\Omega,\Omega_\beta)\le d_H(\Omega_-,\Omega_+).\nonumber
	\end{align}	
		
		\textbf{Step 2}: Now we estimate $d_H(\Omega_-,\Omega_+)$. Denote
		\begin{align}
			\hat{\Omega}=\big\{\hat{z}+r\frac{x-\hat{z}}{|x-\hat{z}|};x\in\Omega_-,r\in[R_-,R_+)\big\}.\nonumber
		\end{align}
	For any $y\in\Omega_+\backslash\Omega_-$, if $y\in\hat{\Omega}$, then $\mathrm{dist}(y,\Omega_-)\le R_+-R_-.$
		
		 If $y\in \Omega_+\backslash(\hat{\Omega}\cup\Omega_-)$, denote $$\theta_{\pm}=\arccos\frac{|\beta|}{HR_\pm},\ \theta_y=\arccos\frac{\langle y-\hat{z},e_n\rangle}{|y-\hat{z}|}.$$ Then $\theta_-\le\theta_y\le\theta_+$.  Since $\mathcal{D}_*<\epsilon_2$, there is
		\begin{align}
			\mathrm{dist}(y,\Omega_-)\le&\sqrt{|y-\hat{z}|^2+R_-^2-2R_-|y-\hat{z}|\cos(\theta_y-\theta_-)}
			\le\sqrt{|y-\hat{z}|^2+R_-^2-2R_-|y-\hat{z}|\cos(\theta_+-\theta_-)}\nonumber\\
			\le&\sqrt{R_+^2+R_-^2-2R_-R_+\cos(\theta_+-\theta_-)}
			= \sqrt{R_+^2-\frac{\beta^2}{H^2}}-\sqrt{R_-^2-\frac{\beta^2}{H^2}}\nonumber\\
			\le&\frac{2R_\beta\cdot2C_4\mathcal{D}^\frac{\alpha_0}{n+2\alpha_0}_*}{\sqrt{(R_\beta-C_4\mathcal{D}^\frac{\alpha_0}{n+2\alpha_0}_*)^2-\frac{\beta^2}{H^2}}}
			\le\frac{2R_\beta\cdot2C_4\mathcal{D}^\frac{\alpha_0}{n+2\alpha_0}_*}{\sqrt{\frac{1}{2}R_\beta^2-\frac{1}{2}\frac{\beta^2}{H^2}}}
			=\frac{4\sqrt{2}R_\beta C_4\mathcal{D}^\frac{\alpha_0}{n+2\alpha_0}_*}{r_\beta}.\nonumber
		\end{align}
			\begin{figure}[htbp]
			\centering
			\includegraphics[width=.58\textwidth]{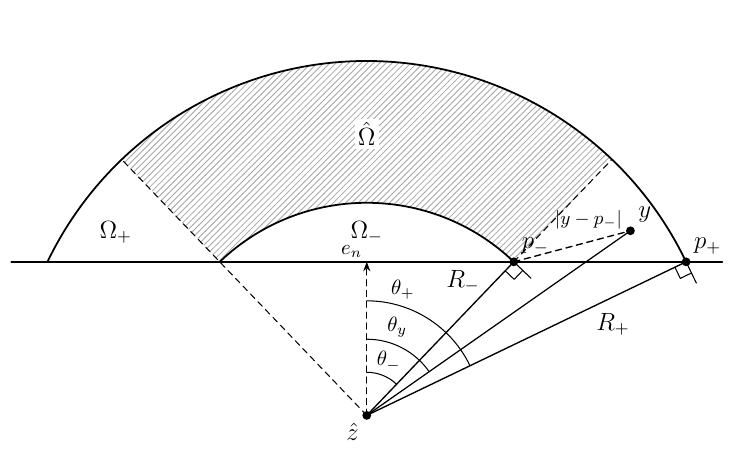}
			\caption{The estimates of $d_H(\Omega_-,\Omega_+)$}
		\end{figure}
So we have 	while $\mathcal{D}_*<\epsilon_2$,
		\begin{align}
			d_H(\Omega,\Omega_\beta)\le	d_H(\Omega_-,\Omega_+)\le \frac{4\sqrt{2}R_\beta C_4\mathcal{D}^\frac{\alpha}{n+2\alpha}_*}{r_\beta}.\nonumber
		\end{align}
		
\textbf{Step 3}: For the case $\mathcal{D}_*\ge\epsilon_2$, for any $x\in\Omega$, $y\in\Omega_\beta$, we have
\begin{align}
	|x-y|\le&\frac{1}{H}\big|H|x-z_0|-|V|\big|+\frac{|V|}{H} +|z_0-\hat{z}|+|\hat{z}-y|\nonumber\\
	\le&\frac{C_2}{H}\mathcal{D}^\frac{\alpha_0}{n+2\alpha_0}_*+\frac{1+|\beta|}{H}+R_\beta+\big|\frac{1}{|\Omega|}\big(\int_\Omega x_ndx-\frac{1}{H}\int_\Omega\frac{D_nu}{\sqrt{1+|Du|^2}}dx\big)\big|\nonumber\\
	\le&\big(\frac{C_2}{H}+[\frac{4}{H}+\mathrm{diam}(\Omega)]\epsilon_2^\frac{-\alpha_0}{n+2\alpha_0}\big)\mathcal{D}^\frac{\alpha_0}{n+2\alpha_0}_*.\nonumber
\end{align}		
	So while $\mathcal{D}_*\ge\epsilon_2$, we have $d_H(\Omega,\Omega_\beta)\le\big(\frac{C_2}{H}+[\frac{4}{H}+\mathrm{diam}(\Omega)]\epsilon_2^\frac{-\alpha_0}{n+2\alpha_0}\big)\mathcal{D}^\frac{\alpha_0}{n+2\alpha_0}_*.$	Now we get the desired conclusion.

	\end{proof}

	Next we estimate the difference between the corresponding graphing functions. 
	\begin{prop}\label{control figure}
There exists a constant $\epsilon_3$, such that when $\mathcal{D}_*<\epsilon_3$,  $u_\beta$ is well-defined on $\Omega$.
Besides,
\begin{align}
 |u-u_\beta|_{L^\infty(\Omega)}\le\big(\frac{\sqrt{1+M^2}+M}{\sqrt{1+M^2}-M}\big)^\frac{1}{2}C_4\mathcal{D}^\frac{\alpha_0}{n+2\alpha_0}_*.\nonumber
\end{align}	
Here $\epsilon_3^\frac{\alpha_0}{n+2\alpha_0}=\min\big\{1,\frac{1}{4C_2}(1-\frac{M}{\sqrt{1+M^2}})\big\}$.
\end{prop}
	\begin{proof}
 Since $\mathcal{D}_*<\epsilon_3$, from (\ref{vector field and center point}), for any $x\in\Omega$,  there is
		\begin{align}\label{control H x-hat z}
	H|x-\hat{z}|\le |H(x-z_0)-V|+	H|z_0-\hat{z}|+|V|
	\le 2C_2\mathcal{D}^\frac{\alpha_0}{n+2\alpha_0}_*+\frac{M}{\sqrt{1+M^2}}<1.
		\end{align}
So $u_\beta=\frac{\sqrt{1-\bar{q}_\beta^2}-\sqrt{1-H^2|x-\hat{z}|^2}}{H}$ is well-defined on $\Omega$.	

Denoting $m=|u_\beta|_{L^\infty(\Sigma)}$, it holds that 
\begin{align}
		\left\{\begin{array}{rl}
			&\mathrm{div}(\frac{D(u_\beta\pm m)}{\sqrt{1+|D(u_\beta\pm m)|^2}})=nH\ \text{in}\ \Omega,\\
			&\frac{D (u_\beta\pm m)}{\sqrt{1+|D(u_\beta\pm m)|^2}}\cdot\eta=\beta\ \text{on}\ \bar T.
		\end{array}\right.\nonumber
\end{align}
 Since $u_\beta-m\le u\le u_\beta+m\ \text{on}\ \Sigma,$ by \cite[Theorem 4.2]{Tang13},  it follows 
	 \begin{align}
	 	|u(x)-u_\beta(x)|\le |u_\beta|_{L^\infty(\Sigma)},\ \forall x\in\bar{\Omega}.\nonumber
	 \end{align} 
	
On $\Sigma$, by Lemma \ref{dist to center for sigma} there is	
	\begin{align}
		|u_\beta|=&\big|\frac{\sqrt{1-\bar{q}_\beta^2}-\sqrt{1-H^2|x-\hat{z}|^2}}{H}\big|
		\le\frac{1}{H}\cdot\frac{(H|x-\hat{z}|-\bar{q}_\beta)(H|x-\hat{z}|+\bar{q}_\beta)}{\sqrt{1-\bar{q}_\beta^2}}\nonumber\\
		\le&\sqrt{\frac{1+\bar{q}_\beta}{1-\bar{q}_\beta}}\sup\limits_{x\in\bar\Sigma}\big||x-\hat{z}|-R_\beta\big|
		\le\big(\frac{\sqrt{1+M^2}+M}{\sqrt{1+M^2}-M}\big)^\frac{1}{2}C_4\mathcal{D}^\frac{\alpha_0}{n+2\alpha_0}_*.\nonumber
	\end{align}
		So $|u-u_\beta|_{L^\infty(\Omega)}\le\big(\frac{\sqrt{1+M^2}+M}{\sqrt{1+M^2}-M}\big)^\frac{1}{2}C_4\mathcal{D}^\frac{\alpha_0}{n+2\alpha_0}_*.$
		
	\end{proof}
	
	We are now ready to estimate the Hausdorff distance between the actual CMC graph and the model spherical graph.
	\begin{theorem}\label{Hausdorff distance between figures}
There exists a constant
\begin{align}
	C_6=\max\big\{(1+|Du_\beta|_{0;B_{\hat{z}}(\frac{1}{2H}(1+\frac{M}{\sqrt{1+M^2}}))})C_5+\big(\frac{\sqrt{1+M^2}+M}{\sqrt{1+M^2}-M}\big)^\frac{1}{2}C_4,C_5+(M+\frac{1}{H})\epsilon_4^\frac{-\alpha_0}{n+2\alpha_0}\big\},\nonumber
\end{align}
where $\epsilon_4^\frac{\alpha_0}{n+2\alpha_0}=\min\big\{\epsilon_2^\frac{\alpha_0}{n+2\alpha_0},\epsilon_3^\frac{\alpha_0}{n+2\alpha_0},\frac{1}{(2HC_5+4C_2)}(1-\frac{M}{\sqrt{1+M^2}})\big\}$, such that  there is
\begin{align}
	d_H(M_u,M_{u_\beta})\le C_6\mathcal{D}^\frac{\alpha_0}{n+2\alpha_0}_*.\nonumber
\end{align}	

	\end{theorem}
	\begin{proof}
	\textbf{Step 1}: Denote $\delta_d=d_H(\Omega,\Omega_\beta)$. Then $\Omega_\beta\subset\mathrm{U}_{\delta_d}(\Omega)$.    
	   For any $x\in\mathrm{U}_{\delta_d}(\Omega)$, there exists $x_0\in\bar\Omega$, such that $|x-x_0|\le d_H(\Omega,\Omega_\beta)$. Then by Theorem \ref{H distance of domain} and (\ref{control H x-hat z}), there is
	   \begin{align}
	   	H|x-\hat{z}|\le H|x-x_0|+H|x_0-\hat{z}|\le (HC_5+2C_2)\epsilon_4^{\frac{\alpha}{n+2\alpha}}+\frac{M}{\sqrt{1+M^2}}<1.\nonumber
	   \end{align}
	  So $u_\beta$ is well-defined in $\mathrm{U}_{\delta_d}(\Omega)$.
	
	Therefore, denote $q_*=\frac{1}{2}(1+\frac{M}{\sqrt{1+M^2}})$.  It holds that $|Du_\beta|_{L^\infty(\mathrm{U}_{\delta_d}(\Omega))}\le C$. Here $C=|Du_\beta|_{0;B_{\hat{z}}(\frac{q_*}{H})}$ is a constant depending on $n,\alpha_0,\Omega,M,H,\beta$.
	
	\textbf{Step 2}:	For any $X=(x,u(x))\in M_u$, since $x\in\Omega$,  there exists $y_x\in\bar{\Omega}_\beta$, such that $|x-y_x|_{\mathbb{R}^n}\le d_H(\Omega,\Omega_\beta)$. Take $Y_x=(y_x,u_\beta(y_x))\in \bar M_{u_\beta}$.
	
If $\mathcal{D}_*<\epsilon_4$,	then we have 
		\begin{align}
		&\mathrm{dist}(X,M_{u_\beta})=\mathrm{dist}(X,\bar M_{u_\beta})\le|X-Y_x|_{\mathbb{R}^{n+1}}
			\le|x-y_x|_{\mathbb{R}^n}+|u(x)-u_\beta(x)|+|u_\beta(x)-u_\beta(y_x)|\nonumber\\
			\le&(1+|Du_\beta|_{L^\infty(\mathrm{U}_{\delta_d}(\Omega))})\cdot d_H(\Omega,\Omega_\beta)+|u-u_\beta|_{L^\infty(\Omega)}\nonumber\\
			\le&\big[(1+C)C_5+\big(\frac{\sqrt{1+M^2}+M}{\sqrt{1+M^2}-M}\big)^\frac{1}{2}C_4\big]\cdot \mathcal{D}^\frac{\alpha_0}{n+2\alpha_0}_*.\nonumber
		\end{align} 
		
	If $\mathcal{D}_*\ge\epsilon_4$, then it has
	\begin{align}
		&\mathrm{dist}(X,M_{u_\beta})=\mathrm{dist}(X,\bar M_{u_\beta})\le|X-Y_x|_{\mathbb{R}^{n+1}}
		\le|x-y_x|_{\mathbb{R}^n}+|u(x)-u_\beta(y_x)|\nonumber\\
		\le&d_H(\Omega,\Omega_\beta)+|u|_{L^\infty(\Omega)}+|u_\beta|_{L^\infty(\Omega_\beta)}
		\le[C_5+(M+\frac{1}{H})\epsilon_4^\frac{-\alpha_0}{n+2\alpha_0}]\mathcal{D}^\frac{\alpha_0}{n+2\alpha_0}_*.\nonumber
	\end{align}

		By the same method, for any $Y\in M_{u_\beta}$, there is
		\begin{align}
			\mathrm{dist}(Y,M_{u})\le\big[(1+C)C_5+\big(\frac{\sqrt{1+M^2}+M}{\sqrt{1+M^2}-M}\big)^\frac{1}{2}C_4\big]\cdot \mathcal{D}^\frac{\alpha_0}{n+2\alpha_0}_*\nonumber
		\end{align}
		when $\mathcal{D}_*<\epsilon_4$, and
		\begin{align}
			\mathrm{dist}(Y,M_{u})\le[C_5+(M+\frac{1}{H})\epsilon_4^\frac{-\alpha_0}{n+2\alpha_0}]\mathcal{D}^\frac{\alpha_0}{n+2\alpha_0}_*\nonumber
		\end{align} 
		when $\mathcal{D}_*\ge\epsilon_4$.
		  
	So take
	\begin{align}
		C_6=\max\big\{(1+C)C_5+\big(\frac{\sqrt{1+M^2}+M}{\sqrt{1+M^2}-M}\big)^\frac{1}{2}C_4,C_5+(M+\frac{1}{H})\epsilon_4^\frac{-\alpha_0}{n+2\alpha_0}\big\}.\nonumber
	\end{align}  we have $d_H(M_u,M_{u_\beta})\le C_6\mathcal{D}^\frac{\alpha_0}{n+2\alpha_0}_*.$
		
	\end{proof}
	
	\part{Classical Solutions of a Capillary CMC Problem }\label{Part 2}
	
\section{A priori Estimates}\label{A' priori Estimates}
Assume that $\Omega$ satisfies (\ref{Serrin Condition}) and (\ref{acute angle}),  and fix $\beta\in(-\cos\theta_0,0)$. In order to establish the existence of classical solutions to (\ref{CMC equ}), we shall employ the method of continuity, as presented in \cite[Section 17.2]{GT}.  To this end, we introduce the following family of equations: 
\begin{align}\tag{\text{5.1-t}}\label{CMC t equ}
	\left\{\begin{array}{rl}
		&\mathrm{div}(\frac{Du_t}{\sqrt{1+|Du_t|^2}})=tnH\ \text{in}\ \Omega,\\
		&u_t=0\ \text{on}\ \bar\Sigma,\\
		&\frac{D u_t}{\sqrt{1+|Du_t|^2}}\cdot \eta=t\beta\ \text{on}\ \bar T.
	\end{array}\right.
\end{align}
 $t\in[0,1]$ is arbitrary.

Define
\begin{align}
	\mathcal{I}=\{t\in[0,1]:\text{(\ref{CMC t equ}) admits a solution  $u_t\in C^2(\bar{\Omega}\backslash\Gamma)\cap C^1(\bar{\Omega})$}\}.\nonumber
\end{align}  Clearly, $\mathcal I\neq\varnothing$, since $u_0\equiv0$ solves (\ref{CMC t equ}) when $t=0$.

 The method of continuity will be carried out in Section \ref{Existence of Classical Solutions}. The purpose of this section is to establish a priori estimates for solutions of (\ref{CMC t equ}) uniformly with respect to $t\in \mathcal I$.

\subsection{Extension of the Dirichlet Boundary}\label{Extension of the Dirichlet Boundary}
We first extend the Dirichlet boundary $\bar{\Sigma}$ across its edge to a $C^3$ embedded hypersurface. This  extension allows us to define a distance function with sufficient regularity.

\begin{lemma}\label{extension of boundary}
There exist a constant $\epsilon_D>0$ and a $C^3$ embedding 
\begin{align}
	\Phi:(-\epsilon_D,\epsilon_D)\times\Gamma\rightarrow\mathbb{R}^n,\nonumber
\end{align}
such that $\Phi\big([0,\epsilon_D)\times\Gamma\big)$ is a relative neighborhood of $\Gamma$ in $\bar{\Sigma}$ and $\Phi(0,p)=p$ for any $p\in\Gamma$, and such that $\tilde{\Sigma}:=\Sigma\cup\Phi\big([-\frac{\epsilon_D}{2},0]\times \Gamma\big)$ is a $C^3$ embedded hypersurface in $\mathbb{R}^n$ with $\partial\tilde{\Sigma}=\Phi\big(\{-\frac{\epsilon_D}{2}\}\times\Gamma\big)$ and  $\mathrm{dist}(\partial\tilde{\Sigma},\bar{\Omega})>0$.

\end{lemma}
	\begin{proof}
\textbf{Step 1}: Recall that $\xi$ is the outward unit co-normal to $\Gamma\subset\bar\Sigma$. 	 From \cite[Theorem 9.25]{Lee}, there exists  a smooth embedding
		$\varphi:[0,1)\times\Gamma\rightarrow\bar{\Sigma}$ 
		such that $\varphi(0,p)=p$, $\langle D_s\varphi|_{(0,p)},-\xi(p)\rangle>0$ for any $p\in \Gamma$, and $\mathrm{Image}\ \varphi$ is a collar neighborhood of $\Gamma$ in $\bar{\Sigma}$. Define $\Phi:(-\frac{1}{4},\frac{1}{4})\times\Gamma\rightarrow\mathbb{R}^n$ to be
		\begin{align} 
			\Phi(s,p)=\left\{\begin{array}{rl}
				&\varphi(s,p),\ s\in[0,\frac{1}{4}),p\in \Gamma.\nonumber\\
				&10\varphi(-s,p)-20\varphi(-2s,p)+15\varphi(-3s,p)-4\varphi(-4s,p),s\in(-\frac{1}{4},0],	p\in \Gamma.\nonumber
			\end{array}\right.
		\end{align}
	Then there is $D^{(k)}_s\Phi(0-,p)=D^{(k)}_s\Phi(0+,p),k=0,1,2,3$.  
	
	For any $p\in\Gamma$,   $a\in\mathbb{R}$ and  $Z\in T_p\Gamma$, we have 
	\begin{align}
		D\Phi|_{(0,p)}(a,Z)=a\cdot D_s\Phi|_{(0,p)}+D_p\Phi|_{(0,p)}(Z)=a\cdot D_s\varphi|_{(0,p)}+Z.\nonumber
	\end{align}
The second equality comes from $\Phi(0,p)=p$. 	Thus $\mathrm{rank}D\Phi|_{(0,p)}=n-1$. From the continuity of $D\Phi$ and the compactness of $\Gamma$, there exists $\hat\epsilon\in(0,\frac{1}{4})$, such that $\mathrm{rank}D\Phi\equiv n-1$ on $(-\hat\epsilon,\hat\epsilon)\times\Gamma$. So $\Phi$ is a $C^3$ immersion on $(-\hat\epsilon,\hat\epsilon)\times\Gamma$.

Now we show that there exists some $\epsilon'\in(0,\hat\epsilon)$, such that $\Phi$ is injective on $[-\epsilon',\epsilon']\times\Gamma$. Argue by contradiction: if for any $j\in\mathbb{N}^*$ with $\frac{1}{j}<\hat\epsilon$, there are $(s_j,p_j),(t_j,q_j)\in[-\frac{1}{j},\frac{1}{j}]\times\Gamma$, such that
\begin{align}\label{not injective}
	(s_j,p_j)\not=(t_j,q_j), \Phi(s_j,p_j)=\Phi(t_j,q_j),
\end{align}  then from the compactness of $\Gamma$,  we can assume that $\{p_j\},\{q_j\}$  converge to $p\in\Gamma$ and $q\in\Gamma$, respectively. So we get
\begin{align}
	p=\Phi(0,p)=\lim\limits_{j\rightarrow+\infty}\Phi(s_j,p_j)=\lim\limits_{j\rightarrow+\infty}\Phi(t_j,q_j)=\Phi(0,q)=q.\nonumber
\end{align}
	 From (\ref{not injective}), we know that $\Phi$ is not injective in any neighborhood	of $(0,p)$. However, since 
	$\mathrm{rank}D\Phi|_{(0,p)}=n-1$, from 	\cite[Theorem 4.12]{Lee}, we get that there exists some neighborhood	of $(0,p)$ such that $\Phi$ is injective. This is a contradiction. 
	
	So there exists some $\epsilon'\in(0,\hat\epsilon)$, such that $\Phi$ is an injective $C^3$ immersion on $[-\epsilon',\epsilon']\times\Gamma$. Because $[-\epsilon',\epsilon']\times\Gamma$ is compact, by \cite[Proposition 4.22]{Lee}, we get $\Phi$ is a $C^3$ embedding.
	
\textbf{Step 2}: Denote $h(s,p)=\langle\Phi(s,p),e_n\rangle$, $s\in[-\epsilon',0],p\in\Gamma$. We have $h(0,p)=0$, and
\begin{align}
	\frac{\partial}{\partial s}h(0,p)=\langle D_s\Phi|_{(0,p)},e_n\rangle=\langle D_s\varphi|_{(0,p)},-\xi(p)\rangle\langle-\xi(p),e_n\rangle>0.\nonumber
\end{align}
By continuity, there exists $\epsilon_D\in(0,\epsilon')$, such that $\frac{\partial}{\partial s}h(s,p)>0$  for any $s\in(-\epsilon_D,0),p\in\Gamma$. So when $t\in(-\epsilon_D,0)$, $h(t,p)=h(0,p)+\int_{0}^{t}\frac{\partial}{\partial s}h(s,p)ds<0$. Thus $\Phi([-\frac{\epsilon_D}{2},0)\times \Gamma)\subset\mathbb{R}^n_-$.

	Denote $\tilde{\Sigma}=\Sigma\cup\Phi\big([-\frac{\epsilon_D}{2},0]\times \Gamma\big)$. For any $p\in\Gamma$, there exists a neighborhood of $p$ in $\Gamma$, denoted by $V_p$, satisfying $V_p\cong\mathbb{R}^{n-2}$. Since $\Phi$ is an embedding, for any $\delta'\in(0,\frac{\epsilon_D}{2})$, there is
	\begin{align}
	\Phi([-\frac{\epsilon_D}{2},-\frac{\epsilon_D}{2}+\delta')\times V_p)	\cong[-\frac{\epsilon_D}{2},-\frac{\epsilon_D}{2}+\delta')\times V_p\cong\overline{\mathbb{R}_+^{n-1}}.\nonumber
	\end{align}
	And if $s\in(-\frac{\epsilon_D}{2},0]$, then 
	\begin{align}
		\Phi((s-\delta',s+\delta')\times V_p)\cong(s-\delta',s+\delta')\times V_p\cong \mathbb{R}^{n-1}.\nonumber
	\end{align}
	Thus $\partial\tilde{\Sigma}=\Phi\big(\{-\frac{\epsilon_D}{2}\}\times\Gamma\big)$, which is compact in $\mathbb{R}^n_-$. Since $\bar{\Omega}\subset\overline{\mathbb{R}^n_+}$, we have $\mathrm{dist}(\partial\tilde{\Sigma},\bar{\Omega})>0$.
	
\end{proof}

Now we have already extended the Dirichlet boundary to $\tilde{\Sigma}:=\Sigma\cup\Phi\big([-\frac{\epsilon_D}{2},0]\times \Gamma\big)$. Choose a coordinate atlas $\{(V_k,\{p_i\}_{i=1}^{n-2})\}_{k=1}^m$ of $\Gamma$ and assume on each $\Phi( [0,\epsilon_D)\times V_k)$, $$\nu=s_k\cdot\frac{D_s\varphi\times D_{p_1}\varphi\times...\times D_{p_{n-2}}\varphi}{|D_s\varphi\times D_{p_1}\varphi\times...\times D_{p_{n-2}}\varphi|},s_k\in\{-1,1\}.$$ Then  define a global unit normal field
\begin{align}
	\tilde{\nu}=\left\{\begin{array}{rl}
		&\nu,\ x\in\Sigma\nonumber\\
		&s_k\cdot\frac{D_s\Phi\times D_{p_1}\Phi\times...\times D_{p_{n-2}}\Phi}{|D_s\Phi\times D_{p_1}\Phi\times...\times D_{p_{n-2}}\Phi|},x\in \Phi\big([-\frac{\epsilon_D}{2},0]\times V_k\big)\nonumber
	\end{array}\right.
\end{align}
There is $\tilde{\nu}\in C^2(\tilde{\Sigma},\mathbb{S}^{n-1})$, and $\tilde{\nu}|_{\bar{\Sigma}}=\nu$.

For any $\rho>0$, define \begin{align}
	\mathcal{N}_{\rho}:=\{x=p-\tilde r\tilde\nu(p)|p\in \tilde{\Sigma}\backslash \partial\tilde{\Sigma},\tilde r\in(-\rho,\rho)\}.\nonumber
\end{align}
From \cite[Chapter 2, Section 3]{GP}, there exists some $\tilde{\rho}\in(0,\frac{\mathrm{dist}(\partial\tilde{\Sigma},\bar{\Omega})}{2})$, such that

\begin{align}
	\mathcal{F}:(-\tilde{\rho},\tilde{\rho})\times(\tilde{\Sigma}\backslash \partial\tilde{\Sigma}) \rightarrow\mathcal{N}_{\tilde{\rho}},\ (\tilde r,p)\mapsto p-\tilde r\tilde\nu(p).\nonumber
\end{align}
is a diffeomorphism, and $\mathrm{dist}(p-\tilde r\tilde\nu(p),\tilde{\Sigma})=|\tilde{r}|$. Define the function
\begin{align}
	d:\mathcal{N}_{\tilde{\rho}}\rightarrow\mathbb{R},\ x=p-\tilde r\tilde\nu(p)\mapsto \tilde r.\nonumber
\end{align}

Since \(\bar{\Sigma}\pitchfork\bar{T}\) and \(\tilde{\nu}\) extends the outward unit normal of \(\Sigma\), the local one-sidedness of \(\Omega\) and the compactness of \(\bar{\Sigma}\) imply that, after shrinking \(\tilde{\rho}\) if necessary, \(d\geq 0\) on \(\bar{\Omega}\cap\mathcal N_{\tilde{\rho}}\). For any $p\in\tilde{\Sigma}\backslash \partial\tilde{\Sigma},\tilde r\in(-\tilde{\rho},\tilde{\rho})$, direct computation  gives that $Dd(p-\tilde r\tilde\nu(p))=-\tilde\nu(p)$. Then $d\in C^3(\mathcal{N}_{\tilde{\rho}})$.
\subsection{Global $C^1$ Estimates}\label{Global C1 Estimates}
We begin to prove the $C^1$ estimates. The underlying argument is the classical barrier method for boundary gradient estimates described at the beginning of \cite[Chapter 14]{GT}.  The distance function constructed in Subsection \ref{Extension of the Dirichlet Boundary} serves as the independent variable of the  barrier.
\begin{prop}\label{C1 esti}
	For any $t\in\mathcal{I}$, if $u_t\in C^2(\bar{\Omega}\backslash\Gamma)\cap C^1(\bar{\Omega})$ is a solution of (\ref{CMC t equ}), then there is
	\begin{align}
		|u_t|_{C^1(\bar{\Omega})}\le \sqrt{\frac{(n-1)a_0^2+(1-a_0^2)\beta^2}{(1-a_0^2)(1-\beta^2)}}\cdot(\mathrm{diam}(\Omega)+1).\nonumber
	\end{align}
	Here $a_0\in(0,1)$ is a constant depending on $\beta,\theta_0,n,H,\delta_0,\Omega$.
\end{prop}
\begin{proof}
	\textbf{Step 1}: Choose an orthonormal frame of $\tilde{\Sigma}$ and denote it to be $\{E_i\}^{n-1}_{i=1}$. On $\tilde{\Sigma}$, there is
\begin{align}
	-\Delta d=-\sum_{i=1}^{n-1}D^2d(E_i,E_i)-D^2d(\tilde\nu,\tilde\nu)=\sum_{i=1}^{n-1}\langle D_{E_i}\tilde\nu,E_i \rangle+\langle D_{\tilde\nu}\tilde\nu,\tilde\nu\rangle=(n-1)H_{\tilde{\Sigma}}.\nonumber
\end{align} 

Since $\tilde{\nu}\in C^2(\tilde{\Sigma},\mathbb{S}^{n-1})$,  $\tilde{\nu}|_{\bar{\Sigma}}=\nu$, and $-\Delta d=(n-1)H_\Sigma\ge nH+\delta_0$ on $\bar{\Sigma}$,  by continuity, we can assume the constant $\epsilon_D$ in Lemma \ref{extension of boundary} is small enough to satisfy 
\begin{align}
	-\Delta d	\ge nH+\frac{3\delta_0}{4}\ \text{on $\tilde{\Sigma}$.}\nonumber
\end{align}  Besides, on $\Gamma$ there is $Dd\cdot\eta=(-\nu)\cdot\eta=\cos\theta\ge\cos\theta_0$.

Again from continuity, there exists $\hat{\rho}\in (0,\tilde{\rho})$, such that 
\begin{align}
	&-\Delta d	\ge nH+\frac{\delta_0}{2}\ \text{in $\mathcal{N}_{\hat{\rho}}$.}\label{Laplace d inner}\\
	&Dd\cdot\eta>\frac{|\beta|+\cos\theta_0}{2}\ \text{on $\mathcal{N}_{\hat{\rho}}\cap T$.}\label{derivative of d bdry}
\end{align}

\textbf{Step 2}: Choose $a_0\in(0,1)$, such that 
\begin{align}
	 &(nH+\frac{\delta}{2})a_0-\frac{2(1-a_0)}{\hat{\rho}}\ge nH,\label{inner}\\
	 	&a_0>\frac{2|\beta|}{|\beta|+\cos\theta_0}\label{bdry}.
\end{align}
For $\tilde r\in[0,\hat{\rho})$, denote
\begin{align}
	&s(\tilde r)=1-(1-a_0)(1-\frac{\tilde r}{\hat{\rho}})^2,\ \ \psi(\tilde r)=\int_{0}^{\tilde r}\frac{s(\tau)}{\sqrt{1-s(\tau)^2}}d\tau.\nonumber
\end{align}  There is $s(\tilde r)\in[a_0,1)$, and
\begin{align}
	\psi(\tilde r)\ge\frac{1}{\sqrt{2}}\int_{0}^{\tilde r}\frac{s(\tau)}{\sqrt{1-s(\tau)}}d\tau
	=\frac{1}{\sqrt{2(1-a_0)}}\big[\hat{\rho}\ln\frac{1}{1-\frac{\tilde r}{\hat{\rho}}}-(1-a_0)\int_{0}^{\tilde r}1-\frac{\tau}{\hat{\rho}}d\tau\big].\nonumber
\end{align}
So $\lim\limits_{\tilde r\rightarrow\hat{\rho}}\psi(\tilde r)=+\infty$. 

Let $w(x):=-\psi(d(x))$. There is $w|_{\tilde{\Sigma}}=0$ and $\lim\limits_{d(x)\rightarrow\hat{\rho}}w(x)=-\infty$. Then we can choose some  $\epsilon_t>0$  with $w(x)\le \inf\limits_{x\in\bar{\Omega}}u_t(x)$ if $x=p-(\hat{\rho}-\epsilon_t)\tilde\nu(p),\ p\in  \tilde{\Sigma}$. 

We have in $\mathcal{N}_{\hat{\rho}-\epsilon_t}\cap \Omega$, by (\ref{Laplace d inner}), (\ref{inner}),
\begin{align}
	\mathrm{div}(\frac{Dw}{\sqrt{1+|Dw|^2}})=&-s'(d)-s(d)\Delta d\ge -s'(d)+(nH+\frac{\delta_0}{2})s(d)\nonumber\\
	\ge& -\frac{2}{\hat{\rho}}(1-a_0)+(nH+\frac{\delta_0}{2})a_0\ge tnH=\mathrm{div}(\frac{Du_t}{\sqrt{1+|Du_t|^2}}).\nonumber
\end{align}
And on $\mathcal{N}_{\hat{\rho}-\epsilon_t}\cap T$, by (\ref{derivative of d bdry}), (\ref{bdry}),
\begin{align}
	&\frac{Dw}{\sqrt{1+|Dw|^2}}\cdot\eta=-s(d)Dd\cdot\eta\le-a_0\cdot\frac{|\beta|+\cos\theta_0}{2}<t\beta=\frac{Du_t}{\sqrt{1+|Du_t|^2}}\cdot\eta.\nonumber
\end{align}

For any $x=p-\tilde r\tilde\nu(p)$ with $p\in \partial\tilde{\Sigma}$ and $\tilde r\in (0,\hat{\rho}-\epsilon_t)$, there is 
\begin{align}
	\mathrm{dist}(x,\bar{\Omega})\ge\mathrm{dist}(p,\bar{\Omega}) -\tilde r> \mathrm{dist}(\partial\tilde{\Sigma},\bar{\Omega})-\frac{\mathrm{dist}(\partial\tilde{\Sigma},\bar{\Omega})}{2}>0.\nonumber
\end{align}
Combining with $\partial\tilde{\Sigma}\subset \mathbb{R}^n_-$,
we have $\{x=p-\tilde r\tilde\nu(p)|p\in  \partial\tilde{\Sigma},\tilde r\in[0,\hat{\rho}-\epsilon_t)\}\cap\bar\Omega=\emptyset.$ 

Thus for the domain $\mathcal{N}_{\hat{\rho}-\epsilon_t}\cap \Omega$, we have $$\partial(\mathcal{N}_{\hat{\rho}-\epsilon_t}\cap \Omega)=\bar{\Sigma}\cup (\mathcal{N}_{\hat{\rho}-\epsilon_t}\cap T)\cup (\{x=p-(\hat{\rho}-\epsilon_t)\tilde\nu(p)|p\in  \tilde{\Sigma}\}\cap\Omega).$$
Then apply \cite[Theorem 4.2]{Tang13}, we get
\begin{align}
	\text{$w\le u_t$ in  $\overline{\mathcal{N}_{\hat{\rho}-\epsilon_t}\cap \Omega}$.}\nonumber
\end{align}  

\textbf{Step 3}: For any $p\in\Sigma$, any $s\in (0,\hat{\rho}-\epsilon_t)$ small enough,  the above argument yields that  $-\psi(s)\le u_t(p-s\nu(p))$. Then 
\begin{align}
	D_\nu u_t(p)=\lim\limits_{s\rightarrow0}\frac{u_t(p-s\nu(p))-u_t(p)}{-s}\le \lim\limits_{s\rightarrow0}\frac{\psi(s)-\psi(0)}{s}=\psi'(0)=\frac{a_0}{\sqrt{1-a_0^2}}.\nonumber
\end{align}
Since $\beta<0$, as in the argument of Remark \ref{sign of u} we get $u_t\le0$. Because $u_t=0$ on $\bar{\Sigma}$, we have $D_\nu u_t\ge0$ on $\bar{\Sigma}$. Thus $|Du_t(p)|=|D_\nu u_t(p)|\le \frac{a_0}{\sqrt{1-a_0^2}}.$

When $p\in\Gamma$, from $|Du_t(p)|=|D_\nu u_t(p)|$ and (\ref{compatibility at the edge}) we have $$\frac{|Du_t|}{\sqrt{1+|Du_t|^2}}= \frac{t|\beta|}{\cos\theta}\le \frac{2|\beta|}{|\beta|+\cos\theta_0}<a_0. $$
Now we can get
\begin{align}\label{Dut Sigma}
	|Du_t|_{0;\bar{\Sigma}}\le \frac{a_0}{\sqrt{1-a_0^2}}.
\end{align} 

 For any $k=1,...,n-1$,  since $u_t\in C^2(\bar{\Omega}\backslash\Gamma)\cap C^1(\bar{\Omega})$ solves (\ref{CMC t equ}), from \cite[Theorem 6.17]{GT}, we know $u_t\in C^3(\Omega)$. Then we can compute that 
	\begin{align}
		&0=D_k\big(\mathrm{div}(\frac{Du_t}{\sqrt{1+|Du_t|^2}})\big)=D_i\big(\big[\frac{\delta_{ij}}{(1+|Du_t|^2)^\frac{1}{2}}-\frac{D_iu_tD_ju_t}{(1+|Du_t|^2)^\frac{3}{2}}\big]\cdot D_jD_k u_t\big)\ \ \text{in}\ \Omega.\nonumber\\
		&0=D_k\big(\frac{D u_t}{\sqrt{1+|Du_t|^2}}\cdot \eta\big)=\big[\frac{\delta_{ij}}{(1+|Du_t|^2)^\frac{1}{2}}-\frac{D_iu_tD_ju_t}{(1+|Du_t|^2)^\frac{3}{2}}\big]\cdot\eta_i\cdot D_jD_k u_t\ \ \text{on}\ T.\nonumber
	\end{align}
	 Then $\pm D_k u_t-\frac{a_0}{\sqrt{1-a_0^2}}$ are classical solutions of the linear elliptic equation
	\begin{align}
		\left\{\begin{array}{rl}
		&D_i(a^{ij}_tD_jv)=0\ \ \text{in}\ \Omega.\nonumber\\
		&a^{ij}_t\eta_iD_jv=0\ \ \text{on}\ T.\nonumber
		\end{array}\right.
	\end{align}
Here $a^{ij}_t=\frac{\delta_{ij}}{(1+|Du_t|^2)^\frac{1}{2}}-\frac{D_iu_tD_ju_t}{(1+|Du_t|^2)^\frac{3}{2}}$.

Since
\[
\pm D_k u_t-\frac{a_0}{\sqrt{1-a_0^2}}\leq 0
\quad\text{on }\bar{\Sigma},
\]
the strong maximum principles
\cite[Corollaries 1.21 and 1.22]{Lieberman},
applied locally away from $\Gamma$,
yield
\begin{align}
	|D_k u_t|_{0;\bar{\Omega}}
	\leq \frac{a_0}{\sqrt{1-a_0^2}},
	\qquad k=1,\ldots,n-1.\nonumber
\end{align}

	On $T$, from $-\frac{D_nu_t}{\sqrt{1+|Du_t|^2}}=t\beta$, we have $|D_nu_t|^2=\frac{t^2\beta^2(1+\sum\limits_{k=1}^{n-1}|D_k u_t|^2)}{1-t^2\beta^2}\le \frac{\beta^2(1+(n-2)a_0^2)}{(1-a_0^2)(1-\beta^2)}$. Combining this with (\ref{Dut Sigma}), it yields
	\begin{align}
		&|Du_t|_{0;\partial\Omega}\le \sqrt{\frac{(n-1)a_0^2+(1-a_0^2)\beta^2}{(1-a_0^2)(1-\beta^2)}}.\nonumber
	\end{align}
	
	\textbf{Step 4}: From the proof of Lemma \ref{lpls P}, we know
	\begin{align}
	\Delta_{M_{u_t}}\frac{1}{\sqrt{1+|Du_t|^2}}=-\frac{|A|_{g_{M_{u_t}}}^2}{\sqrt{1+|Du_t|^2}}\le0\ \text{in $\Omega$}.\nonumber
\end{align}
	So by \cite[Corollary 3.2]{GT},  there is $\frac{1}{\sqrt{1+|Du_t|^2}}\ge \frac{1}{\sqrt{1+|Du_t|_{0;\partial\Omega}^2}}$ in $\bar{\Omega}$. Then \begin{align}
		&|Du_t|_{0;\Omega}\le \sqrt{\frac{(n-1)a_0^2+(1-a_0^2)\beta^2}{(1-a_0^2)(1-\beta^2)}}.\nonumber
	\end{align}
	
Finally, for any $x\in\mathring{\Omega}$, let $s_x=\sup\{s>0|x+re_n\in\Omega,\forall r\in[0,s)\}$, by continuity we get $x+s_xe_n\in \Sigma$. Then $$|u_t(x)|=|u_t(x)-u_t(x+s_xe_n)|\le |Du_t|_{0;\bar\Omega}s_x\le\sqrt{\frac{(n-1)a_0^2+(1-a_0^2)\beta^2}{(1-a_0^2)(1-\beta^2)}}\cdot\mathrm{diam}(\Omega).$$
Since $u_t\in C^{1}(\bar{\Omega})$, there is $|u_t|_{0;\bar\Omega}\le \sqrt{\frac{(n-1)a_0^2+(1-a_0^2)\beta^2}{(1-a_0^2)(1-\beta^2)}}\cdot\mathrm{diam}(\Omega).$ Now we have 
	\begin{align}
		|u_t|_{C^1(\bar{\Omega})}\le \sqrt{\frac{(n-1)a_0^2+(1-a_0^2)\beta^2}{(1-a_0^2)(1-\beta^2)}}\cdot(\mathrm{diam}(\Omega)+1).\nonumber
	\end{align}
\end{proof}

 Denote the upper bound $\sqrt{\frac{(n-1)a_0^2+(1-a_0^2)\beta^2}{(1-a_0^2)(1-\beta^2)}}\cdot(\mathrm{diam}(\Omega)+1)$ obtained in Proposition \ref{C1 esti} by $M_1$.  Recall the notation  $a^{ij}_t=\frac{\delta_{ij}}{(1+|Du_t|^2)^\frac{1}{2}}-\frac{D_iu_tD_ju_t}{(1+|Du_t|^2)^\frac{3}{2}}$. From Proposition \ref{C1 esti}, we have for any $x\in\bar{\Omega}$ and any $\xi\in\mathbb{R}^n$, 
\begin{align}\label{uniform elliptic}
	\frac{|\xi|^2}{(1+M_1^2)^\frac{3}{2}}	\le a_t^{ij}(x)\xi_i\xi_j\le|\xi|^2.
\end{align}
Thus the elliptic coefficients of (\ref{CMC t equ}) are uniformly bounded.

\subsection{Local H\"older Gradient Estimates}\label{Local Holder Gradient Estimates}
In this part, we establish local Hölder estimates for the gradient. We need a quantitative description of the geometry of $\Omega$ near $\Gamma$, which will allow us to choose appropriate local scales.

Recall the constant $\epsilon_0$ and the notation
\begin{align}
	U_r(\Gamma):=\{x\in\mathbb{R}^n,d_\Gamma(x)<r\}\nonumber
\end{align}
introduced in Section \ref{Preliminaries}.

The following lemma shows that the portion of $\bar{\Omega}$ in a tubular neighborhood of $\Gamma$   is contained in a wedge with a fixed opening angle. This geometric condition has been formulated by Lieberman (\cite[Section 2]{Lie86}, \cite[Section 2]{Lie89}).
\begin{lemma}\label{wedge coordinate}
	There exist constants
	\begin{align}
		r_0=\frac{1}{4}\min\{\epsilon_0,\mathrm{dist}(\Gamma,\mathbb{R}^n\backslash\mathcal{N}_{\tilde{\rho}} ),\frac{2m}{|d|_{C^2(\mathcal{N}_{\tilde{\rho}})}},1\},\ \ \theta_1=\frac{1}{2}(\theta_0+\arccos|\beta|),\nonumber
	\end{align}
	with $m=\min\{\sin(\theta_1-\theta_0),\sin(\pi-\min\limits_{p\in\Gamma}\theta(p))\}$, such that
	\begin{align}
		(\bar{\Omega}\backslash\Gamma)\cap U_{r_0}(\Gamma)\subset\Psi(\Gamma\times(0,r_0)\times[0,\theta_1)).\nonumber
	\end{align}
	Here $\Psi$ is defined in (\ref{global tubular}).
\end{lemma}
	\begin{figure}[htbp]
	\centering
	\includegraphics[width=.58\textwidth]{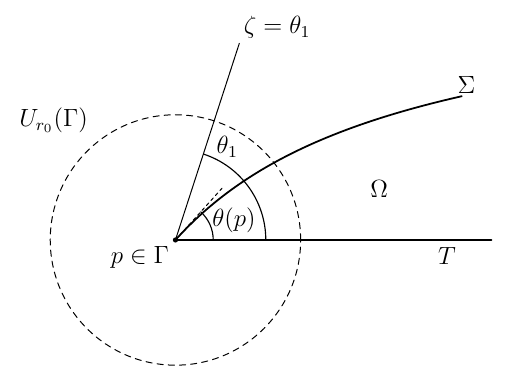}
	\caption{Wedge structure near $\Gamma$}
\end{figure}

\begin{proof}
From the definition of $r_0$, there is $U_{2r_0}(\Gamma)\subset\subset\mathcal{N}_{\tilde{\rho}}$. So we can	define the function
	\begin{align}
		F:\Gamma\times(0,r_0)\times\mathbb{S}^1\rightarrow\mathbb{R}, (p,r,\zeta)\mapsto d\circ\Psi(p,r,\zeta).\nonumber
	\end{align}	
	Here $\Psi$ is defined in (\ref{global tubular}).	Then there exists $r_*\in(0,r_0)$ with 
	\begin{align}
		F(p,r,\zeta)=&F(p,0,\zeta)+D_rF(p,0,\zeta)\cdot r+\frac{1}{2}D^2_rF(p,r_*,\zeta)\cdot r^2\nonumber\\
		=&Dd(p)\cdot(-\cos\zeta\mu\big|_p-\sin\zeta\eta\big|_p)r+\frac{1}{2}D^2d(D_r\Psi,D_r\Psi)\big|_{(p,r_*,\zeta)}\cdot r^2\nonumber\\
		=&\sin(\theta(p)-\zeta)\cdot r+\frac{1}{2}D^2d(D_r\Psi,D_r\Psi)\big|_{(p,r_*,\zeta)}\cdot r^2\nonumber
	\end{align}
	for any $ (p,r,\zeta)\in \Gamma\times(0,r_0)\times\mathbb{S}^1$. So we have
	\begin{align}\label{distance bound}
		\big|F(p,r,\zeta)-\sin(\theta(p)-\zeta)\cdot r\big|\le \frac{1}{2}|d|_{C^2(\mathcal{N}_{\tilde{\rho}})}r^2.
	\end{align}
	
	If $\zeta\in[\theta_1,\pi]$, then for any $p\in\Gamma,r\in(0,r_0)$,  there is
	\begin{align}
		F(p,r,\zeta)\le -\sin(\zeta-\theta(p))\cdot r+\frac{1}{2}|d|_{C^2(\mathcal{N}_{\tilde{\rho}})}r^2
		\le r[-m+\frac{1}{2}|d|_{C^2(\mathcal{N}_{\tilde{\rho}})}r]<0.\nonumber
	\end{align}
	
	Because $\bar{\Omega}\cap U_{r_0}(\Gamma)\subset\bar{\Omega}\cap\mathcal N_{\tilde{\rho}}$, there is $d(x)\ge0$ on $(\bar{\Omega}\backslash\Gamma)\cap U_{r_0}(\Gamma)$. So we have 
	\begin{align}
		(\bar{\Omega}\backslash\Gamma)\cap U_{r_0}(\Gamma)\subset\Psi(\Gamma\times(0,r_0)\times[0,\theta_1)).\nonumber
	\end{align}
	
\end{proof}

Using the wedge description obtained in Lemma \ref{wedge coordinate}, we show that for every $x\in\bar{\Omega}$, one can find a ball centered at $x$  which intersects at most one of the two boundary portions. Moreover, the radius of this ball is uniformly comparable to $d_\Gamma(x)$.

\begin{lemma}\label{one type bdry}
	There exists a constant $r_1=\frac{1}{2}\min\{\frac{\sin\frac{\theta_m}{2}}{|d|_{C^2(\mathcal{N}_{\tilde{\rho}})}},r_0\}$, where $\theta_m=\min\limits_{p\in\Gamma}\theta(p)$, such that for any $x\in\bar{\Omega}$,
	
	(1) if $x\in\bar{\Omega}\backslash U_{r_1}(\Gamma)$, then denote
	\begin{align}
		&\hat{\Sigma}=\bar{\Sigma}\backslash U_{\frac{r_1}{2}}(\Gamma),\ \hat{T}=\bar{T}\backslash U_{\frac{r_1}{2}}(\Gamma),\ R=\min\{\frac{\mathrm{dist}(\hat{\Sigma},\hat{T})}{5},\frac{r_1}{5}\},\nonumber
	\end{align} it holds either $B_{x}(2R)\cap \bar{\Sigma}=\emptyset$ or $B_{x}(2R)\cap \bar{T}=\emptyset$;
	
(2)	if $x\in (\bar{\Omega}\backslash\Gamma)\cap U_{r_1}(\Gamma)$, then let $\kappa=\frac{1}{32}\sin\frac{\theta_m}{2}$, it holds   either $B_{x}(8\kappa  d_\Gamma(x))\cap \bar{\Sigma}=\emptyset$ or $B_{x}(8\kappa  d_\Gamma(x))\cap \bar{T}=\emptyset$.
\end{lemma}
\begin{proof}
	\textbf{Step 1}: For any $x\in\bar{\Omega}\backslash U_{r_1}(\Gamma)$, 	
	suppose there exist $p\in B_{x}(2R)\cap \bar{\Sigma} $, $q\in B_{x}(2R)\cap \bar{T}$. Since $$d_\Gamma(p)\ge d_\Gamma(x)-|x-p|\ge r_1-2R>\frac{r_1}{2},$$
	we know $p\in \hat{\Sigma}$. The same argument yields $q\in \hat{T}$. However,
	\begin{align}
		\mathrm{dist}(\hat{\Sigma},\hat{T})\le |p-q|\le |p-x|+|q-x|\le\frac{4\mathrm{dist}(\hat{\Sigma},\hat{T})}{5}.\nonumber
	\end{align}
	This is a contradiction. Thus either $B_{x}(2R)\cap \bar{\Sigma}=\emptyset$ or $B_{x}(2R)\cap \bar{T}=\emptyset$ holds.

\textbf{Step 2}:	For any $x\in (\bar{\Omega}\backslash\Gamma)\cap U_{r_1}(\Gamma)$, by the definition of $r_1$ and Lemma \ref{wedge coordinate}, we can write $x=\Psi(p,r,\zeta)$ with $(p,r,\zeta)\in \Gamma\times(0,r_1)\times[0,\theta_1)$. While $\zeta\in[0,\frac{\theta_m}{2}]$, use (\ref{distance bound}) we have
	\begin{align}
		\mathrm{dist}(x,\bar{\Sigma})\ge&d\circ\Psi(p,r,\zeta)\nonumber\\
		\ge&\sin(\theta(p)-\zeta)\cdot r-\frac{1}{2}|d|_{C^2(\mathcal{N}_{\tilde{\rho}})}r^2\nonumber\\
		\ge&(\sin\frac{\theta_m}{2}-\frac{1}{2}|d|_{C^2(\mathcal{N}_{\tilde{\rho}})}r)r\nonumber\\
		\ge&\frac{1}{2}\sin\frac{\theta_m}{2}\cdot d_\Gamma(x).\nonumber
	\end{align}
The last inequality comes from the definition of $r_1$.	And while $\zeta\in(\frac{\theta_m}{2},\theta_1]$, 
	\begin{align}
		\mathrm{dist}(x,\bar{T})\ge d_\Gamma(x)\sin\zeta\ge \frac{1}{2}\sin\frac{\theta_m}{2}\cdot d_\Gamma(x).\nonumber
	\end{align}
	Consequently, take $\kappa=\frac{1}{32}\sin\frac{\theta_m}{2}$, for any $x\in(\bar{\Omega}\backslash\Gamma)\cap U_{r_1}(\Gamma)$,   either $B_{x}(8\kappa  d_\Gamma(x))\cap \bar{\Sigma}=\emptyset$ or $B_{x}(8\kappa  d_\Gamma(x))\cap \bar{T}=\emptyset$  holds. 
\end{proof}

We are now in a position to get the local gradient Hölder estimates.
\begin{prop}\label{local ball Holder}
	For any $x\in\bar{\Omega}$, any $t\in\mathcal{I}$, if $u_t\in C^2(\bar{\Omega}\backslash\Gamma)\cap C^1(\bar{\Omega})$ is a solution of (\ref{CMC t equ}), then there exists a constant $\alpha_l\in(0,1)$, such that
	
	(1) there exists a constant $C_l>0$ depending on $\beta,\theta_0,n,H,\delta_0,\Omega$, such that if $x\in \bar{\Omega}\backslash U_{r_1}(\Gamma)$, then 
	\begin{align}
		[Du_t]_{\alpha_l;\Omega\cap B_{x}(\frac{R}{4})}\le C_l;\nonumber
	\end{align}
	
	(2) there exists a constant $c_l>0$ depending on $\beta,\theta_0,n,H,\delta_0,\Omega$, such that 
	if $x\in(\bar{\Omega}\backslash\Gamma)\cap U_{r_1}(\Gamma)$,  then
	\begin{align}
		[Du_t]_{\alpha_l;\Omega\cap B_{x}(\kappa  d_\Gamma(x))}\le c_l d_\Gamma(x)^{-\alpha_l}.\nonumber
	\end{align}
\end{prop}
\begin{proof}
	For any $x\in\bar{\Omega}\backslash\Gamma$, denote
	\begin{align}
		r_x=\left\{\begin{array}{rl}
			&\frac{R}{4},\ x\in \bar{\Omega}\backslash U_{r_1}(\Gamma),\nonumber\\
			&\kappa d_\Gamma(x),\ x\in (\bar{\Omega}\backslash\Gamma)\cap U_{r_1}(\Gamma).\nonumber
		\end{array}\right.
	\end{align}
From Lemma \ref{one type bdry}, either $B_x(8r_x)\cap \bar{\Sigma}=\emptyset$, or $B_x(8r_x)\cap \bar{T}=\emptyset$.

	\textbf{Step 1}:  If $B_x(8r_x)\cap \bar{\Sigma}=\emptyset$, then for any $x^1,x^2\in B_{x}(r_x)\cap\Omega$, 
	first consider the case $|x^1-x^2|<\frac{r_x}{2}$. In this case, $B_{x^1}(2|x^1-x^2|)\subset B_{x^1}(r_x)\subset B_{x}(2r_x)$. From \cite[Lemma 11.1, Theorem 11.2]{Lieberman}, we know that  there exist  constants $\alpha_o\in(0,1)$ and $c_o>0$ depending on $n$ and $M_1$, such that 
	\begin{align}
		|Du_t(x^1)-Du_t(x^2)|\le& \mathop{\mathrm{osc}}\limits_{\Omega\cap B_{x^1}(2|x^1-x^2|)}Du_t\le c_o(\frac{2|x^1-x^2|}{r_x})^{\alpha_o}(\mathop{\mathrm{osc}}\limits_{\Omega\cap B_{x^1}(r_x)}Du_t+(1+M_1^2)^\frac{3}{2}nH\cdot r_x)\nonumber\\
		\le&2c_o(2M_1+(1+M_1^2)^\frac{3}{2}nH)(\frac{|x^1-x^2|}{r_x})^{\alpha_o}.\nonumber
	\end{align}
And in the case		$|x^1-x^2|\ge \frac{r_x}{2}$, we have $\frac{|Du_t(x^1)-Du_t(x^2)|}{|x^1-x^2|^{\alpha_o}}\le \frac{2^{\alpha_o+1}M_1}{r_x^{\alpha_o}}$.
	
	Thus when $B_x(8r_x)\cap \bar{\Sigma}=\emptyset$,
	\begin{align}
		[Du_t]_{\alpha_o;\Omega\cap B_{x}(r_x)}\le C(n,H,M_1)r_x^{-\alpha_o}.\nonumber
	\end{align}
	
	

	\textbf{Step 2}: If $B_{x}(8r_x)\cap \bar{T}=\emptyset$, we additionally assume that $B_{x}(2r_x)\cap\bar{\Sigma}\not=\emptyset$. Otherwise, we apply the interior gradient Hölder estimate. Define 
	\begin{align}
		&U_1=\{z|x+r_xz\in B_{x}(r_x)\cap\Omega\},\ \Sigma_1=\{z|x+r_xz\in B_{x}(r_x)\cap\Sigma\},\nonumber\\
		&U_2=\{z|x+r_xz\in B_{x}(2r_x)\cap\Omega\},\ \Sigma_2=\{z|x+r_xz\in B_{x}(2r_x)\cap\Sigma\}.\nonumber
	\end{align}
	Then $U_1\cup\Sigma_1\subset\subset U_2\cup\Sigma_2$. Denote
	\begin{align}
		\tilde{u}_t(z)=\frac{u_t(x+r_xz)}{r_x},z\in U_2\cup\Sigma_2.\nonumber
	\end{align}  
	 It holds that  
	\begin{align}
		\mathrm{div}(\frac{D\tilde{u}_t}{\sqrt{1+|D\tilde{u}_t|^2}})=r_xtnH,\ \forall z\in U_2\cup\Sigma_2.\nonumber\nonumber
	\end{align}
	And $|D\tilde{u}_t|_{0;U_2\cup\Sigma_2}=|Du_t|_{0;B_{x}(2r_x)\cap\Omega}\le M_1$. 
	
	Besides,
	for any $y\in B_{x}(2r_x)\cap\Omega$, choose  $p_y\in \bar\Sigma$ with $|y-p_y|=\mathrm{dist}(y,\bar\Sigma)$. 
	For any $s\in(0,1]$, there is
	\begin{align}
		\mathrm{dist}(sy+(1-s)p_y,\bar{\Sigma})\ge \mathrm{dist}(y,\bar{\Sigma})- |y-(sy+(1-s)p_y)|=s\cdot\mathrm{dist}(y,\bar\Sigma)>0.\nonumber
	\end{align}
And 
	\begin{align}
		\mathrm{dist}(sy+(1-s)p_y,\bar{T})\ge& \mathrm{dist}(y,\bar T)-|y-(sy+(1-s)p_y)|\nonumber\\
		\ge&\mathrm{dist}(x,\bar T)-|x-y|-(1-s)\mathrm{dist}(y,B_{x}(2r_x)\cap\bar\Sigma)\nonumber\\
		\ge&8r_x-2r_x-4r_x>0.\nonumber
	\end{align}
	So $\big\{sy+(1-s)p_y|s\in(0,1]\big\}\cap\partial\Omega=\emptyset$. Because $y\in\Omega$, we have, for any $s\in[0,1]$, that $sy+(1-s)p_y\in\bar{\Omega}$. 
	Then we get
	\begin{align}
		&|u_t(y)|=|u_t(y)-u_t(p_y)|\le|Du_t|_{0;\Omega}\cdot \mathrm{dist}(y,\bar\Sigma)\le |Du_t|_{0;\Omega}\cdot \mathrm{dist}(y,B_{x}(2r_x)\cap\bar\Sigma)\le 4r_xM_1.\nonumber
	\end{align}
This implies that $|\tilde{u}_t|_{0;U_2\cup\Sigma_2}\le 4M_1$. Now we have $|\tilde{u}_t|_{1;U_2\cup\Sigma_2}\le 5M_1$.
	
	Since $\mathrm{dist}(U_1\cup\Sigma_1,\partial U_2\backslash\Sigma_2)\ge1$, by \cite[(13.41)]{GT}, there exist constants $\alpha_d\in(0,1)$ and $c_d>0$ depending on $n$, $H$, $M_1$, $\Sigma$, such that 
	\begin{align}
		[D\tilde{u}_t]_{\alpha_d;U_1\cup\Sigma_1}\le c_d.\nonumber
	\end{align}
	This implies 
	\begin{align}
		[Du_t]_{\alpha_d;\Omega\cap B_{x}(r_x)}\le c_dr_x^{-\alpha_d}.\nonumber
	\end{align}
	
	Combining the above arguments, we get there exist constants $\alpha_l\in(0,1)$ and $c_l>0$ depending on $\beta,\theta_0,n,H,\delta_0,\Omega$, such that for any $x\in\bar{\Omega}\backslash\Gamma$, 
	\begin{align}
		[Du_t]_{\alpha_l;\Omega\cap B_{x}(r_x)}\le c_l r_x^{-\alpha_l}.\nonumber
	\end{align}
	Then we get the conclusion from the definition of $r_x$.
\end{proof}	

\subsection{Barrier Arguments Near the Edge}\label{Barrier Arguments Near the Edge}
To obtain a global Hölder estimate, we need   to get  the growth behavior of $Du_t$ near $\Gamma$. We follow the polar barrier method   originally introduced by  Miller (\cite{Mil67}), which was adapted by  \cite{Lie86, Lie89 ,Tang13}    to linear and  quasilinear mixed boundary problems.

To apply this framework, it is convenient to express the capillary boundary condition in the form of a nonlinear oblique operator. For any $t\in\mathcal{I}$, if $u_t\in C^2(\bar{\Omega}\backslash\Gamma)\cap C^1(\bar{\Omega})$ is a solution of (\ref{CMC t equ}), from $\frac{D u_t}{\sqrt{1+|Du_t|^2}}\cdot \eta=t\beta\ \text{on}\ \bar T$, we have  $$D_nu_t=\frac{-t\beta}{\sqrt{1-t^2\beta^2}}\cdot\sqrt{1+|D'u_t|^2}\ \text{on}\ \bar T.$$
 Here $D'u_t=(D_1u_t,...,D_{n-1}u_t)$.
 
  Then denote
\begin{align}
	b_t(p)=p_n+\frac{t\beta}{\sqrt{1-t^2\beta^2}}\cdot\sqrt{1+|p'|^2},\ p=(p',p_n)\in\mathbb{R}^n.\nonumber
\end{align}
There is $b_t(Du_t)=0$ on $\bar{T}$, and for any $p\in\mathbb{R}^n$, 
\begin{align}\label{estimation Dbt}
	D_pb_t(p)\cdot e_n=1,\ |D_{p'}b_t(p)|=\big|\frac{t\beta}{\sqrt{1-t^2\beta^2}}\cdot\frac{p'}{\sqrt{1+|p'|^2}}\big|\le \frac{|\beta|}{\sqrt{1-\beta^2}}.
\end{align}

We also introduce the auxiliary function
\begin{align}\label{bdry correction}
	\phi_t(x)=\frac{t\beta d(x)}{\sqrt{\cos^2\theta(\mathcal{P}_\Gamma(x))-t^2\beta^2}},\ x\in U_{r_0}(\Gamma).
\end{align}
Here $\mathcal{P}_\Gamma$ is defined in Section~\ref{Preliminaries}.

Now construct the Miller-type barrier needed for the linearized operators and the boundary condition associated with (\ref{CMC t equ}).
\begin{lemma}\label{Miller Barrier}
	There exist some constants $\sigma\in(0,1)$, $r_2\in(0,r_0)$, $\hat{C}_1,\hat{C}_2,\hat{C}_3,\hat{C}_4>0$ depending on $\beta,\theta_0,n,H,\delta_0,\Omega$, and a function $W\in C^2(\overline{\Omega\cap U_{r_2}(\Gamma)})$, with 
		\begin{align} 
	\left\{\begin{array}{rl}
			&\hat{C}_1 d_\Gamma(x)^{1+\sigma}\le W\le \hat{C}_2d_\Gamma(x)^{1+\sigma},\  x\in \Omega\cap U_{r_2}(\Gamma).\nonumber\\
			&a^{ij}_tD_{ij}W\le -\hat{C}_3d_\Gamma(x)^{\sigma-1},\  x\in \Omega\cap U_{r_2}(\Gamma).\nonumber\\
			&\bar{b}_t\cdot DW\le -\hat{C}_4d_\Gamma(x)^\sigma,\ x\in T\cap U_{r_2}(\Gamma).\nonumber
					\end{array}\right.
	\end{align}
	Here $\bar{b}_t=\int_{0}^{1}D_pb_t(D\phi_t+s(Du_t-D\phi_t))ds$.
\end{lemma}	
	\begin{proof}
	\textbf{Step 1}: Since $\theta_1=\frac{1}{2}(\theta_0+\arccos|\beta|)<\arccos|\beta|$, we can choose a fixed constant $k\in(\frac{|\beta|}{\sqrt{1-\beta^2}},\cot\theta_1)$. Then $\cos\theta_1-k\sin\theta_1>0$, so we can furthermore fix a constant $\bar{\epsilon}\in(0,\min\{1,\frac{1}{2}(\cos\theta_1-k\sin\theta_1)\})$. Denote 
		\begin{align}
		&\omega(\zeta)=\cos\zeta-k\sin\zeta-\bar{\epsilon},\ \zeta\in[0,2\pi).\nonumber\\ &W(p,r,\zeta)=r^{1+\sigma}\omega(\zeta),\ (p,r,\zeta)\in \Gamma\times(0,r_0)\times\mathbb{S}^1.\nonumber
		\end{align}
Here $\sigma\in(0,\min\{1,\frac{\bar{\epsilon}}{1-\bar{\epsilon}},\frac{\bar{\epsilon}}{4(5+3k)(1+M_1^2)^\frac{3}{2}}\})$ is a fixed constant. When $\zeta\in[0,\theta_1]$, there is $\omega'(\zeta)=-\sin\zeta-k\cos\zeta<0$, thus 
\begin{align}
(\cos\theta_1-k\sin\theta_1-\bar{\epsilon})r^{1+\sigma}	\le W\le (1-\bar{\epsilon})r^{1+\sigma}\ \text{in $\Omega\cap U_{r_0}(\Gamma)$}.\nonumber
\end{align}	

\textbf{Step 2}: Recall the coordinate charts $\{\mathcal{V}_p,\Psi_p,(y',r,\zeta)\}_{p\in\Gamma}$ defined in Section~\ref{Preliminaries}. We compute the metric of $\mathbb{R}^n$  in each coordinate chart $\{\mathcal{V}_p,\Psi_p,(y',r,\zeta)\}$. 
\begin{align}
	g_{rr}=&g_{\mathbb{R}^n}(\partial_r\Psi_p,\partial_r\Psi_p)=1,\ g_{r\zeta}=g_{\mathbb{R}^n}(\partial_r\Psi_p,\partial_\zeta\Psi_p)=0,\
	g_{\zeta\zeta}= g_{\mathbb{R}^n}(\partial_\zeta\Psi_p,\partial_\zeta\Psi_p)=r^2,\nonumber\\ g_{ra}=&g_{\mathbb{R}^n}(\partial_r\Psi_p,\partial_{y_a}\Psi_p)=g_{\mathbb{R}^n}(e_r,\partial_{y_a}\phi_p^{-1}+r\partial_{y_a}e_r)=r\cdot\frac{1}{2}\partial_{y_a}[g_{\mathbb{R}^n}(e_r,e_r)]=0,\nonumber\\
	g_{\zeta a}=&g_{\mathbb{R}^n}(\partial_\zeta\Psi_p,\partial_{y_a}\Psi_p)=g_{\mathbb{R}^n}(re_\zeta,\partial_{y_a}\phi_p^{-1}+r\partial_{y_a}e_r)=r^2g_{\mathbb{R}^n}(e_\zeta,\partial_{y_a}e_r)\nonumber\\
	=&r^2g_{\mathbb{R}^n}(\sin\zeta\cdot\mu-\cos\zeta\cdot\eta,-\cos\zeta\cdot\partial_{y_a}\mu)\nonumber\\
	=&r^2(-\sin\zeta\cos\zeta\cdot\frac{1}{2}\partial_{y_a}[g_{\mathbb{R}^n}(\mu,\mu)]+\cos^2\zeta\cdot\partial_{y_a}[g_{\mathbb{R}^n}(\eta,\mu)])=0,\nonumber\\
	g_{ab}=&g_{\mathbb{R}^n}(\partial_{y_a}\Psi_p,\partial_{y_b}\Psi_p)=g_{\mathbb{R}^n}(\partial_{y_a}\phi_p^{-1}+r\partial_{y_a}e_r,\partial_{y_b}\phi_p^{-1}+r\partial_{y_b}e_r).\nonumber
\end{align}

On $T\cap U_{r_0}(\Gamma)$, 
\begin{align}
	DW|_{(q,r,0)}=&(D_rW\cdot\partial_r\Psi+g^{\zeta\zeta}D_\zeta W\cdot\partial_\zeta\Psi)\big|_{(q,r,0)}\nonumber\\
	=&r^\sigma[(1+\sigma)\omega(\zeta)e_r+\omega'(\zeta)e_\zeta]\big|_{(q,r,0)}\nonumber\\
	=&-r^\sigma[(1+\sigma)(1-\bar{\epsilon})\mu|_q+ke_n]\nonumber.
\end{align}
Then from (\ref{estimation Dbt}),  on $T\cap U_{r_0}(\Gamma)$, 
\begin{align}
	\bar{b}_t\cdot DW=&-r^\sigma[(1+\sigma)(1-\bar{\epsilon})(\bar{b}_t\cdot\mu|_q)+k\bar{b}_t\cdot e_n]\nonumber\\
	\le&-r^\sigma[k-(1+\sigma)(1-\bar{\epsilon})\frac{|\beta|}{\sqrt{1-\beta^2}}].\nonumber
\end{align}
 
\textbf{Step 3}: Now  we compute the components of $D^2W$ in the coordinate chart $\{\mathcal{V}_p,\Psi_p,(y',r,\zeta)\}$.
\begin{align}
	&D^2W(\partial_r\Psi_p,\partial_r\Psi_p)=D_{rr}W-\Gamma_{rr}^rD_rW-\Gamma_{rr}^\zeta D_\zeta W=(1+\sigma)\sigma r^{\sigma-1}(\cos\zeta-k\sin\zeta-\bar{\epsilon}),\nonumber\\
	&D^2W(\partial_r\Psi_p,\partial_\zeta\Psi_p)=D_{r\zeta}W-\Gamma_{r\zeta}^rD_rW-\Gamma_{r\zeta}^\zeta D_\zeta W=\sigma r^\sigma(-\sin\zeta-k\cos\zeta),\nonumber\\
	&D^2W(\partial_\zeta\Psi_p,\partial_\zeta\Psi_p)=D_{\zeta\zeta}W-\Gamma_{\zeta\zeta}^rD_rW-\Gamma_{\zeta\zeta}^\zeta D_\zeta W=r^{1+\sigma}(\sigma(\cos\zeta-k\sin\zeta)-(1+\sigma)\bar{\epsilon}),\nonumber\\
	&D^2W(\partial_r\Psi_p,\partial_{y_a}\Psi_p)=-\Gamma_{ry_a}^rD_rW-\Gamma_{ry_a}^\zeta D_\zeta W=0,\nonumber\\
	&D^2W(\partial_\zeta\Psi_p,\partial_{y_a}\Psi_p)=-\Gamma_{\zeta y_a}^rD_rW-\Gamma_{\zeta y_a}^\zeta D_\zeta W=0,\nonumber\\
	&D^2W(\partial_{y_a}\Psi_p,\partial_{y_b}\Psi_p)=-\Gamma_{y_ay_b}^rD_rW-\Gamma_{y_ay_b}^\zeta D_\zeta W=\frac{1}{2}((1+\sigma)r^\sigma(D_rg_{ab})\omega(\zeta)+r^{\sigma-1}(D_\zeta g_{ab})\omega'(\zeta)).\nonumber
\end{align}
And we have
\begin{align}
	a^{ij}_tD^2W(\partial_{x_i},\partial_{x_j})=&\underbrace{(a^{ij}_t\frac{\partial y_a}{\partial x_i}\frac{\partial y_b}{\partial x_j})D^2W(\partial_{y_a}\Psi_p,\partial_{y_b}\Psi_p)}_{(I)}+\underbrace{(a^{ij}_t\frac{\partial r}{\partial x_i}\frac{\partial r}{\partial x_j})D^2W(\partial_r\Psi_p,\partial_r\Psi_p)}_{(II)}\nonumber\\
	+&\underbrace{2(a^{ij}_t\frac{\partial r}{\partial x_i}\frac{\partial \zeta}{\partial x_j})D^2W(\partial_r\Psi_p,\partial_\zeta\Psi_p)}_{(III)}+\underbrace{(a^{ij}_t\frac{\partial \zeta}{\partial x_i}\frac{\partial \zeta}{\partial x_j})D^2W(\partial_\zeta\Psi_p,\partial_\zeta\Psi_p)}_{(IV)}.\nonumber
\end{align}
We estimate each term in $\Omega\cap U_{r_0}(\Gamma)$.

For the term $(I)$,  from $0<r<r_0$, there is 
\begin{align}
	|D_rg_{ab}|=&\big|2r\cdot g_{\mathbb{R}^n}(\partial_{y_a}e_r,\partial_{y_b}e_r)+g_{\mathbb{R}^n}(\partial_{y_a}e_r,\partial_{y_b}\phi_p^{-1})+g_{\mathbb{R}^n}(\partial_{y_a}\phi_p^{-1},\partial_{y_b}e_r)\big|\nonumber\\
	=&\big|2r\cos^2\zeta\cdot g_{\mathbb{R}^n}(\partial_{y_a}\mu,\partial_{y_b}\mu)-\cos\zeta\cdot (g_{\mathbb{R}^n}(\partial_{y_a}\mu,\partial_{y_b}\phi_p^{-1})+g_{\mathbb{R}^n}(\partial_{y_b}\mu,\partial_{y_a}\phi_p^{-1}))\big| \nonumber\\
	\le&2r_0|\mu|^2_{C^1(\Gamma)}+2|\mu|_{C^1(\Gamma)}\cdot\sup\limits_{p\in\Gamma}|\phi^{-1}_p|_{C^1(V_p)},\nonumber\\
	|D_\zeta g_{ab}|=&\big|r^2\cdot D_\zeta[g_{\mathbb{R}^n}(\partial_{y_a}e_r,\partial_{y_b}e_r)]+r\cdot D_\zeta[g_{\mathbb{R}^n}(\partial_{y_a}e_r,\partial_{y_b}\phi_p^{-1})+g_{\mathbb{R}^n}(\partial_{y_a}\phi_p^{-1},\partial_{y_b}e_r)]+D_\zeta[g_{\mathbb{R}^n}(\partial_{y_a}\phi_p^{-1},\partial_{y_b}\phi_p^{-1})]\big|\nonumber\\
	=&\big|-r^2\sin2\zeta\cdot g_{\mathbb{R}^n}(\partial_{y_a}\mu,\partial_{y_b}\mu)+r\sin\zeta\cdot[g_{\mathbb{R}^n}(\partial_{y_a}\mu,\partial_{y_b}\phi_p^{-1})+g_{\mathbb{R}^n}(\partial_{y_b}\mu,\partial_{y_a}\phi_p^{-1})]\big|\nonumber\\
	\le&(r_0|\mu|^2_{C^1(\Gamma)}+2|\mu|_{C^1(\Gamma)}\cdot\sup\limits_{p\in\Gamma}|\phi^{-1}_p|_{C^1(V_p)})\cdot r.\nonumber
\end{align}
Since $|a^{ij}_t\frac{\partial y_a}{\partial x_i}\frac{\partial y_b}{\partial x_j}|\le|\mathcal{P}_\Gamma|^2_{C^1(U_{r_0}(\Gamma))}\cdot \sup\limits_{p\in\Gamma}|\phi_p|^2_{C^1(V_p)}$, and $\omega(\zeta),\omega'(\zeta)$ are bounded, we know that there exists some constant $C_I>0$, such that 
\begin{align}
	(I)\le C_I r^\sigma.\nonumber
\end{align}
For other terms, from $Dr=e_r, D\zeta=r^{-1}e_\zeta$ and (\ref{uniform elliptic}), we know in $\Omega\cap U_{r_0}(\Gamma)$,
\begin{align}
	&(II)\le (1+\sigma)\sigma r^{\sigma-1}(\cos\zeta-k\sin\zeta-\bar{\epsilon})\le 2\sigma r^{\sigma-1},\nonumber\\
	&(III)\le2|Dr||D\zeta||\sigma r^\sigma(-\sin\zeta-k\cos\zeta)|\le 2\sigma(1+k)r^{\sigma-1},\nonumber\\
	&(IV)\le (a^{ij}_t\frac{\partial \zeta}{\partial x_i}\frac{\partial \zeta}{\partial x_j})r^{1+\sigma}(\sigma(\cos\zeta-k\sin\zeta)-\bar{\epsilon})\le\sigma(1+k)r^{\sigma-1}-\frac{\bar{\epsilon}}{(1+M_1^2)^\frac{3}{2}}r^{\sigma-1}.\nonumber
\end{align}
Choose a fixed constant $r_2\in(0,\min\{r_0,\frac{\bar{\epsilon}}{4C_I(1+M_1^2)^\frac{3}{2}}\})$. Combining these estimations and the choice of $\sigma$,  we get in $\Omega\cap U_{r_2}(\Gamma)$, there is
\begin{align}
	a^{ij}_tD_{ij}W\le(-\frac{\bar{\epsilon}}{(1+M_1^2)^\frac{3}{2}}+(5+3k)\sigma+C_Ir)r^{\sigma-1}\le-\frac{\bar{\epsilon}}{2(1+M_1^2)^\frac{3}{2}}r^{\sigma-1}.\nonumber
\end{align}
Then we finish the proof.
\end{proof}
	
	\begin{remark}
		In its original form, a Miller barrier is constructed as $W=r^\lambda\omega(\zeta)$; the choice of $\lambda$ and $\omega$ involves the theory of singular ordinary differential equations.
	\end{remark}
 
Analogous to the conclusion of \cite[Theorem 6.6]{Tang13}, we give a quantitative bound for the first-order Taylor remainder of $u_t$ on $\Gamma$. 
\begin{prop}\label{bdry C^1 estimation}
There exists a positive constant $\hat{C}_5$ depending on $\beta,\theta_0,n,H,\delta_0,\Omega$, such that for any $t\in\mathcal{I}$, if	$u_t\in C^2(\bar{\Omega}\backslash\Gamma)\cap C^1(\bar{\Omega})$ solves (\ref{CMC t equ}), then there is
		\begin{align}
			|u_t(x)-u_t(p)-Du_t(p)\cdot(x-p)|\le\hat{C}_5|x-p|^{1+\sigma},\ \forall p\in\Gamma, x\in \Omega\cap B_{p}(r_2).\nonumber
		\end{align}

\end{prop}
	\begin{proof}
		\textbf{Step 1}:   Recall the function $\phi_t$ defined in (\ref{bdry correction}).
		We have
		\begin{align}
			t\beta=\frac{D u_t}{\sqrt{1+|Du_t|^2}}\cdot \eta=\frac{|D u_t|\nu\cdot\eta}{\sqrt{1+|Du_t|^2}}= \frac{-\cos\theta(p)\cdot|D u_t|}{\sqrt{1+|Du_t|^2}},\ p\in\Gamma.\nonumber
		\end{align}
	Thus $Du_t=\frac{-t\beta}{\sqrt{\cos^2\theta(p)-t^2\beta^2}}\nu$ for $p\in\Gamma$. So there is $$\phi_t=0\ \text{on}\ \bar{\Sigma}\cap U_{r_0}(\Gamma),\ D\phi_t=Du_t\ \text{on}\ \Gamma.$$ Denote $P_t(p)=\frac{t\beta }{\sqrt{\cos^2\theta(p)-t^2\beta^2}},p\in\Gamma$. From $\cos^2\theta(x)-t^2\beta^2\ge \cos^2\theta_0-\beta^2>0$, we know $P_t\in C^2(\Gamma)$, and $\sup\limits_{t\in[0,1]}|P_t|_{C^2(\Gamma)}$ is finite. 
So there exists a constant $\hat{C}$ depending on $|\mathcal{P}_\Gamma|_{C^2(U_{r_0}(\Gamma))}, \sup\limits_{t\in[0,1]}|P_t|_{C^2(\Gamma)},|d|_{C^2(\mathcal{N}_{\tilde{\rho}})}$, such that $|\phi_t|_{C^2(U_{r_0}(\Gamma))}\le\hat{C}$ for any $t\in[0,1]$. 

Then there is
\begin{align}
	|u_t-\phi_t|\le&M_1+\hat{C}\ \text{in $\Omega\cap U_{r_0}(\Gamma)$}.\nonumber\\
	|a^{ij}_tD_{ij}(u_t-\phi_t)|=&|tnH-a^{ij}_tD_{ij}\phi_t|\le nH+n^2\hat{C}\ \text{in $\Omega\cap U_{r_0}(\Gamma)$}.\nonumber\\
	|\bar{b}_t\cdot D(u_t-\phi_t)|=&|b_t(Du_t(x))-b_t(D\phi_t(x))|\nonumber\\
	=&|b_t(Du_t(\mathcal{P}_\Gamma(x)))-b_t(D\phi_t(x))|\nonumber\\
	=&|b_t(D\phi_t(\mathcal{P}_\Gamma(x)))-b_t(D\phi_t(x))|\nonumber\\
	\le& \frac{\hat{C}}{\sqrt{1-\beta^2}}d_\Gamma(x)\ \text{on $ T\cap U_{r_0}(\Gamma)$}.\nonumber
\end{align}
	
	\textbf{Step 2}: Choose a constant $K\in[\max\{\frac{M_1+\hat{C}}{\hat{C}_1r_2^{1+\sigma}},\frac{(nH+n^2\hat{C})r_2^{1-\sigma}}{\hat{C}_3},\frac{\hat{C}r_2^{1-\sigma}}{\hat{C}_4\sqrt{1-\beta^2}}\},+\infty)$. From Lemma \ref{Miller Barrier}, we know that, 
	\begin{align}
		&|u_t-\phi_t|\le K\hat{C}_1r_2^{1+\sigma}\le  KW\ \text{on $\Omega\cap \partial(U_{r_2}(\Gamma))$},\nonumber\\
		&|a^{ij}_tD_{ij}(u_t-\phi_t)|\le \frac{K\hat{C}_3}{d_\Gamma(x)^{1-\sigma}}\le -a^{ij}_tD_{ij}KW \ \text{in $\Omega\cap U_{r_2}(\Gamma)$},\nonumber\\
		&|\bar{b}_t\cdot D(u_t-\phi_t)|\le K\hat{C}_4r_2^{\sigma-1}d_\Gamma(x)\le -\bar{b}_t\cdot KDW\ \text{on $T\cap U_{r_2}(\Gamma)$}.\nonumber
	\end{align}
	Besides, $u_t-\phi_t=0$ on $\bar{\Sigma}\cap U_{r_2}(\Gamma).$ From \cite[Lemma 4.1]{Tang13} we get 
	\begin{align}
		|u_t-\phi_t|\le KW\le K\hat{C}_2d_\Gamma(x)^{1+\sigma}\ \text{in $\Omega\cap U_{r_2}(\Gamma)$}.\nonumber
	\end{align}

So for any $p\in\Gamma$, any $x\in \Omega\cap B_{p}(r_2)$, there is
\begin{align}
	|u_t(x)-u_t(p)-Du_t(p)\cdot(x-p)|\le&|u_t(x)-\phi_t(x)|+|\phi_t(x)-\phi_t(p)-D\phi_t(p)\cdot(x-p)|\nonumber\\
	\le&K\hat{C}_2d_\Gamma(x)^{1+\sigma}+\hat{C}|x-p|^2\nonumber\\
	\le&(K\hat{C}_2+\hat{C}r_0^{1-\sigma})|x-p|^{1+\sigma}.\nonumber
\end{align}
This yields the conclusion.
\end{proof}
	\begin{remark}
	In our argument, $\phi_t$ matches the first-order boundary data of $u_t$ at the edge,  and $W$ controls the difference between $u_t$ and $\phi_t$ near the edge.	This philosophy comes from \cite[Lemma 11.5, Lemma 11.6]{Lieberman}.
	\end{remark}

	\subsection{Global H\"older Gradient Estimates}\label{Global Holder Gradient Estimates}
	
	The growth estimate in Proposition \ref{bdry C^1 estimation} can now be converted into a pointwise estimate for the difference of gradient analogous to \cite[Theorem 6.7]{Tang13}.
	
	\begin{prop}\label{proj Holder}
	For any $t\in\mathcal{I}$, if	$u_t\in C^2(\bar{\Omega}\backslash\Gamma)\cap C^1(\bar{\Omega})$ solves (\ref{CMC t equ}), then
		\begin{align}
			|Du_t(x)-Du_t(\mathcal{P}_\Gamma(x))|\le (\frac{224}{\kappa}\hat{C}_5+\frac{4c_l}{7^{\alpha_l}})n\cdot d_\Gamma(x)^{\alpha'},\ \forall x\in (\bar{\Omega}\backslash\Gamma)\cap U_{r_3}(\Gamma) \nonumber
		\end{align}
		Here $\alpha'=\frac{\alpha_l\sigma}{1+\alpha_l},$ $r_3=\frac{1}{3}\min\{r_1,r_2\}$.
	\end{prop}
	\begin{proof} \textbf{Step 1}: For any $x\in (\bar{\Omega}\backslash\Gamma)\cap U_{r_3}(\Gamma)$, denote
		\begin{align}
			v_t(y)=u_t(y)-u_t(\mathcal{P}_\Gamma(x))-Du_t(\mathcal{P}_\Gamma(x))\cdot(y-\mathcal{P}_\Gamma(x)),\ y\in \Omega\cap B_{x}(\kappa  d_\Gamma(x)) .\nonumber
		\end{align}  
		There is
		\begin{align}
			|y-\mathcal{P}_\Gamma(x)|\le |y-x|+|x-\mathcal{P}_\Gamma(x)|\le 2d_\Gamma(x)<r_2.\nonumber
		\end{align}
		So	from Proposition \ref{bdry C^1 estimation}, we have
		\begin{align}\label{vt C0}
			|v_t(y)|\le \hat{C}_5|y-\mathcal{P}_\Gamma(x)|^{1+\sigma}\le  4\hat{C}_5d_\Gamma(x)^{1+\sigma},y\in \Omega\cap B_{x}(\kappa  d_\Gamma(x)).
		\end{align} 
		Besides, Proposition \ref{local ball Holder} gives that 
		\begin{align}\label{Dvt Holder}
			[Dv_t]_{\alpha_l;\Omega\cap B_{x}(\kappa  d_\Gamma(x))}=[Du_t]_{\alpha_l;\Omega\cap B_{x}(\kappa  d_\Gamma(x))}\le c_l d_\Gamma(x)^{-\alpha_l}.
		\end{align}
		
	\textbf{Step 2}:	Denote $h=\frac{\kappa}{7}d_\Gamma(x)^{1+\frac{\sigma}{1+\alpha_l}}$. If $\mathrm{dist}(x,\partial\Omega)>h$, because $h<\kappa d_\Gamma(x)$, we know $B_x(h)\subset\Omega\cap B_{x}(\kappa  d_\Gamma(x)) $. 
		
		If $\mathrm{dist}(x,\partial\Omega)\le h$, then choose $q\in\partial\Omega$ with $|x-q|=\mathrm{dist}(x,\partial\Omega)$. From $|q-x|\le h<\kappa d_\Gamma(x)$, we know $q\not\in\Gamma$. 
		
		Denote \begin{align}
			x_h=	\left\{\begin{array}{rl}
				&q-2h\nu(q),\ q\in\Sigma;\nonumber\\
				&q+2he_n,\ q\in T.\nonumber\\
			\end{array}\right.
		\end{align}

		We claim that $B_{x_h}(\frac{h}{2})\subset \Omega\cap B_{x}(\kappa  d_\Gamma(x))$. Take the case $q\in\Sigma$ as an example. Then $\mathrm{dist}(x,\Sigma)\le|x-q|<\kappa d_\Gamma(x)$. So $B_x(\kappa d_\Gamma(x))\cap\bar{\Sigma}\not=\emptyset$. From Lemma \ref{one type bdry} (2), there is $B_x(\kappa d_\Gamma(x))\cap\bar{T}=\emptyset$.
		
		 We have
		\begin{align}
			|x_h-x|\le |x_h-q|+|q-x|\le3h<\kappa d_\Gamma(x).\nonumber
		\end{align}  
		And
		\begin{align}
			d_\Gamma(x_h)\le d_\Gamma(x)+|x-x_h|<2d_\Gamma(x)<\frac{2r_0}{3}.\nonumber
		\end{align}
		 From $U_{2r_0}(\Gamma)\subset\subset\mathcal{N}_{\tilde{\rho}}$, we know $x_h\in \mathcal{N}_{\tilde{\rho}} $. Thus $\mathrm{dist}(x_h,\Sigma)=2h.$ And
		for any $s\in(0,2h]$, 
		\begin{align}
			\mathrm{dist}(q-s\nu(q),T)\ge&\mathrm{dist}(x,T)-|x-(q-s\nu(q))|
			\ge\kappa d_\Gamma(x)-(|x-x_h|+|x_h-(q-s\nu(q))|)\nonumber\\
			\ge&\kappa d_\Gamma(x)-(3h+2h-s)>0.\nonumber
		\end{align}
So $q-s\nu(q)\not\in\partial\Omega,s\in(0,2h]$.		Because there exists some $s_0$ with $q-s_0\nu(q)\in\Omega$, we have  $q-s\nu(q)\in\Omega,s\in(0,2h]$. Especially $x_h\in\Omega$.
		
		 For any $y\in B_{x_h}(\frac{h}{2})$, we know  
		\begin{align}
			&|y-x|\le |y-x_h|+|x_h-q|+|q-x|\le \frac{7h}{2}<\kappa d_\Gamma(x);\nonumber\\
			&\mathrm{dist}(y,T)\ge \mathrm{dist}(x,T)-|x-y|
			\ge\kappa d_\Gamma(x)-(|x-x_h|+|x_h-y|)
			\ge\kappa d_\Gamma(x)-\frac{7h}{2}>0;\nonumber\\
			&\mathrm{dist}(y,\Sigma)\ge \mathrm{dist}(x_h,\Sigma)-|x_h-y|\ge 2h-\frac{h}{2}>0.\nonumber
		\end{align}
	By $x_h\in\Omega$, we know $B_{x_h}(\frac{h}{2})\subset \Omega\cap B_{x}(\kappa  d_\Gamma(x))$. The case $q\in T$ is similar and simpler because $\mathrm{dist}(x_h,T)=2h$ comes from the definition of $x_h$.
	
\textbf{Step 3}: 	While $\mathrm{dist}(x,\partial\Omega)>h$,  for any $i=1,...,n$, 
\begin{align}
	v_t(x+\frac{h}{4}e_i)-v_t(x)=\frac{h}{4}D_iv_t(x)+\int_{0}^{\frac{h}{4}}D_iv_t(x+se_i)-D_iv_t(x)ds.\nonumber
\end{align}
	Since $B_x(h)\subset\Omega\cap B_{x}(\kappa  d_\Gamma(x)) $, from (\ref{vt C0}) and (\ref{Dvt Holder}), we have 
	\begin{align}
		|D_iv_t(x)|\le&\frac{4}{h}(|v_t(x+\frac{h}{4}e_i)|+|v_t(x)|+\int_{0}^{\frac{h}{4}}\frac{|D_iv_t(x+se_i)-D_iv_t(x)|}{|se_i|^{\alpha_l}}\cdot|se_i|^{\alpha_l}ds)\nonumber\\
		\le&\frac{4}{h}(2|v_t|_{0;\Omega\cap B_{\kappa  d_\Gamma(x)}(x)}+\frac{h}{4}\cdot h^{\alpha_l}\cdot[Dv_t]_{\alpha_l;\Omega\cap B_{\kappa  d_\Gamma(x)}(x)})\nonumber\\
		\le&(\frac{224}{\kappa}\hat{C}_5+\frac{c_l}{7^{\alpha_l}})d_\Gamma(x)^{\frac{\alpha_l\sigma}{1+\alpha_l}}.\nonumber
	\end{align}
While $\mathrm{dist}(x,\partial\Omega)\le h$, from $B_{x_h}(\frac{h}{2})\subset \Omega\cap B_{x}(\kappa  d_\Gamma(x))$, 	the same argument as above yields $|D_iv_t(x_h)|\le (\frac{224}{\kappa}\hat{C}_5+\frac{c_l}{7^{\alpha_l}})d_\Gamma(x)^{\frac{\alpha_l\sigma}{1+\alpha_l}}$ for any $i=1,...,n$.  Then 
\begin{align}
	|D_iv_t(x)|\le&\frac{|D_iv_t(x)-D_iv_t(x_h)|}{|x-x_h|^{\alpha_l}}\cdot|x-x_h|^{\alpha_l}+|D_iv_t(x_h)|\nonumber\\
	\le&c_l d_\Gamma(x)^{-\alpha_l}\cdot(3h)^{\alpha_l}+(\frac{224}{\kappa}\hat{C}_5+\frac{c_l}{7^{\alpha_l}})d_\Gamma(x)^{\frac{\alpha_l\sigma}{1+\alpha_l}}\nonumber\\
	\le&(\frac{224}{\kappa}\hat{C}_5+\frac{4c_l}{7^{\alpha_l}})d_\Gamma(x)^{\frac{\alpha_l\sigma}{1+\alpha_l}}.\nonumber
\end{align} 	
Now we know that for any $x\in (\bar{\Omega}\backslash\Gamma)\cap U_{r_3}(\Gamma)$,
\begin{align}
	|Du_t(x)-Du_t(\mathcal{P}_\Gamma(x))|\le (\frac{224}{\kappa}\hat{C}_5++\frac{4c_l}{7^{\alpha_l}})n\cdot d_\Gamma(x)^{\frac{\alpha_l\sigma}{1+\alpha_l}}.\nonumber
\end{align}

	\end{proof}
	
We have now obtained both the local gradient Hölder estimates away from the edge and the quantitative control of the gradient relative to its boundary value. Combining these estimates, we can establish a uniform global gradient Hölder estimate on $\bar{\Omega}$.
\begin{prop}\label{Holder estimates}
 There exists some constant $M$ depending on $n,H,\beta,\delta_0,\theta_0,\Omega$, such that for any $t\in\mathcal{I}$, if	$u_t\in C^2(\bar{\Omega}\backslash\Gamma)\cap C^1(\bar{\Omega})$ solves (\ref{CMC t equ}), then it holds
\begin{align}
	[Du_t]_{\alpha_0;\Omega}\le M.\nonumber
\end{align} 
Here $\alpha_0=\frac{\alpha_l\alpha'}{\alpha_l+\alpha'}$.
\end{prop}	
	\begin{proof} For any $x,y\in \bar{\Omega}$, WLOG assume $d_\Gamma(x)\le d_\Gamma(y)$. 
		
		\textbf{Step 1}: First we consider the case $x,y\in\Gamma$. We already know that on $\Gamma$ there is $$Du_t(p)=-P_t(p)\nu(p), \ P_t(p)=\frac{t\beta }{\sqrt{\cos^2\theta(p)-t^2\beta^2}}.$$
		Denote 
		\begin{align}
			&\hat{P}_t:U_{r_3}(\Gamma)\rightarrow\mathbb{R},\ z\mapsto P_t\circ\mathcal{P}_\Gamma(z).\nonumber\\
			&\hat\nu:U_{r_3}(\Gamma)\rightarrow\mathbb{S}^{n-1},\ z\mapsto \nu\circ\mathcal{P}_\Gamma(z).\nonumber
		\end{align}
There is
		\begin{align}
			&\mathop{\sup}\limits_{t\in[0,1]}|D\hat{P}_t|_{0;U_{r_3}(\Gamma)}\le \mathop{\sup}\limits_{t\in[0,1]}|P_t|_{C^1(\Gamma)}\cdot|\mathcal{P}_\Gamma|_{C^1(U_{r_3}(\Gamma))},\ \ |D\hat{\nu}|_{0;U_{r_3}(\Gamma)}\le|D\nu|_{C^0(\Gamma)}\cdot|\mathcal{P}_\Gamma|_{C^1(U_{r_3}(\Gamma))}.\nonumber
		\end{align} 
While $|x-y|<\frac{r_3}{2}$, we have for any $s\in[0,1]$, $$\mathrm{dist}(sx+(1-s)y,\Gamma)\le |sx+(1-s)y-x|\le\frac{r_3}{2}. $$		
So  $sx+(1-s)y\in U_{r_3}(\Gamma)$ for any $s\in[0,1]$.	 Then for any $\alpha\in(0,1)$,
		\begin{align}
			\frac{|Du_t(x)-Du_t(y)|}{|x-y|^\alpha}\le&\frac{|\hat P_t(x)-\hat P_t(y)|}{|x-y|^\alpha}+\frac{|P_t(y)||\hat\nu(x)-\hat\nu(y)|}{|x-y|^\alpha}\nonumber\\
			\le&(\mathop{\sup}\limits_{t\in[0,1]}|D\hat{P}_t|_{0;U_{r_3}(\Gamma)}+\mathop{\sup}\limits_{t\in[0,1]}|P_t|_{C^0(\Gamma)}\cdot|D\hat{\nu}|_{0;U_{r_3}(\Gamma)})\cdot r_3^{1-\alpha}.\nonumber
		\end{align} 
		While $|x-y|\ge\frac{r_3}{2}$, there is $\frac{|Du_t(x)-Du_t(y)|}{|x-y|^\alpha}\le2M_1\cdot(\frac{2}{r_3})^\alpha$.

		\textbf{Step 2}: Then consider the case $x\in \Gamma, y\in(\bar{\Omega}\backslash\Gamma)\cap U_{r_3}(\Gamma)$. In this case, by $|\mathcal{P}_\Gamma(y)-y|\le |x-y|$, $|x-\mathcal{P}_\Gamma(y)|\le |x-y|+|\mathcal{P}_\Gamma(y)-y|\le 2|x-y|$,  the conclusion of Step I, and Proposition \ref{proj Holder}, we get
		\begin{align}
			\frac{|Du_t(x)-Du_t(y)|}{|x-y|^{\alpha'}}\le&\frac{|Du_t(x)-Du_t(\mathcal{P}_\Gamma(y))|}{|x-\mathcal{P}_\Gamma(y)|^{\alpha'}}\cdot\frac{|x-\mathcal{P}_\Gamma(y)|^{\alpha'}}{|x-y|^{\alpha'}}+\frac{|Du_t(\mathcal{P}_\Gamma(y))-Du_t(y)|}{|\mathcal{P}_\Gamma(y)-y|^{\alpha'}}\cdot\frac{|\mathcal{P}_\Gamma(y)-y|^{\alpha'}}{|x-y|^{\alpha'}}\nonumber\\
			\le&C(\mathop{\sup}\limits_{t\in[0,1]}|P_t|_{C^1(\Gamma)},|\mathcal{P}_\Gamma|_{C^1(U_{r_3}(\Gamma))},|D\nu|_{0;U_{r_3}(\Gamma)},r_3,\beta,\theta_0,n,H,\delta_0,\Omega).\nonumber
		\end{align}

\textbf{Step 3}: Analyzing the case $x,y\in (\bar{\Omega}\backslash\Gamma)\cap U_{r_3}(\Gamma)$. If $|x-y|\ge\frac{\kappa}{2} d_\Gamma(x)$,  then
\begin{align}
	&d_\Gamma(y)\le d_\Gamma(x)+|x-y|\le (\frac{2}{\kappa}+1)|x-y|,\nonumber\\ &|\mathcal{P}_\Gamma(x)-\mathcal{P}_\Gamma(y)|\le d_\Gamma(x)+|x-y|+d_\Gamma(y)\le (\frac{4}{\kappa}+2)|x-y|.\nonumber
\end{align}
Therefore, from the conclusion of Step I and Proposition \ref{proj Holder},
\begin{align}
	|Du_t(x)-Du_t(y)|\le&|Du_t(x)-Du_t(\mathcal{P}_\Gamma(x))|+|Du_t(\mathcal{P}_\Gamma(x))-Du_t(\mathcal{P}_\Gamma(y))|+|Du_t(\mathcal{P}_\Gamma(y))-Du_t(y)|\nonumber\\
	\le&C(\mathop{\sup}\limits_{t\in[0,1]}|P_t|_{C^1(\Gamma)},|\mathcal{P}_\Gamma|_{C^1(U_{r_3}(\Gamma))},|D\nu|_{0;U_{r_3}(\Gamma)},r_3,\beta,\theta_0,n,H,\delta_0,\Omega)\cdot|x-y|^{\alpha'}.\nonumber
\end{align}		

If $|x-y|<\frac{\kappa}{2} d_\Gamma(x)$, since $x\in \Omega\cap B_{y}(\kappa  d_\Gamma(y))$, from Proposition \ref{local ball Holder} (2), we know 
\begin{align}\label{local esti}
	|Du_t(x)-Du_t(y)|\le c_l|x-y|^{\alpha_l} d_\Gamma(y)^{-\alpha_l}.
\end{align}
On the other hand, in this case, we have $$|\mathcal{P}_\Gamma(x)-\mathcal{P}_\Gamma(y)|\le d_\Gamma(x)+|x-y|+d_\Gamma(y)\le(\frac{\kappa}{2}+2)d_\Gamma(y).$$ Again by the conclusion of Step I and Proposition \ref{proj Holder}, 
\begin{align}
	|Du_t(x)-Du_t(y)|\le&|Du_t(x)-Du_t(\mathcal{P}_\Gamma(x))|+|Du_t(\mathcal{P}_\Gamma(x))-Du_t(\mathcal{P}_\Gamma(y))|+|Du_t(\mathcal{P}_\Gamma(y))-Du_t(y)|\nonumber\\
	\le& C(\mathop{\sup}\limits_{t\in[0,1]}|P_t|_{C^1(\Gamma)},|\mathcal{P}_\Gamma|_{C^1(U_{r_3}(\Gamma))},|D\nu|_{0;U_{r_3}(\Gamma)},r_3,\beta,\theta_0,n,H,\delta_0,\Omega)\cdot d_\Gamma(y)^{\alpha'}.\label{bdry esti}
\end{align}

Solving $-\lambda\alpha_l+(1-\lambda)\alpha'=0$, we get $\lambda=\frac{\alpha'}{\alpha_l+\alpha'}$. From (\ref{local esti}), (\ref{bdry esti}) and the algebraic fact $\min\{A,B\}\le A^\lambda B^{1-\lambda}$, there is 
\begin{align}
	|Du_t(x)-Du_t(y)|\le C(\mathop{\sup}\limits_{t\in[0,1]}|P_t|_{C^1(\Gamma)},|\mathcal{P}_\Gamma|_{C^1(U_{r_3}(\Gamma))},|D\nu|_{0;U_{r_3}(\Gamma)},r_3,\beta,\theta_0,n,H,\delta_0,\Omega)\cdot |x-y|^{\frac{\alpha_l\alpha'}{\alpha_l+\alpha'}}.\nonumber
\end{align}

\textbf{Step 4}: If one of the two points $x,y$ is in $\bar{\Omega}\backslash U_{r_3}(\Gamma)$, WLOG assume $x\in\bar{\Omega}\backslash U_{r_3}(\Gamma)$.

While $d_\Gamma(x)\ge r_1$, from  Proposition \ref{local ball Holder} (1), when $|x-y|\le \frac{R}{4}$,   there is 
\begin{align}
	\frac{|Du_t(x)-Du_t(y)|}{|x-y|^{\alpha_l}}\le [Du_t]_{\alpha_l;\Omega\cap B_{x}(\frac{R}{4})}\le C_l.\nonumber
\end{align}
And when $|x-y|>\frac{R}{4}$, we have $\frac{|Du_t(x)-Du_t(y)|}{|x-y|^{\alpha_l}}\le8M_1\cdot R^{-\alpha_l}$.

While $r_3\le d_\Gamma(x)< r_1$, from  Proposition \ref{local ball Holder} (2), when $|x-y|\le\kappa d_\Gamma(x)$, there is 
\begin{align}
	\frac{|Du_t(x)-Du_t(y)|}{|x-y|^{\alpha_l}}\le[Du_t]_{\alpha_l;\Omega\cap B_{x}(\kappa  d_\Gamma(x))}\le c_l d_\Gamma(x)^{-\alpha_l}\le c_lr_3^{-\alpha_l}.\nonumber
\end{align}
And when $|x-y|>\kappa d_\Gamma(x)$, we have $\frac{|Du_t(x)-Du_t(y)|}{|x-y|^{\alpha_l}}\le2M_1(\kappa r_3)^{-\alpha_l}.$

In conclusion, setting $\alpha_0=\frac{\alpha_l\alpha'}{\alpha_l+\alpha'}$, there exists some constant $M$ depending on $n,H,\beta,\delta_0,\theta_0,\Omega$, such that 
\begin{align}
	[Du_t]_{\alpha_0;\Omega}\le M.\nonumber
\end{align}
		
	\end{proof}

	\subsection{Weighted Hessian Estimates}\label{Weighted Hessian Estimates}
	We now turn to seek a weighted Hessian estimate for $u_t$ near the edge, which is inspired by \cite[Theorem 3.1]{JXZ23}. 
	
	\begin{prop}\label{C2 estimation}
		There exists a constant $M_2$ depending only on $n,H,\beta,\delta_0,\theta_0,\Omega$, such that for any $t\in\mathcal{I}$, if	$u_t\in C^2(\bar{\Omega}\backslash\Gamma)\cap C^1(\bar{\Omega})$ solves (\ref{CMC t equ}), then there is
		\begin{align}
			\sup\limits_{x\in(\bar{\Omega}\backslash\Gamma)\cap U_{r_3}(\Gamma)}d_\Gamma(x)^{1-\alpha_0}|D^2u_t(x)|\le M_2.\nonumber
		\end{align}
	\end{prop}
	\begin{proof}
From Proposition \ref{C1 esti} and  Proposition  \ref{Holder estimates}, 	there exists some constant $C=C(n,H,\beta,\delta_0,\theta_0,\Omega)$, such that for any $t\in\mathcal{I}$, $|a^{ij}_t|_{C^{0,\alpha_0}(\bar{\Omega})}\le C$.
		
For any $x\in (\bar{\Omega}\backslash\Gamma)\cap U_{r_3}(\Gamma)$, from Lemma \ref{one type bdry}, 
either $B_{x}(8\kappa  d_\Gamma(x))\cap \bar{\Sigma}=\emptyset$ or $B_{x}(8\kappa d_\Gamma(x))\cap \bar{T}=\emptyset$  holds.

\textbf{Case I}: If $B_{x}(8\kappa  d_\Gamma(x))\subset\subset\Omega$, denote
\begin{align}
	w_t(y)=u_t(y)-u_t(x)-Du_t(x)\cdot(y-x),\ y\in \bar{\Omega}.\nonumber
\end{align}
Then for any $y\in B_{x}(\kappa  d_\Gamma(x))$,
\begin{align}
	|w_t(y)|=&|u_t(y)-u_t(x)-Du_t(x)\cdot(y-x)|\nonumber\\
	=&\big|\int_{0}^{1}(Du_t(x+\tau(y-x))-Du_t(x))\cdot(y-x)d\tau\big|\nonumber\\
	\le&\int_{0}^{1}\frac{|Du_t(x+\tau(y-x))-Du_t(x)|}{|\tau(y-x)|^{\alpha_0}}\cdot|y-x|^{1+\alpha_0}d\tau\nonumber\\
	\le&M|y-x|^{1+\alpha_0}.\nonumber
\end{align}
Thus $|w_t|_{0;B_{x}(\kappa  d_\Gamma(x))}\le M(\kappa  d_\Gamma(x))^{1+\alpha_0}$.

 Since $a^{ij}_tD_{ij}w_t=a^{ij}_tD_{ij}u_t=tnH$ in $B_{x}(\kappa  d_\Gamma(x))$, then from \cite[Lemma 6.16]{GT}, $w_t\in C^{2,\alpha_0}(B_{x}(\kappa  d_\Gamma(x)))$. From \cite[Theorem 6.2]{GT} and $\kappa  d_\Gamma(x)<1$, 
\begin{align}
	(\kappa  d_\Gamma(x))^{2}|D^2u_t(x)|
	\le C(|w_t|_{0;B_{x}(\kappa  d_\Gamma(x))}+nH(\kappa  d_\Gamma(x))^2)\le C(\kappa  d_\Gamma(x))^{1+\alpha_0}.\nonumber
\end{align}
This gives $d_\Gamma(x)^{1-\alpha_0}|D^2u_t(x)|
\le C$.

\textbf{Case II}: If $\emptyset\not=B_{x}(8\kappa  d_\Gamma(x))\cap \partial\Omega\subset T$, assume $B_{x}(\kappa  d_\Gamma(x))\cap\bar{T}\not=\emptyset$. Otherwise, we return to the interior argument similar to Case I.

 Now let $p_x\in B_{x}(\kappa  d_\Gamma(x))\cap\bar{T}$ with $|p_x-x|=\mathrm{dist}(x,\bar{T})$. There is $$B_{p_x}(4\kappa d_\Gamma(x))\subset B_{x}(5\kappa d_\Gamma(x))\subset B_{x}(8\kappa  d_\Gamma(x)). $$
So $B_{p_x}(4\kappa d_\Gamma(x))\cap \partial\Omega\subset T$. Thus $B_{p_x}(4\kappa d_\Gamma(x))\cap\bar{\Omega}=B_{p_x}(4\kappa d_\Gamma(x))\cap\overline{\mathbb{R}_+^n}$.

For any $k=1,...,n-1$, denote 
\begin{align}
	w_{k,t}(y)=D_ku_t(y)-D_ku_t(p_x),\ y\in \bar{\Omega}.\nonumber
\end{align}
Then for any $y\in B_{p_x}(4\kappa d_\Gamma(x))\cap\overline{\mathbb{R}_+^n}$, we have $|w_{k,t}(y)|\le M|y-p_x|^{\alpha_0}\le M(4\kappa d_\Gamma(x))^{\alpha_0}$, and  $w_{k,t}$ is a classical solution of the equation
\begin{align}
	\left\{\begin{array}{rl}
		&D_i(a^{ij}_tD_jw)=0\ \ \text{in}\ B_{p_x}(4\kappa d_\Gamma(x))\cap\mathbb{R}_+^n.\nonumber\\
		&a^{nj}_tD_jw=0\ \ \text{on}\ \ B_{p_x}(4\kappa d_\Gamma(x))\cap\partial\mathbb{R}_+^n.\nonumber
	\end{array}\right.
\end{align}
Denote   $d^*(x)=\mathrm{dist}(x,\partial B_{p_x}(4\kappa d_\Gamma(x))\cap\mathbb{R}_+^n )$. From \cite[Proposition 5.53]{Lieberman}, we know 
\begin{align}
	d^*(x)|Dw_{k,t}(x)|\le C|w_{k,t}|_{0;B_{p_x}(4\kappa d_\Gamma(x))\cap\overline{\mathbb{R}_+^n}}\le C(4\kappa d_\Gamma(x))^{\alpha_0}.\nonumber
\end{align}
Because $d^*(x)\ge 4\kappa d_\Gamma(x)-|x-p_x|\ge 3\kappa d_\Gamma(x)$, there is 
\begin{align}
	d_\Gamma(x)^{1-\alpha_0}|D^2_{ik}u_t(x)|\le C,\ i=1,...,n,\ k=1,...,n-1.\nonumber
\end{align}
Since 
\begin{align}
	D^2_{nn}u_t(x)=\frac{1+|Du_t|^2}{1+|D'u_t|^2}\cdot[-\mathop{\sum}^{n-1}\limits_{i=1}D^2_{ii}u_t(x)+\frac{\mathop{\sum}\limits_{(i,j)\not=(n,n)}D_iu_t\cdot D_ju_t\cdot D_{ij}u_t}{1+|Du_t|^2}+tnH\sqrt{1+|Du_t|^2}],\nonumber
\end{align}
we get 
\begin{align}
	d_\Gamma(x)^{1-\alpha_0}|D^2_{nn}u_t(x)|\le (1+M_1^2)\cdot(nC+n^2M_1^2C+nH\sqrt{1+M_1^2}).\nonumber
\end{align}
Thus $d_\Gamma(x)^{1-\alpha_0}|D^2u_t(x)|
\le C$ in this case.

\textbf{Case III}: If $\emptyset\not= B_{x}(8\kappa  d_\Gamma(x))\cap \partial\Omega\subset \Sigma$,   assume $B_{x}(\kappa  d_\Gamma(x))\cap\bar{\Sigma}\not=\emptyset$. Otherwise, we return to the interior argument similar to Case I. Since $x\in \mathcal{N}_{\tilde{\rho}}$, from the Tubular Neighborhood Theorem, there exists a unique $p_x\in B_{x}(\kappa  d_\Gamma(x))\cap \bar{\Sigma}$ such that $|p_x-x|=\mathrm{dist}(x,\bar{\Sigma})$.

 Denote
 \begin{align}
 	w_t(y)=u_t(y)+D_\nu u_t(p_x)\cdot d(y),\ y\in \bar{\Omega}\cap \mathcal{N}_{\tilde{\rho}}.\nonumber
 \end{align} 
Then 
\begin{align}
	w_t=0\ \text{on $\bar{\Sigma}\cap B_{x}(\kappa d_\Gamma(x))$},\ \ \  Dw_t(p_x)=0.\nonumber
\end{align}

For any $y\in\bar{\Omega}\cap B_{x}(\kappa  d_\Gamma(x))$, choose $p_y\in \bar{\Sigma}$ with $|p_y-y|=\mathrm{dist}(y,\bar{\Sigma})$. There is $\mathrm{dist}(y,\bar{\Sigma})\le|p_x-y|\le 2\kappa  d_\Gamma(x)$. 

For any $\tau\in[0,1]$, we have 
\begin{align}
	|\tau y+(1-\tau)p_y-p_x|\le&|\tau y+(1-\tau)p_y-y|+|y-p_x|
	\le \mathrm{dist}(y,\bar\Sigma)+|y-p_x|
	\le2|y-p_x|\le 4\kappa  d_\Gamma(x).\nonumber\\
	\mathrm{dist}(\tau y+(1-\tau)p_y,\bar{\Sigma})\ge& \mathrm{dist}(y,\bar{\Sigma})- |y-(\tau y+(1-\tau)p_y)|=\tau\cdot\mathrm{dist}(y,\bar\Sigma)>0.\nonumber\\
	\mathrm{dist}(\tau y+(1-\tau)p_y,\bar T)\ge&\mathrm{dist}(x,\bar{T})-|\tau y+(1-\tau)p_y-x|\nonumber\\
	\ge&8\kappa  d_\Gamma(x)-(|\tau y+(1-\tau)p_y-p_x|+|p_x-x|)\nonumber\\
	\ge&8\kappa  d_\Gamma(x)-(4\kappa  d_\Gamma(x)+\kappa  d_\Gamma(x))>0.\nonumber
\end{align}
Since $y\in\bar{\Omega}$, we know $\tau y+(1-\tau)p_y\in\bar{\Omega}$ for any $\tau\in[0,1]$.

Thus while $y\in \bar{\Omega}\cap B_{x}(\kappa  d_\Gamma(x))$, there is
\begin{align}
	|w_t(y)|=|w_t(y)-w_t(p_y)|=&\big|\int_{0}^{1}(Dw_t(\tau y+(1-\tau)p_y)-Dw_t(p_x))\cdot(y-p_y)d\tau\big|\nonumber\\
	\le&\int_{0}^{1}\frac{|Dw_t(\tau y+(1-\tau)p_y)-Dw_t(p_x)|}{|\tau y+(1-\tau)p_y-p_x|^{\alpha_0}}\cdot|\tau y+(1-\tau)p_y-p_x|^{\alpha_0}\cdot|y-p_y| d\tau\nonumber\\
	\le&\int_{0}^{1}\frac{|Du_t(\tau y+(1-\tau)p_y)-Du_t(p_x)|}{|\tau y+(1-\tau)p_y-p_x|^{\alpha_0}}d\tau\cdot8\cdot(\kappa  d_\Gamma(x))^{1+\alpha_0}\nonumber\\
	+&\int_{0}^{1}\frac{|D_\nu u_t(p_x)|\cdot|Dd(\tau y+(1-\tau)p_y)-Dd(p_x)|}{|\tau y+(1-\tau)p_y-p_x|^{\alpha_0}}d\tau\cdot8\cdot(\kappa  d_\Gamma(x))^{1+\alpha_0}\nonumber\\
	\le&(M+M_1|d|_{C^{1,\alpha_0}(\mathcal{N}_{\tilde{\rho}})})\cdot8\cdot(\kappa  d_\Gamma(x))^{1+\alpha_0}.\nonumber
\end{align}
So $|w_t|_{0;\bar{\Omega}\cap B_{x}(\kappa  d_\Gamma(x))}\le (M+M_1|d|_{C^{1,\alpha_0}(\mathcal{N}_{\tilde{\rho}})})\cdot8\cdot(\kappa  d_\Gamma(x))^{1+\alpha_0}$.

In $\bar{\Omega}\cap B_{x}(\kappa  d_\Gamma(x))$, we have $a^{ij}_tD_{ij}w_t=tnH+D_\nu u_t(p_x)\cdot a^{ij}_tD_{ij}d.$ Then from \cite[Lemma 6.18]{GT}, $w_t\in C^{2,\alpha_0}(\bar{\Omega}\cap B_{x}(\kappa  d_\Gamma(x)))$. And from \cite[Lemma 6.4, (6.30)]{GT} and $\kappa  d_\Gamma(x)<1$, 
\begin{align}
		(\kappa  d_\Gamma(x))^{2}|D^2w_t(x)|
	\le& C\big(|w_t|_{0;\bar{\Omega}\cap B_{x}(\kappa  d_\Gamma(x))}+(\kappa d_\Gamma(x))^{1+\alpha_0}(nH+|D_\nu u_t(p_x)|\cdot|a^{ij}_tD_{ij}d|_{0,\alpha_0;\bar{\Omega}\cap B_{x}(\kappa  d_\Gamma(x))})\big).\nonumber
\end{align}
Therefore $d_\Gamma(x)^{1-\alpha_0}|D^2w_t(x)|\le C $. This implies
\begin{align}
	d_\Gamma(x)^{1-\alpha_0}|D^2u_t(x)|\le& d_\Gamma(x)^{1-\alpha_0}|D^2w_t(x)|+d_\Gamma(x)^{1-\alpha_0}|D_\nu u_t(p_x)|\cdot|D^2d(x)|\nonumber\\
	\le& C+\mathrm{diam}(\Omega)^{1-\alpha_0}M_1|d|_{C^{2}(\mathcal{N}_{\tilde{\rho}})}.\nonumber
\end{align}
Combining all the cases, we get the conclusion.
\end{proof}

The growth of $D^2u_t$ near the edge yields the Sobolev regularity of $u_t$. 
\begin{cor}
	If	$u\in C^2(\bar{\Omega}\backslash\Gamma)\cap C^1(\bar{\Omega})$ solves (\ref{CMC equ}), then $u\in W^{2,2}(\Omega)\cap W^{2,1}(T)$.
\end{cor}	
	\begin{proof}
		 If	$u\in C^2(\bar{\Omega}\backslash\Gamma)\cap C^1(\bar{\Omega})$ solves (\ref{CMC equ}), from Proposition \ref{C2 estimation} and (\ref{coordinate chart}),  there is
		\begin{align}
			\int_\Omega|D^2u|^2dx=&\int_{\{x\in\Omega|d_\Gamma(x)\ge r_3\}}|D^2u|^2dx+\int_{\{x\in\Omega|0<d_\Gamma(x)<r_3\}}|D^2u|^2dx\nonumber\\
			\le&C+M_2^2\int_{\{x\in\Omega|0<d_\Gamma(x)<r_3\}}d_{\Gamma}(x)^{-2(1-\alpha_0)}dx\nonumber\\
			\le&C+M_2^2\sum_{i=1}^{m}\int_{\mathcal{V}_{p_i}}d_{\Gamma}(x)^{-2(1-\alpha_0)}dx\nonumber\\
			=&C+M_2^2\sum_{i=1}^{m}\int_{\pi(\phi_{p_i}(V_{p_i}\cap\Gamma))}dy'\int_{0}^{2\pi}d\zeta\int_{0}^{\epsilon_{p_i}}d_{\Gamma}(\Psi_{p_i}(y',r,\zeta))^{-2(1-\alpha_0)}rJ_{p_i}(y',r,\zeta)dr\nonumber\\
			\le&C+M_2^2\sum_{i=1}^{m}C_{p_i}\int_{0}^{\epsilon_{p_i}}r^{1-2(1-\alpha_0)}dr<+\infty.\nonumber
		\end{align}
		So we get $|D^2u|\in L^2(\Omega)$. Then $u\in W^{2,2}(\Omega)$. 
		
		Besides, following the notation of Section~\ref{Preliminaries}, denote 
		\begin{align}
			&\psi_p(y',r)=\Psi_p(y',r,0)=\phi_p^{-1}(y',0,0)-r\mu\big|_{\phi_p^{-1}(y',0,0)}.\nonumber\\
			&O_p=\{q-r\mu|_q:q\in V_p\cap\Gamma,0<r<\epsilon_p\}.\nonumber
		\end{align}
		There is $\{x\in T|0<d_\Gamma(x)<r_3\}\subset\mathop{\cup}\limits_{i=1}^mO_{p_i}$.
		Let $J_p(y',r)=\sqrt{\det((D\psi_p)^T(D\psi_p))}$, we have
		\begin{align}
			\int_T|D^2u|d\mathcal{H}^{n-1}=&\int_{\{x\in T|d_\Gamma(x)\ge r_3\}}|D^2u|d\mathcal{H}^{n-1}+\int_{\{x\in T|0<d_\Gamma(x)<r_3\}}|D^2u|d\mathcal{H}^{n-1}\nonumber\\
			\le&C+M_2\int_{\{x\in T|0<d_\Gamma(x)<r_3\}}d_\Gamma(x)^{-(1-\alpha_0)}d\mathcal{H}^{n-1}\nonumber\\
			\le&C+M_2\sum_{i=1}^{m}\int_{O_{p_i}}d_{\Gamma}(x)^{-(1-\alpha_0)}d\mathcal{H}^{n-1}\nonumber\\
			=&C+M_2\sum_{i=1}^{m}\int_{\pi(\phi_{p_i}(V_{p_i}\cap\Gamma))}dy'\int_{0}^{\epsilon_{p_i}}d_{\Gamma}(\psi_{p_i}(y',r))^{-(1-\alpha_0)}J_{p_i}(y',r)dr\nonumber\\
			\le&C+M_2\sum_{i=1}^{m}C_{p_i}'\int_{0}^{\epsilon_{p_i}}r^{-(1-\alpha_0)}dr<+\infty.\nonumber
		\end{align}
		Thus $|D^2u|\in L^1(T)$. Then $u\in W^{2,1}(T)$. 
	\end{proof}
	
	\section{Existence of Classical Solutions}\label{Existence of Classical Solutions}
	\subsection{Partially Interior Hölder Norms}\label{Partially Interior Holder Norms}
To apply the  implicit function theorem in Banach spaces (\cite[Theorem 17.6]{GT}) in establishing the openness of the continuity method,  we introduce the definition of partially interior Hölder norms from \cite{Lie86} for the choice of suitable Banach spaces. For $\delta\in(0,1)$, define
	\begin{align}
		&\Omega_\delta=\{x\in\Omega:d_{\bar{\Sigma}}(x)>\delta\},\ \ \hat\Omega_\delta=\{x\in\Omega:d_{\partial\Omega}(x)>\delta\}.\nonumber
	\end{align}
For	$k\in\mathbb{N}$, $\alpha\in(0,1)$,  $k+\alpha+b\ge0$, for the function $u$  defined on $\Omega$, denote
	\begin{align}
 &||u||_{k+\alpha;\Omega}^{(b)}=\mathop{\sup}\limits_{\delta\in(0,1)}\delta^{k+\alpha+b}|u|_{k,\alpha;\hat\Omega_\delta},\ |u|_{k+\alpha;\Omega}^{(b)}=\mathop{\sup}\limits_{\delta\in(0,1)}\delta^{k+\alpha+b}|u|_{k,\alpha;\Omega_\delta},\nonumber\\
 &H_{k+\alpha}^{(b)}(\Omega)=\{u\  \text{defined on $\Omega$}: |u|_{k+\alpha;\Omega}^{(b)}<\infty\}.\nonumber
	\end{align} 
If the function $u$ is defined on $T$, then denote
\begin{align}
	&|u|_{k+\alpha;T}^{(b)}=\inf\{|\tilde{u}|_{k+\alpha;\Omega}^{(b)}:\tilde{u}\in H_{k+\alpha}^{(b)}(\Omega),\lim\limits_{\substack{x\rightarrow x_0\\ x\in\Omega}}\tilde{u}(x)=u(x_0)\ \text{for any $x_0\in T$}\},\nonumber\\ &H_{k+\alpha}^{(b)}(T)=\{u\  \text{defined on $T$}: |u|_{k+\alpha;T}^{(b)}<\infty\}.\nonumber
\end{align}

\begin{lemma}\label{weighted Holder norm comparison}
If $0\le a'\le a,a'+b\ge0$, where $b$ is not a non-positive integer, then 
\begin{align}
	&||u||_{a';\Omega}^{(b)}\le C||u||_{a;\Omega}^{(b)},\ |u|_{a';\Omega}^{(b)}\le C|u|_{a;\Omega}^{(b)},\ |u|_{a';T}^{(b)}\le C|u|_{a;T}^{(b)}.\nonumber
\end{align}
\end{lemma}
\begin{proof}
We only need to show that there exist uniform constants $K_\Omega>0$ and $\delta_\Omega>0$, such that for any $\delta\in(0,\delta_\Omega)$, any $x\in\Omega_\delta$, there exists $y\in\Omega_{2\delta}$, such that $|x-y|\le K_\Omega\delta$.

Recalling Definition \ref{uniform interior cone condition},  we know that there exist uniform constants $\zeta\in(0,\frac{\pi}{2}]$ and $a>0$, such that for each $p\in\partial\Omega$, there exists a unit vector $\omega_p$, with $p+C_{\omega_p,\zeta,a}\subset\Omega$. Take constants $L=\frac{6}{\sin\zeta}$ and $\delta_\Omega=\frac{a}{L(1+2\sin\zeta)}$. For any $\delta\in(0,\delta_\Omega)$, any $x\in\Omega_\delta$, if $d_{\bar{\Sigma}}(x)>2\delta$, then choose $y=x$. If $d_{\bar{\Sigma}}(x)\in(\delta,2\delta]$, then choose $p_x\in\bar{\Sigma}$ with $|x-p_x|=d_{\bar{\Sigma}}(x)$. Let $y=p_x+L\delta\omega_p$, there is $B_y(\frac{L\delta\sin\zeta}{2})\subset p+C_{\omega_p,\zeta,a}\subset\Omega$. Thus $d_{\bar{\Sigma}}(y)\ge d_{\partial\Omega}(y)\ge \frac{L\delta\sin\zeta}{2}>2\delta$, and $|x-y|\le|x-p_x|+|p_x-y|\le (L+2)\delta$. So $K_\Omega=L+2$ is the constant we need.

Then, applying the argument of \cite[Lemma 2.1]{GH}and using the definitions of these norms, we get the conclusion.
\end{proof}

\subsection{Estimates for the Linear Mixed Boundary Value Problem}\label{Estimates for Linear Mixed Boundary Value Problem}
Following the framework of \cite[Appendix A]{JXZ23}, we begin by recalling the solvability and weighted Schauder estimates for linear mixed boundary value problems established by Lieberman (\cite{Lie86, Lie89}).

For any $\alpha\in(0,1)$, if   $u\in H_{2+\alpha}^{(-1-\alpha)}(\Omega)$ and  $|Du|_{0;\Omega}\le M_1$, consider the linear elliptic equation	
\begin{align}\label{linearization assistance}
	\left\{\begin{array}{rl}
		&D_i(a^{ij}(Du)D_jv)=h\ \ \text{in}\ \Omega.\\
		&v=0\ \ \text{on}\ \bar\Sigma.\\
		&-a^{nj}(Du)D_jv+v=g\ \ \text{on}\ T.
	\end{array}\right.
\end{align}

\begin{prop}\label{existence of C2 sulution for linear function}
	There exists a unique solution $v\in C^2(\Omega\cup T)\cap C^0(\bar{\Omega})$ to (\ref{linearization assistance}) for all $(h,g)\in H_{\alpha}^{(1-\alpha)}(\Omega)\times H_{1+\alpha}^{(-\alpha)}(T)$.
	
\end{prop}
\begin{proof}
	 Denote $$b^j=D_i(a^{ij}(Du))=D_{p_k}a^{ij}(Du)\cdot D_{ik}u,\ B^j=-a^{nj}(Du).$$
	From Lemma \ref{weighted Holder norm comparison}, 
	there is $|u|_{1,\alpha;\Omega}\le C|u|_{2+\alpha;\Omega}^{(-1-\alpha)}$. Thus
	\begin{align}
		&|b^j|_{\alpha;\Omega}^{(1)}\le|D_{p}a^{ij}(Du)|_{\alpha;\Omega}\cdot|u|_{2+\alpha;\Omega}^{(-1-\alpha)}\le(\sup\limits_{|p|\le M_1}|Da(p)|+\sup\limits_{|p|\le 2M_1}|D^2a(p)|\cdot|Du|_{\alpha;\Omega})\cdot|u|_{2+\alpha;\Omega}^{(-1-\alpha)}.\nonumber\\
		&\lim\limits_{\delta\rightarrow0}\delta^{1+\alpha}|b^j|_{\alpha;\Omega_\delta}\le \lim\limits_{\delta\rightarrow0}\delta^{\alpha}|D_{p}a^{ij}(Du)|_{\alpha;\Omega}\cdot|u|_{2+\alpha;\Omega}^{(-1-\alpha)}=0.\nonumber\\
		&|B^j|^{(0)}_{1+\alpha;\Omega}\le|a^{nj}(Du)|_{0;\Omega}+|D(a^{nj}(Du))|_{\alpha;\Omega}^{(1)}\le \sup\limits_{|p|\le M_1}|a(p)|+|D(a^{nj}(Du))|_{\alpha;\Omega}\cdot|u|_{2+\alpha;\Omega}^{(-1-\alpha)}.\nonumber
	\end{align}
	So we can apply \cite[Theorem 2(b)]{Lie86} to conclude that (\ref{linearization assistance}) has a unique solution $v\in C^2(\Omega\cup T)\cap C^0(\bar{\Omega})$.
\end{proof}

\begin{prop}\label{C1,alpha for linear equation}
There is a constant $\lambda_1(M_1,\theta_0)>1$, such that if $\alpha\in(0,\lambda_1-1)$, and  $v\in C^2(\Omega\cup T)\cap C^0(\bar{\Omega})$ is a solution to (\ref{linearization assistance}),  then there exists a positive constant $C$ such that
\begin{align}
		|v|_{1,\alpha;\Omega}\le C(|h|_{\alpha;\Omega}^{(1-\alpha)}+|g|_{1+\alpha;T}^{(-\alpha)}+|v|_{0;\Omega}).\label{C1,aplha for linear problem}
\end{align}
\end{prop}
\begin{proof}
	Since $||a^{ij}(Du)||_{\alpha;\Omega}^{(0)}<+\infty,||b^j||_{\alpha;\Omega}^{(1-\alpha)}<+\infty$, from \cite[Theorem 4]{Lie89}, there exist a constant $C>0$ and $\lambda_1(M_1,\theta_0)>1$, such that if  $\alpha\in(0,\lambda_1-1)$, there is
	\begin{align}\label{Lie89}
		||v||_{2+\alpha;\Omega}^{(-1-\alpha)}\le C(||h||_{\alpha;\Omega}^{(1-\alpha)}+|g|_{\alpha;T}+|v|_{0;\Omega}).
	\end{align}

	By definition we have $||h||_{\alpha;\Omega}^{(1-\alpha)}\le |h|_{\alpha;\Omega}^{(1-\alpha)}$. Besides, from Lemma \ref{weighted Holder norm comparison} we get $|g|_{\alpha;T}\le C|g|_{1+\alpha;T}^{(-\alpha)}$  and $|v|_{1,\alpha;\Omega}\le C||v||_{2+\alpha;\Omega}^{(-1-\alpha)}$. So (\ref{Lie89}) yields
	\begin{align}
		|v|_{1,\alpha;\Omega}\le C(|h|_{\alpha;\Omega}^{(1-\alpha)}+|g|_{1+\alpha;T}^{(-\alpha)}+|v|_{0;\Omega}).\nonumber
	\end{align}
\end{proof}

We next establish a $C^0$ estimate for $v$ by De Giorgi–Nash–Moser iteration.

\begin{lemma}\label{C0 estimation for linear problem}If $v\in C^2(\Omega\cup T)\cap C^0(\bar{\Omega})$ is a solution to (\ref{linearization assistance}), then there exists a positive constant $C$ such that 
	\begin{align}
		|v|_{0;\Omega}\le C(|h|_{\alpha;\Omega}^{(1-\alpha)}+|g|_{1+\alpha;T}^{(-\alpha)}).\nonumber
	\end{align}
\end{lemma}
\begin{proof}
\textbf{Step 1}: First we prove that
\begin{align}
		|v|_{0;\Omega}\le C(|d_{\bar{\Sigma}}h|_{0;\Omega}+|g|_{0;T}).\nonumber
\end{align}
Since $v=0$ on $\bar{\Sigma}$, for any $\epsilon>0$, there exists some $\delta_\epsilon>0$, such that if $d_{\bar{\Sigma}}(x)\le2\delta_\epsilon$, then $|v|\le|g|_{0;T}+\epsilon $. Denote $$w_\epsilon=[|v|-(|g|_{0;T}+\epsilon )]_+.$$ Then $\mathrm{supp}w_\epsilon\subset\overline{\Omega}_{\delta_\epsilon}$, and 
\begin{align}
	Dw_\epsilon=	\left\{\begin{array}{rl}
		(\mathrm{sgn}v)Dv,\ &|v(x)|>|g|_{0;T}+\epsilon.\nonumber\\
		0,\ &|v(x)|\le|g|_{0;T}+\epsilon.\nonumber
	\end{array}\right.
\end{align}

Take $\varphi=(\mathrm{sgn}v)w_\epsilon^p$, where $p\in [1,+\infty)$ will be specified later. From $v\in C^2(\Omega\cup T)\cap C^0(\bar{\Omega})$ and $\mathrm{supp}w_\epsilon\subset\overline{\Omega}_{2\delta_\epsilon}$, we know that $\varphi\in W^{1,2}(\Omega)$, $\mathrm{supp}\varphi\cap\bar{\Sigma}=\emptyset$. Then we have
\begin{align}
	\int_\Omega h\varphi dx=&\int_{\Omega_{\delta_\epsilon}}D_i(a^{ij}(Du)D_jv)\cdot\varphi dx\nonumber\\
	=&\int_{\Omega_{\delta_\epsilon}}-a^{ij}(Du)D_jvD_i\varphi dx+\int_{T\cap\overline{\Omega}_{\delta_\epsilon}}a^{ij}(Du)D_jv\eta_i\varphi d\mathcal{H}^{n-1}\nonumber\\
	=&\int_\Omega-a^{ij}(Du)D_jvD_i\varphi dx+\int_T(g-v)\varphi d\mathcal{H}^{n-1}.\nonumber
\end{align}
 There is
 \begin{align}
 	\int_\Omega a^{ij}(Du)D_jvD_i\varphi dx=&\int_\Omega a^{ij}(Du)pw_\epsilon^{p-1}D_iw_\epsilon D_jw_\epsilon dx
 	\ge\frac{4p}{(p+1)^2(1+M_1^2)^\frac{3}{2}}\int_\Omega|Dw_\epsilon^\frac{p+1}{2}|^2dx.\nonumber
 \end{align}
And 
\begin{align}
	\int_T(g-v)\varphi d\mathcal{H}^{n-1}=\int_{\{x\in T,|v(x)|>|g|_{0;T}+\epsilon\}}[(\mathrm{sgn}v)g-|v|]w_\epsilon^pd\mathcal{H}^{n-1}\le0.\nonumber
\end{align}
So we have
\begin{align}
	\int_\Omega|Dw_\epsilon^\frac{p+1}{2}|^2dx\le&C\cdot p|d_{\bar{\Sigma}}h|_{0;\Omega}\int_\Omega |\frac{w_\epsilon^p}{d_{\bar{\Sigma}}}| dx\nonumber\\
	\le&C\cdot p|d_{\bar{\Sigma}}h|_{0;\Omega} \big(\int_\Omega |\frac{w_\epsilon^\frac{p+1}{2}}{d_{\bar{\Sigma}}}|^2 dx\big)^\frac{1}{2}\big(\int_\Omega w_\epsilon^{p-1}dx\big)^\frac{1}{2}\nonumber\\
	\le&C\cdot p|d_{\bar{\Sigma}}h|_{0;\Omega} \big(\int_\Omega|Dw_\epsilon^\frac{p+1}{2}|^2dx\big)^\frac{1}{2}\big(\int_\Omega w_\epsilon^{p-1}dx\big)^\frac{1}{2}\nonumber\\
	\le&C\cdot\frac{s\int_\Omega|Dw_\epsilon^\frac{p+1}{2}|^2dx+\frac{1}{s}p^2|d_{\bar{\Sigma}}h|_{0;\Omega}^2\cdot\int_\Omega w_\epsilon^{p-1}dx}{2}.\nonumber
\end{align}
The third inequality comes from \cite[Theorem 3.2]{EHR15}. Taking the positive constant $s$ to be small enough, we get 
\begin{align}\label{beginning of iteration}
	\int_\Omega|Dw_\epsilon^\frac{p+1}{2}|^2dx\le C\cdot p^2|d_{\bar{\Sigma}}h|_{0;\Omega}^2\cdot\int_\Omega w_\epsilon^{p-1}dx.
\end{align}
The constant $C$ only depends on $M_1,n,\Omega$.

Applying \cite[Theorem 1.13]{DP19} to the function $w_\epsilon^\frac{p+1}{2}$, combining with (\ref{beginning of iteration}), we get 
\begin{align}\label{the first step}
	\big(\int_\Omega w_\epsilon^\frac{\hat n(p+1)}{\hat n-2}dx\big)^\frac{\hat n-2}{\hat n}\le C\cdot p^2|d_{\bar{\Sigma}}h|_{0;\Omega}^2\cdot\int_\Omega w_\epsilon^{p-1}dx.
\end{align}
Here $\hat n=n$ for $n\ge3$, $\hat n$ is a fixed number greater than $2$ when $n=2$. 

Denote $q=p+1,\chi=\frac{\hat n}{\hat n-2}$. From Young's inequality,  $$|d_{\bar{\Sigma}}h|_{0;\Omega}^2w_\epsilon^{p-1}\le \frac{2}{q}|d_{\bar{\Sigma}}h|_{0;\Omega}^q+\frac{q-2}{q}w_\epsilon^q\le|d_{\bar{\Sigma}}h|_{0;\Omega}^q+w_\epsilon^q. $$
Then there is
\begin{align}
	|w_\epsilon|^{q}_{L^{\chi q}(\Omega)}\le C\cdot q^2(|d_{\bar{\Sigma}}h|_{0;\Omega}^q|\Omega|+|w_\epsilon|^{q}_{L^{q}(\Omega)})\le Cq^2(|\Omega|+1)\max\{|d_{\bar{\Sigma}}h|_{0;\Omega},|w_\epsilon|_{L^{q}(\Omega)}\}^q.\nonumber
\end{align}
Because $|d_{\bar{\Sigma}}h|_{0;\Omega}\le q^\frac{2}{q}\max\{|d_{\bar{\Sigma}}h|_{0;\Omega},|w_\epsilon|_{L^{q}(\Omega)}\}$, we have
\begin{align}
	\max\{|d_{\bar{\Sigma}}h|_{0;\Omega},|w_\epsilon|_{L^{\chi q}(\Omega)}\}\le \max\{[C(|\Omega|+1)]^\frac{1}{q},1\}\cdot q^\frac{2}{q}\cdot\max\{|d_{\bar{\Sigma}}h|_{0;\Omega},|w_\epsilon|_{L^{q}(\Omega)}\}.\nonumber
\end{align}
Choosing $q=2\chi^k,k\in\mathbb{N}^*$ and denoting $A_k=\max\{|d_{\bar{\Sigma}}h|_{0;\Omega},|w_\epsilon|_{L^{2\chi^k}(\Omega)}\}$, we know
\begin{align}
	A_{k+1}\le& \max\{[C(|\Omega|+1)]^\frac{1}{2\chi^k},1\}\cdot (2\chi^k)^\frac{1}{\chi^k}\cdot A_k\nonumber\\
	\le& \max\{[C(|\Omega|+1)]^{\frac{1}{2}\sum\limits_{m=1}^k\chi^{-m}},1\}\cdot 2^{{\sum\limits_{m=1}^k\chi^{-m}}} \chi^{\sum\limits_{m=1}^km\chi^{-m}}\cdot A_1\nonumber.
\end{align}
Let $k\rightarrow+\infty$, it yields
\begin{align}
	|w_\epsilon|_{L^{\infty}(\Omega)}\le C(M_1,n,\Omega)A_1.\nonumber
\end{align}
Take $p=1$ in (\ref{the first step}) to get $|w_\epsilon|_{L^{2\chi}(\Omega)}\le C|\Omega|\cdot|d_{\bar{\Sigma}}h|_{0;\Omega}$. So for any $x\in\bar{\Omega}$, there is 
\begin{align}
	|v(x)|-(|g|_{0;T}+\epsilon )\le |w_\epsilon|_{L^{\infty}(\Omega)}\le C(M_1,n,\Omega)|d_{\bar{\Sigma}}h|_{0;\Omega}.\nonumber
\end{align}
Let $\epsilon\rightarrow0$, we get 
\begin{align}
		|v|_{0;\Omega}\le C(M_1,n,\Omega)(|d_{\bar{\Sigma}}h|_{0;\Omega}+|g|_{0;T}).\nonumber
\end{align}

\textbf{Step 2}: For any $x\in\Omega$, if $d_{\bar{\Sigma}}(x)\in(0,1)$, then take $\delta_0=\frac{d_{\bar{\Sigma}}(x)}{2}$, we have 
\begin{align}
	d_{\bar{\Sigma}}(x)h(x)\le 2\delta_0|h|_{\alpha;\Omega_{\delta_0}}\le 2|h|_{\alpha;\Omega}^{(1-\alpha)}.\nonumber
\end{align}	
If $d_{\bar{\Sigma}}(x)\ge1$, then take $\delta_0=\frac{1}{2}$ to get
\begin{align}
	d_{\bar{\Sigma}}(x)h(x)\le \mathrm{diam}(\Omega)\cdot2\delta_0|h|_{\alpha;\Omega_{\delta_0}}\le2\mathrm{diam}(\Omega)|h|_{\alpha;\Omega}^{(1-\alpha)}.\nonumber
\end{align}
	Thus there is $|d_{\bar{\Sigma}}h|_{0;\Omega}\le 2\max\{1,\mathrm{diam}(\Omega)\}|h|_{\alpha;\Omega}^{(1-\alpha)}.$ Since Lemma \ref{weighted Holder norm comparison} tells that  $|g|_{0;T}\le |g|_{\alpha;T}^{(-\alpha)}\le C|g|_{1+\alpha;T}^{(-\alpha)}$, we know 
		\begin{align}
		|v|_{0;\Omega}\le C(|h|_{\alpha;\Omega}^{(1-\alpha)}+|g|_{1+\alpha;T}^{(-\alpha)}).\nonumber
	\end{align}

\end{proof}
\begin{lemma}\label{C2 weighted estimation for linear problem}If $\alpha\in(0,\lambda_1-1)$ and $v\in C^2(\Omega\cup T)\cap C^0(\bar{\Omega})$ is a solution to (\ref{linearization assistance}), then there exists a positive constant $C$ such that 
	\begin{align}
		|v|_{2+\alpha;\Omega}^{(-1-\alpha)}\le C(|h|_{\alpha;\Omega}^{(1-\alpha)}+|g|_{1+\alpha;T}^{(-\alpha)}) \nonumber
	\end{align}
\end{lemma}
\begin{proof}
Denote $\mu_0=\sup\limits_{|p|\le M_1}\frac{\sqrt{\sum\limits_{j=1}^{n-1}a^{nj}(p)^2}}{a^{nn}(p)}$. Fix some $\kappa\in(\frac{\mu_0}{\sqrt{1+\mu_0^2}},1)$, let $\tau=\frac{1-\kappa}{16}$.	For any $\delta\in(0,1)$, any $x\in\Omega_\delta$,
	
\textbf{Case  I}:	 if $d_{\bar{T}}(x)\ge\tau\delta$, since $d_{\bar{\Sigma}}(x)>\delta$, we have $d_{\partial\Omega}(x)>\frac{\tau\delta}{2}$.   Then, choosing $\rho=\frac{\tau\delta}{4}$, there is $B_x(2\rho)\subset\subset\Omega$. Denote 
\begin{align}
	w(y)=v(y)-v(x)-Dv(x)\cdot(y-x),y\in\bar{\Omega}.\nonumber
\end{align}
	As in the argument of  Case I in Proposition \ref{C2 estimation}, we know $|w|_{0;B_{x}(2\rho)}\le C|v|_{1,\alpha;\Omega}\delta^{1+\alpha}$. 
	
For any $y\in B_{x}(2\rho)$,	there is
	\begin{align}
		D_i(a^{ij}(Du(y))D_jw(y))=&a^{ij}(Du(y))D_{ij}w(y)+b^j(y)D_jw(y)\nonumber\\
		=&a^{ij}(Du(y))D_{ij}v(y)+b^j(y)(D_jv(y)-D_jv(x))\nonumber\\
		=&h(y)-b^j(y)D_jv(x). \nonumber
	\end{align}
	Here $b^j(y)=D_{p_k}a^{ij}(Du(y))\cdot D_{ik}u(y)$. From (\ref{Lie89}) and Lemma \ref{C0 estimation for linear problem} we get $v\in C^{2,\alpha}(\Omega)$. Thus $w\in  C^{2,\alpha}(B_{x}(2\rho))$.
	
	Since $u\in H_{2+\alpha}^{(-1-\alpha)}(\Omega)$, we know $|a^{ij}(Du)|^{(0)}_{\alpha;B_{x}(2\rho)}<+\infty,|b^j|^{(1)}_{\alpha;B_{x}(2\rho)}<+\infty$. And there is $h\in C^\alpha(B_{x}(2\rho))$. Now by \cite[Theorem 6.2]{GT} and $\delta<1$, we have
	\begin{align}
	&(2\rho)^2|D^2w(x)|+\rho^{2+\alpha}\sup\limits_{y\in B_{x}(\rho)}\frac{|D^2w(x)-D^2w(y)|}{|x-y|^\alpha}\nonumber\\
		\le&C\big(|w|_{0;B_{x}(2\rho)}+\delta^2(|h|_{0;B_{x}(2\rho)}+|b^j|_{0;B_{x}(2\rho)}|v|_{1,\alpha;\Omega})+\delta^{2+\alpha}([h]_{\alpha;B_{x}(2\rho)}+[b^j]_{\alpha;B_{x}(2\rho)}|v|_{1,\alpha;\Omega})\big)\nonumber\\
		\le&C\big(\delta^{1+\alpha}|v|_{1,\alpha;\Omega}+2\delta^{1+\alpha}(|h|_{\alpha;\Omega}^{(1-\alpha)}+|b^j|^{(1-\alpha)}_{\alpha;\Omega}|v|_{1,\alpha;\Omega})\big)\nonumber\\
		\le&C\delta^{1+\alpha}\big(|h|_{\alpha;\Omega}^{(1-\alpha)}+(1+|Da^{ij}(Du)|_{\alpha;\Omega}\cdot|u|_{2+\alpha;\Omega}^{(-1-\alpha)})|v|_{1,\alpha;\Omega}\big)\nonumber\\
		\le&C\delta^{1+\alpha}(|h|_{\alpha;\Omega}^{(1-\alpha)}+|g|_{1+\alpha;T}^{(-\alpha)}).\nonumber
	\end{align}
In the second inequality we use Lemma \ref{weighted Holder norm comparison}	with $(a',a,b)=(0,\alpha,1-\alpha)$ to control $|h|_{0;B_{x}(2\rho)}$ and $|b^j|_{0;B_{x}(2\rho)}$. In the last inequality we apply (\ref{C1,aplha for linear problem}) and 	Lemma \ref{C0 estimation for linear problem}. From $D^2v=D^2w$ and $\delta<1$ we know
\begin{align}\label{away from T}
	\delta\cdot(|D^2v(x)|+\sup\limits_{y\in B_{x}(\rho)}\frac{|D^2v(x)-D^2v(y)|}{|x-y|^\alpha})\le C(|h|_{\alpha;\Omega}^{(1-\alpha)}+|g|_{1+\alpha;T}^{(-\alpha)}).
\end{align}

\textbf{Case II}: If $d_{\bar{T}}(x)<\tau\delta$, let $p_x\in \bar T$ satisfy $|p_x-x|=d_{\bar{T}}(x)$. Because $d_{\bar{\Sigma}}(x)>\delta$, $p_x\not\in\Gamma$. So we can write $x=p_x+te_n$, $t=d_{\bar{T}}(x)$. Setting $R_0=\frac{\delta}{4}$, denote
\begin{align}
	&C_{p_x,R_0}=\{y\in\mathbb{R}^n:|y'-p_x'|^2+(y^n+\kappa R_0)^2<R_0^2,y^n>0\},\nonumber\\
	&C_{p_x,R_0}^\circ=\{y\in\mathbb{R}^n:|y'-p_x'|^2+(y^n+\kappa R_0)^2<R_0^2,y^n=0\},\nonumber\\
	&C_{p_x,R_0}^*=\{y\in\mathbb{R}^n:|y'-p_x'|^2+(y^n+\kappa R_0)^2=R_0^2,y^n\ge0\}.\nonumber
\end{align} 

  There is
\begin{align}
C_{p_x,R_0}\subset	B_{p_x}(\frac{\delta}{4})\cap\mathbb{R}_+^n\subset B_{x}(\frac{\delta}{2})\cap\mathbb{R}_+^n.\nonumber
\end{align}
So $C_{p_x,R_0}\subset\subset\Omega\cup T$. And we have $\mathrm{dist}(x,C_{p_x,R_0}^*)=(1-\kappa)R-t>\frac{3(1-\kappa)}{16}\delta>0$. 

 Denote
\begin{align}
	w(y)=v(y)-v(p_x)-Dv(p_x)\cdot(y-p_x),\ y\in \bar{\Omega}.\nonumber
\end{align}
Still from the argument of  Case I in Proposition \ref{C2 estimation}, we get $$|w|_{0;B_{p_x}(\frac{\delta}{4})\cap\mathbb{R}_+^n}\le C|v|_{1,\alpha;\Omega}\delta^{1+\alpha}.$$


From $u\in H_{2+\alpha}^{(-1-\alpha)}(\Omega),(h,g)\in H_{\alpha}^{(1-\alpha)}(\Omega)\times H_{1+\alpha}^{(-\alpha)}(T)$, we know $a^{ij}(Du)\in C^{1,\alpha}(\overline{C_{p_x,R_0}})$, $b^j,h\in C^\alpha(\overline{C_{p_x,R_0}})$, $g\in C^{1,\alpha}(\overline{\partial C_{p_x,R_0}\cap T })$.  Then apply \cite[Theorem 2.24]{Lieberman} to 
\begin{align}
	\left\{\begin{array}{rl}
		&a^{ij}(Du)D_{ij}w+b^jD_jw=h-b^jD_jv(p_x)\ \ \text{in}\ C_{p_x,R_0}.\\
		&w=v-v(p_x)-Dv(p_x)\cdot(y-p_x)\ \text{on}\ C_{p_x,R_0}^*.\\
		&-a^{nj}(Du)D_jw+w=(a^{nj}(Du)-(y-p_x)_j)D_jv(p_x)+g-v(p_x)\ \ \text{on}\ C_{p_x,R_0}^\circ.
	\end{array}\right.\nonumber
\end{align}
From the uniqueness of the classical solution we get $w\in C^{2,\alpha}(C_{p_x,R_0}\cup C^\circ_{p_x,R_0})$. 

By \cite[Corollary 2.25]{Lieberman},
\begin{align}
	&\delta^2|D^2w(x)|+\delta^{2+\alpha}\sup\limits_{y\in C_{p_x,R_0}}\frac{|D^2w(x)-D^2w(y)|}{|x-y|^\alpha}\nonumber\\
	\le&C\big(|w|_{0;B_{p_x}(\frac{\delta}{4})\cap\mathbb{R}_+^n}+\delta\big|(a^{nj}(Du)-(y-p_x)_j)D_jv(p_x)+g-v(p_x)\big|_{0;B_{p_x}(\frac{\delta}{4})\cap\partial\mathbb{R}_+^n}\nonumber\\
	+&\delta^2\big|D(a^{nj}(Du))D_jv(p_x)+Dg\big|_{0;B_{p_x}(\frac{\delta}{4})\cap\partial\mathbb{R}_+^n}\nonumber\\
	+&\delta^{2+\alpha}\big[D(a^{nj}(Du))D_jv(p_x)+Dg\big]_{\alpha;B_{p_x}(\frac{\delta}{4})\cap\partial\mathbb{R}_+^n}\nonumber\\
	+&\delta^2|h-b^jD_jv(p_x)|_{0;B_{p_x}(\frac{\delta}{4})\cap\mathbb{R}_+^n}+\delta^{2+\alpha}[h-b^jD_jv(p_x)]_{\alpha;B_{p_x}(\frac{\delta}{4})\cap\mathbb{R}_+^n}\big)\nonumber
\end{align}
Now we estimate each term. From $$(a^{nj}(Du)-(y-p_x)_j)D_jv(p_x)+g-v(p_x)\big|_{y=p_x}=-a^{nj}(Du)D_jw+w\big|_{y=p_x}=0,$$
we have
\begin{align}
	&\delta\big|(a^{nj}(Du)-(y-p_x)_j)D_jv(p_x)+g-v(p_x)\big|_{0;B_{p_x}(\frac{\delta}{4})\cap\partial\mathbb{R}_+^n}\nonumber\\
	=&\delta\big|(a^{nj}(Du)-a^{nj}(Du(p_x))-(y-p_x)_j)D_jv(p_x)+g-g(p_x)\big|_{0;B_{p_x}(\frac{\delta}{4})\cap\partial\mathbb{R}_+^n}\nonumber\\
	\le&\delta\big(\big|(a^{nj}(Du)-a^{nj}(Du(p_x)))D_jv(p_x)\big|_{0;B_{p_x}(\frac{\delta}{4})\cap\mathbb{R}_+^n}+|(y-p_x)_jD_jv(p_x)|_{0;B_{p_x}(\frac{\delta}{4})\cap\mathbb{R}_+^n}+|g-g(p_x)|_{0;B_{p_x}(\frac{\delta}{4})\cap\partial\mathbb{R}_+^n}\big)\nonumber\\	\le&\delta^{1+\alpha}|v|_{1,\alpha;\Omega}|u|_{2+\alpha;\Omega}^{(-1-\alpha)}\sup\limits_{|p|\le M_1,j=1,...,n}|Da^{nj}(p)|+\delta^2|v|_{1,\alpha;\Omega}+\delta^2|g|_{1;B_{p_x}(\frac{\delta}{4})\cap\partial\mathbb{R}_+^n}\nonumber\\
	\le&C\delta^{1+\alpha}(|h|_{\alpha;\Omega}^{(1-\alpha)}+|g|_{1+\alpha;T}^{(-\alpha)})\nonumber.
\end{align}
The last inequality comes from $\delta<1$,  Lemma \ref{weighted Holder norm comparison} and Lemma \ref{C0 estimation for linear problem}.

Also by these we get \begin{align}
	&\delta^2\big|D(a^{nj}(Du))D_jv(p_x)+Dg\big|_{0;B_{p_x}(\frac{\delta}{4})\cap\partial\mathbb{R}_+^n}\nonumber\\
	\le&\delta^2|D(a^{nj}(Du))|_{0;B_{p_x}(\frac{\delta}{4})\cap\mathbb{R}_+^n}|v|_{1,\alpha;\Omega}+\delta^2|Dv(p_x)|+\delta^2|g|_{1;B_{p_x}(\frac{\delta}{4})\cap\partial\mathbb{R}_+^n}\nonumber\\
	\le&C\delta^{1+\alpha}(|D(a^{nj}(Du))|_{\alpha;\Omega}^{(1-\alpha)}|v|_{1,\alpha;\Omega}+|g|_{1+\alpha;T}^{(-\alpha)})\nonumber\\
	\le&C\delta^{1+\alpha}(|h|_{\alpha;\Omega}^{(1-\alpha)}+|g|_{1+\alpha;T}^{(-\alpha)})\nonumber.\\
	&\delta^{2+\alpha}\big[D(a^{nj}(Du))D_jv(p_x)+Dg\big]_{\alpha;B_{p_x}(\frac{\delta}{4})\cap\partial\mathbb{R}_+^n}\nonumber\\
	\le&\delta^{1+\alpha}(|D(a^{nj}(Du))|_{\alpha;\Omega}^{(1-\alpha)}|v|_{1,\alpha;\Omega}+|g|_{1+\alpha;T}^{(-\alpha)})\nonumber\\
	\le&C\delta^{1+\alpha}(|h|_{\alpha;\Omega}^{(1-\alpha)}+|g|_{1+\alpha;T}^{(-\alpha)})\nonumber.
\end{align}
And the terms $\delta^2|h-b^jD_jv(p_x)|_{0;B_{p_x}(\frac{\delta}{4})\cap\mathbb{R}_+^n}+\delta^{2+\alpha}[h-b^jD_jv(p_x)]_{\alpha;B_{p_x}(\frac{\delta}{4})\cap\mathbb{R}_+^n}$ can be estimated in the same way as in Case I. So from $D^2v=D^2w$ and $\delta<1$ we get 
\begin{align}\label{near T}
	\delta\cdot(|D^2v(x)|+\sup\limits_{y\in C_{p_x,R_0}}\frac{|D^2v(x)-D^2v(y)|}{|x-y|^\alpha})\le C(|h|_{\alpha;\Omega}^{(1-\alpha)}+|g|_{1+\alpha;T}^{(-\alpha)}).
\end{align}
Since $x\in\Omega_\delta$ is arbitrary, Proposition \ref{C1,alpha for linear equation}, Lemma \ref{C0 estimation for linear problem}, (\ref{away from T}) and (\ref{near T}) give the conclusion.

\end{proof}

\subsection{The Method of Continuity}\label{The Method of Continuity}
We now apply the method of continuity to the family of equations (\ref{CMC t equ}).
We first specify a suitable pair of Banach spaces based on the partially interior weighted Hölder spaces.

Choose $\alpha\in(0,\min\{\lambda_1-1,\alpha_0\})$, and  set $$\mathcal{B}_1=\{u\in H_{2+\alpha}^{(-1-\alpha)}(\Omega): \ u=0\ \text{on $\bar{\Sigma}$}\},\ \mathcal{B}_2=H_{\alpha}^{(1-\alpha)}(\Omega)\times H_{1+\alpha}^{(-\alpha)}(T).$$      Denote
\begin{align}
	&||u||_{\mathcal{B}_1}=|u|_{2+\alpha;\Omega}^{(-1-\alpha)},\ ||(h,g)||_{\mathcal{B}_2}=|h|_{\alpha;\Omega}^{(1-\alpha)}+|g|_{1+\alpha;T}^{(-\alpha)}.\nonumber
\end{align}
It can be checked that $\mathcal{B}_1,\mathcal{B}_2$ are Banach spaces.

\begin{lemma}\label{local 2,alpha}
	For any $t\in\mathcal{I}$, if	$u_t\in C^2(\bar{\Omega}\backslash\Gamma)\cap C^1(\bar{\Omega})$ solves (\ref{CMC t equ}), then $u_t\in\mathcal{B}_1$, and $||u_t||_{\mathcal{B}_1}\le C$.
\end{lemma}
\begin{proof}
	For any $\delta\in(0,1)$, any $x\in\Omega_\delta$, we know that $B_{\frac{\delta}{2}}(x)\cap\bar{\Sigma}=\emptyset$. If $B_{\frac{\delta}{2}}(x)\subset\subset\Omega$, then we use Case I of Proposition \ref{C2 estimation} on $B_{\frac{\delta}{2}}(x)$; if $B_{\frac{\delta}{2}}(x)\cap T\not=\emptyset$, WLOG assume $B_{\frac{\delta}{16}}(x)\cap\bar{T}\not=\emptyset$, then choose $p_x\in B_{\frac{\delta}{16}}(x)\cap\bar{T}$ with $|p_x-x|=\mathrm{dist}(x,\bar{T})$, using  Case II of Proposition \ref{C2 estimation} on $B_{\frac{\delta}{4}}(p_x)$, we get $|D^2u_t(x)|\le C\delta^{\alpha_0-1}$ for any $x\in\Omega_\delta$, any $t\in[0,1]$.
	
	Moreover, if $B_{\frac{\delta}{2}}(x)\subset\subset\Omega$, then apply  \cite[Theorem 6.2]{GT} to $w_t$ defined as in  Proposition \ref{C2 estimation} on $B_{\frac{\delta}{2}}(x)$  for $x$ and  $y\in B_{\frac{\delta}{16}}(x)$. If $B_{\frac{\delta}{2}}(x)\cap T\not=\emptyset$, WLOG assume $B_{\frac{\delta}{16}}(x)\cap T\not=\emptyset$, then apply \cite[Proposition 5.53]{Lieberman} to $w_{k,t}$ defined as in Proposition \ref{C2 estimation} on $B_{\frac{\delta}{4}}(p_x)$ for $x$ and $y\in B_{\frac{\delta}{8}}(p_x)$. The arguments in Proposition \ref{C2 estimation} give that $\frac{|D^2u_t(x)-D^2u_t(y)|}{|x-y|^{\alpha_0}}\le C\delta^{-1}$ for $|x-y|<\frac{\delta}{16},x,y\in\Omega_\delta$ and any $t\in[0,1]$. The above arguments yield
	\begin{align}\label{Hessian Holder away from D boundary}
		&|D^2u_t|_{0;\Omega_\delta}+[D^2u_t]_{\alpha_0;\Omega_\delta}\le C\delta^{-1}.
	\end{align}
	for any $t\in\mathcal{I}$. Combining Proposition \ref{C1 esti}, we know $u_t\in H_{2+\alpha}^{(-1-\alpha)}(\Omega)$, thus $u_t\in\mathcal{B}_1$.
\end{proof}

Following the Fredholm alternative argument  in \cite[Appendix A]{JXZ23}, we can prove the unique solvability of the following linearized mixed boundary value problem.
\begin{prop}\label{invertible}
	For  any $t\in\mathcal{I}$, any $(h,g)\in \mathcal{B}_2$, the problem
	\begin{align}\label{linearization problem ut}
		\left\{\begin{array}{rl}
			&D_i(a^{ij}(Du_t)D_jv)=h\ \ \text{in}\ \Omega.\\
			&v=0\ \ \text{on}\ \bar\Sigma.\\
			&-a^{nj}(Du_t)D_jv=g\ \ \text{on}\ \bar T.
		\end{array}\right.
	\end{align}
	has a unique solution $v\in \mathcal{B}_1$. 
\end{prop}
\begin{proof}
Take  $u=u_t$ in the problem (\ref{linearization assistance}).	From Lemma \ref{C2 weighted estimation for linear problem}, we know  for any $(h,g)\in \mathcal{B}_2$, there exists a solution $v\in \mathcal{B}_1$ to the problem (\ref{linearization assistance}). Uniqueness of the solution to the problem (\ref{linearization assistance}) is due to the maximum principle.
	
	Let $Q:\mathcal{B}_2\rightarrow \mathcal{B}_1$ be a linear operator such that $Q(h,g)$ is the unique solution of the problem (\ref{linearization assistance}). $Q$ is well-defined and bijective. Notice that the problem (\ref{linearization problem ut}) is equivalent to the following equation
	\begin{align}\label{equivalent equation}
	v-Q(0,v)=Q(h,g).	
	\end{align}
	Thus $v\in H_{2+\alpha}^{(-1-\alpha)}(\Omega)$ is a solution to (\ref{equivalent equation}) if and only if it solves (\ref{linearization problem ut}). Denote an operator 
	\begin{align}
		P:H_{1+\alpha}^{(-\alpha)}(T)\rightarrow H_{1+\alpha}^{(-\alpha)}(T),\ g\mapsto Q(0,g).\nonumber
	\end{align}
	Then the equation (\ref{equivalent equation}) reads as 
	\begin{align}\label{another equivalent equation}
		v-Pv=Q(h,g).
	\end{align}
	
	Now we verify that $P$ is a compact operator. Let $\{g_k\}$ be a bounded sequence in $H_{1+\alpha}^{(-\alpha)}(T)$. From Lemma \ref{C2 weighted estimation for linear problem}, there exists $v_k\in \mathcal{B}_1$ such that $Pg_k=v_k$ and we have 
	\begin{align}
		|v_k|_{2+\alpha;\Omega}^{(-1-\alpha)}\le C|g_k|_{1+\alpha;T}^{(-\alpha)}.\nonumber
	\end{align}
	So $\{v_k\}_k$ is also bounded in $H_{2+\alpha}^{(-1-\alpha)}(\Omega)$. By virtue of the Arzelà--Ascoli theorem, up to a subsequence, there exists $\tilde{v}\in H_{1+\alpha}^{(-\alpha)}(T)$ such that $v_{k}$ converges to $\tilde{v}$ in $H_{1+\alpha}^{(-\alpha)}(T)$. Therefore $P$ is compact. Since $v-Pv=0$ has only the trivial solution $v=0$ by the maximum principle, from the classical Fredholm alternative principle, (\ref{another equivalent equation}) has a unique solution $v\in H_{1+\alpha}^{(-\alpha)}(T)$. What's more, $v=Q(0,v)+Q(h,g)\in \mathcal{B}_1$. This completes the proof.
\end{proof}

Now we are able to derive the existence of the classical solution to (\ref{CMC equ}).
\begin{theorem}
	For any domain $\Omega$ satisfying (\ref{Serrin Condition}) and (\ref{acute angle}) and any boundary value $\beta\in(-\cos\theta_0,0)$, (\ref{CMC equ}) admits a unique solution $u\in C^2(\bar{\Omega}\backslash\Gamma)\cap C^1(\bar{\Omega})$.
\end{theorem}
\begin{proof}
	 Define
	\begin{align}
		\mathbf{F}: \mathcal{B}_1\rightarrow \mathcal{B}_2,\ u\mapsto(\mathrm{div}(\frac{Du}{\sqrt{1+|Du|^2}}),\frac{-D_nu}{\sqrt{1+|Du|^2}}),\nonumber
	\end{align}
	and
	\begin{align}
		\mathbf{G}:\mathcal{B}_1\times\mathbb{R}\rightarrow\mathcal{B}_2,\ (u,s)\mapsto \mathbf{F}(u)-s(nH,\beta).\nonumber
	\end{align}	
	We have $\mathbf{G}(u_t,t)=0$ for any $t\in\mathcal{I}$.  One can directly check that $\mathbf{G}$ is continuously differentiable at $(u_t,t)$ with the partial Fréchet derivative 
	\begin{align}
		\mathbf{G}^1_{(u_t,t)}:\mathcal{B}_1\rightarrow \mathcal{B}_2,\ v\mapsto (D_i(a^{ij}(Du_t)D_jv),-a^{nj}(Du_t)D_jv).\nonumber
	\end{align}
	From Proposition \ref{invertible}, $\mathbf{G}^1_{(u_t,t)}$ is invertible. Now by \cite[Theorem 17.6]{GT}, there exists a neighborhood $\mathcal{O}_t$ of $t$ in $\mathbb{R}$, such that $\mathbf{G}(u,\hat{t})=0$ is solvable for each $\hat{t}\in \mathcal{O}_t$ with solution $u_{\hat{t}}\in \mathcal{B}_1$. Apply \cite[Lemma 6.18]{GT} to the equation (\ref{CMC t equ}) with the parameter $\hat{t}$, we get $u_{\hat{t}}\in C^{2,\alpha}(\bar{\Omega}\backslash\Gamma)\cap C^1(\bar{\Omega})$. So $\mathcal{O}_t\subset\mathcal{I}$, thus $\mathcal{I}$ is open. 
	
	For any sequence $\{t_k\}\subset\mathcal{I}$ with $t_k\rightarrow t_0$ as $k\rightarrow+\infty$, from Proposition \ref{C1 esti} and  Proposition \ref{Holder estimates}, $\{u_{t_k}\}$ is uniformly bounded in $C^{1,\alpha_0}(\bar{\Omega})$. So from the Arzelà--Ascoli theorem, up to a subsequence, there exists a function $u_{t_0}$ with $u_{t_k}\rightarrow u_{t_0}$ in $C^1(\bar{\Omega})$. And we have $$u_{t_0}=0\ \text{on}\ \bar\Sigma,\ \ \frac{D u_{t_0}}{\sqrt{1+|Du_{t_0}|^2}}\cdot \eta=t_0\beta\ \text{on}\ \bar T.$$
	
	From Lemma \ref{local 2,alpha}, we get for any $K\subset\subset\Omega\cup T$, $\{u_{t_k}\}$ is uniformly bounded in $C^{2,\alpha}(K)$. Besides, by \cite[Lemma 6.18]{GT} and \cite[Corollary 6.7]{GT}, for any $K\subset\subset\Omega\cup \Sigma$, $\{u_{t_k}\}$ is uniformly bounded in $C^{2,\alpha}(K)$. Therefore, passing to a subsequence again, we get $u_{t_k}\rightarrow u_{t_0}$ in $C^2(\bar{\Omega}\backslash\Gamma)$. Now we know $\mathrm{div}(\frac{Du_{t_0}}{\sqrt{1+|Du_{t_0}|^2}})=t_0nH\ \text{in}\ \Omega$, and $u_{t_0}\in \mathcal{I}$. So $\mathcal{I}$ is closed. 
	
	Since $0\in \mathcal{I}$, it follows immediately that $\mathcal{I}=[0,1]$. So for any domain $\Omega$ satisfying (\ref{Serrin Condition}) and (\ref{acute angle}) and any boundary value $\beta\in(-\cos\theta_0,0)$, there exists a solution $u\in C^2(\bar{\Omega}\backslash\Gamma)\cap C^1(\bar{\Omega})$ to (\ref{CMC equ}). The uniqueness comes from the maximum principle.
	
\end{proof}


\begin{bibdiv}
		\begin{biblist}
			\bibitem[ABR99]{ABR99}
Amandine Aftalion, J\'er\^ome Busca and Wolfgang Reichel,
\href{https://doi.org/10.57262/ade/1366030751}{\textit{Approximate radial symmetry for overdetermined boundary value problems}},
Adv. Differential Equations 4 (1999), 907--932.

			\bibitem[Alex58]{Alex58}
Alexander Danilovich Alexandrov,
\href{https://odysseus.prometeus.nsc.ru/science/schools/aleksad/biblio/page3.ssi}{\textit{Uniqueness theorems for surfaces in the large. V}},
Vestnik Leningrad. Univ. 13 (1958), no. 19, 5--8; English translation, Amer. Math. Soc. Transl. (2) 21 (1962), 412--416.

			\bibitem[Alex62]{Alex62}
Alexander Danilovich Alexandrov,
\href{https://doi.org/10.1007/BF02413056}{\textit{A characteristic property of spheres}},
Ann. Mat. Pura Appl. (4) 58 (1962), 303--315.

			\bib{AD07}{article}{
				author={Al\'ias, Luis J.},
				author={Dajczer, Marcos},
				title={\href{https://doi.org/10.1017/S0013091505001069}{Constant Mean Curvature Hypersurfaces in Warped Product Spaces}},
				journal={Proceedings of the Edinburgh Mathematical Society},
				volume={50},
				number={3},
				pages={511--526},
				year={2007},
				doi={10.1017/S0013091505001069},
				url={https://doi.org/10.1017/S0013091505001069},
			}

			\bibitem[BNST08b]{BNST08b}
Barbara Brandolini, Carlo Nitsch, Paolo Salani and Cristina Trombetti,
\href{https://doi.org/10.1016/j.jde.2008.06.010}{\textit{On the stability of the Serrin problem}},
J. Differential Equations 245 (2008), 1566--1583.

			\bibitem[BNST08c]{BNST08c}
Barbara Brandolini, Carlo Nitsch, Paolo Salani and Cristina Trombetti,
\href{https://lematematiche.dmi.unict.it/index.php/lematematiche/article/view/63}{\textit{A note on the Serrin problem in the plane}},
Le Matematiche 63 (2008), 83--92.

			\bib{CDXY}{article}{author={Chen, Jianhua},
				author={Deng, Haiyun},
				author={Xie, Haiqin},
				author={Yin, Jiabin},
			 title   = {\href{https://arxiv.org/abs/2506.01012}{Stability and Rigidity Results of Space-like
				Hypersurfaces in the Minkowski Space}},
			journal = {arXiv preprint arXiv:2506.01012},
			year    = {2025},
			eprint  = {2506.01012},
			}

			\bibitem[Cui22]{Cui22}
Qing Cui,
\href{https://doi.org/10.1090/proc/16050}{\textit{A note on an overdetermined problem for minimal surface equation}},
Proc. Amer. Math. Soc. 150 (2022), 5403--5409.

			\bib{DP19}{book}{
				author = {Damascelli, Lucio},
				author = {Pacella, Filomena},
				title = {\href{https://doi.org/10.1515/9783110538243}{Morse Index of Solutions of Nonlinear Elliptic Equations}},
				series = {De Gruyter Series in Nonlinear Analysis and Applications},
				volume = {30},
				publisher = {De Gruyter},
				address = {Berlin/Boston},
				date = {2019},
				doi = {10.1515/9783110538243},
			}

			\bib{EHR15}{article}{
				author = {Egert, Moritz},
				author = {Haller-Dintelmann, Robert},
				author = {Rehberg, Joachim},
				title = {\href{https://doi.org/10.1007/s11118-015-9463-8}{Hardy's inequality for functions vanishing on a part of the boundary}},
				journal = {Potential Analysis},
				volume = {43},
				number = {1},
				pages = {49--78},
				date = {2015},
				doi = {10.1007/s11118-015-9463-8},
			}

			\bib{EG}{book}{
					author = {Evans, Lawrence},
					author={Gariepy, Ronald},
					year = {2015},
					pages = {1-297},
					title = {\href{https://doi.org/10.1201/b18333}{Measure Theory and Fine Properties of Functions, Revised Edition}},
					isbn = {9780429161483},
					journal = {Measure Theory and Fine Properties of Functions, Revised Edition},
					doi = {10.1201/b18333}
			}

			\bibitem[Fin86]{Fin86}
Robert Finn,
\href{https://doi.org/10.1007/978-1-4613-8584-4}{\textit{Equilibrium capillary surfaces}},
Grundlehren Math. Wiss., vol. 284, Springer-Verlag, New York, 1986.

			\bibitem[Gau30]{Gau30}
Carl Friedrich Gauss,
\href{https://gdz.sub.uni-goettingen.de/download/pdf/PPN236006339/LOG_0008.pdf}{\textit{Principia generalia theoriae figurae fluidorum in statu aequilibrii}},
G\"ottingen, 1830; reprinted in Werke, Band V, 29--77, 1867.

			\bib{GH}{article}{author  = {Gilbarg, David}, author  ={H{\"o}rmander, Lars},
				title   = {\href{https://doi.org/10.1007/BF00249677}{Intermediate Schauder Estimates}},
				journal = {Archive for Rational Mechanics and Analysis},
				volume  = {74},
				year    = {1980},
				pages   = {297--318}
				}

			\bib{GT}{book}{
				author = {Gilbarg, David},
				author = {Trudinger, Neil S.},
				year = {2001},
				title = {\href{https://doi.org/10.1007/978-3-642-61798-0}{Elliptic Partial Differential Equations of Second Order}},
				series = {Classics in Mathematics},
				publisher = {Springer},
				isbn = {978-3-540-41160-4},
				doi = {10.1007/978-3-642-61798-0}
			}

			\bib{Gri}{book}{ author    = {Grisvard, Pierre},
				title     = {\href{https://books.google.com/books/about/Elliptic_Problems_in_Nonsmooth_Domains.html?id=A8VPAQAAIAAJ}{Elliptic Problems in Nonsmooth Domains}},
				series    = {Monographs and Studies in Mathematics},
				volume    = {24},
				publisher = {Pitman},
				address   = {Boston},
				year      = {1985}
				}

			\bib{Gromov-book}{book}{
				AUTHOR = {Gromov, Misha},
				TITLE = {\href{https://doi.org/10.1007/978-0-8176-4583-0}{Metric structures for {R}iemannian and non-{R}iemannian
					spaces}},
				SERIES = {Progress in Mathematics},
				VOLUME = {152},
				NOTE = {Based on the 1981 French original [ MR0682063 (85e:53051)],
					With appendices by M. Katz, P. Pansu and S. Semmes,
					Translated from the French by Sean Michael Bates},
				PUBLISHER = {Birkh\"auser Boston, Inc., Boston, MA},
				YEAR = {1999},
				PAGES = {xx+585},
				ISBN = {0-8176-3898-9},
			}

			\bib{GP}{book}{
					title={\href{https://books.google.com/books/about/Differential_Topology.html?id=FdRhAQAAQBAJ}{Differential Topology}},
					author={Guillemin, Victor},
					author={Pollack, Alan},
					year={2014},
					url={https://books.google.com/books/about/Differential_Topology.html?id=FdRhAQAAQBAJ}
			}

			\bib{GX19}{article}{author  = {Guo, Jinyu },
				author={Xia, Chao},
				title   = {\href{https://doi.org/10.1007/s00526-019-1603-3}{A Partially Overdetermined Problem in a Half Ball}},
				journal = {Calculus of Variations and Partial Differential Equations},
				volume  = {58},
				number  = {5},
				pages   = {Paper No. 160},
				year    = {2019},
				doi     = {10.1007/s00526-019-1603-3}}

			\bibitem[JLXZ24]{JLXZ24}
			Xiaohan Jia, Zheng Lu, Chao Xia, and Xuwen Zhang,
			\href{https://doi.org/10.1007/s00526-024-02733-5}{Rigidity and quantitative stability for partially
			overdetermined problems and capillary CMC hypersurfaces},
			Calc. Var. Partial Differential Equations \textbf{63}
			(2024), no. 5, Paper No. 125, 23 pp.,
			DOI 10.1007/s00526-024-02733-5.

			\bib{JWXZ23}{article}{author  ={Jia, Xiaohan},
				author={Wang, Guofang},
				author={Xia, Chao},
				author={Zhang, Xuwen},
				title   = {\href{https://doi.org/10.1007/s00205-023-01861-0}{Alexandrov's Theorem for Anisotropic Capillary
					Hypersurfaces in the Half-Space}},
				journal = {Archive for Rational Mechanics and Analysis},
				volume  = {247},
				number  = {2},
				pages   = {Paper No. 25},
				year    = {2023},
				doi     = {10.1007/s00205-023-01861-0}
				}

			\bibitem[JWXZ25]{JWXZ25}
Xiaohan Jia, Guofang Wang, Chao Xia and Xuwen Zhang,
\href{https://doi.org/10.2422/2036-2145.202212_001}{\textit{Heintze--Karcher inequality and capillary hypersurfaces in a wedge}},
Ann. Sc. Norm. Super. Pisa Cl. Sci. (5) 26 (2025), 2145--2176.

			\bibitem[JXZ23]{JXZ23}
			Xiaohan Jia, Chao Xia, and Xuwen Zhang,
			\href{https://doi.org/10.1007/s12220-023-01230-z}{A Heintze--Karcher-type inequality for hypersurfaces
			with capillary boundary},
			J. Geom. Anal. \textbf{33} (2023), no. 6,
			Paper No. 177, 19 pp.,
			DOI 10.1007/s12220-023-01230-z.

			\bibitem[Lai26]{Lai26}
Mijia Lai,
\href{https://arxiv.org/abs/2611.04132}{\textit{Overdetermined boundary problems for maximal graphs}},
arXiv preprint arXiv:2611.04132 (2026).

			\bib{AL}{article}{ISSN = {00029939, 10886826},
				URL = {https://doi.org/10.1090/S0002-9939-07-08913-7},
				author = {An Lê},
				journal = {Proceedings of the American Mathematical Society},
				number = {11},
				pages = {3553--3560},
				publisher = {American Mathematical Society},
				title = {\href{https://doi.org/10.1090/S0002-9939-07-08913-7}{On the Local Hölder Continuity of the Inverse of the p-Laplace Operator}},
				volume = {135},
				year = {2007}}

			\bib{Lee}{book}{
				author    = {Lee, John M.},
				title     = {\href{https://doi.org/10.1007/978-1-4419-9982-5}{Introduction to Smooth Manifolds}},
				edition   = {2},
				series    = {Graduate Texts in Mathematics},
				volume    = {218},
				publisher = {Springer},
				address   = {New York},
				year      = {2013},
				doi       = {10.1007/978-1-4419-9982-5}
			}

			\bibitem[LS25]{LS25}
Yuanyuan Lian and Pieralberto Sicbaldi,
\href{https://arxiv.org/abs/2503.14215}{\textit{Rigidity results for the capillary overdetermined problem}},
arXiv preprint arXiv:2503.14215 (2025).

			\bib{Lie86}{article}{
				author = {Lieberman, Gary M.},
				title = {\href{https://doi.org/10.1016/0022-247X(86)90314-8}{Mixed Boundary Value Problems for Elliptic and Parabolic Differential Equations of Second Order}},
				journal = {Journal of Mathematical Analysis and Applications},
				volume = {113},
				number = {2},
				pages = {422--440},
				year = {1986},
				doi = {10.1016/0022-247X(86)90314-8},
				url = {https://doi.org/10.1016/0022-247X(86)90314-8}
			}

			\bibitem[Lie88]{Lie88}
Gary M. Lieberman,
\href{https://doi.org/10.2140/pjm.1988.133.115}{\textit{H\"older continuity of the gradient at a corner for the capillary problem and related results}},
Pacific J. Math. 133 (1988), 115--135.

			\bib{Lie89}{article}{
				author = {Lieberman, Gary M.},
				title = {\href{https://doi.org/10.1016/0022-247X(89)90061-9}{Optimal H\"older Regularity for Mixed Boundary Value Problems}},
				journal = {Journal of Mathematical Analysis and Applications},
				volume = {143},
				number = {2},
				pages = {572--586},
				year = {1989},
				doi = {10.1016/0022-247X(89)90061-9},
				url = {https://doi.org/10.1016/0022-247X(89)90061-9}
			}

			\bib{Lieberman}{book}{
				author = {Lieberman, Gary M.},
				title = {\href{https://doi.org/10.1142/8679}{Oblique Derivative Problems for Elliptic Equations}},
				publisher = {World Scientific},
				address = {Singapore},
				year = {2013},
				isbn = {978-981-4452-32-8}
			}

			\bibitem[Lop14]{Lop14}
Rafael L\'opez,
\href{https://doi.org/10.1016/j.aim.2014.05.019}{\textit{Capillary surfaces with free boundary in a wedge}},
Adv. Math. 262 (2014), 476--483.

			\bibitem[MMY24]{MMY24}
Hui Ma, Jiaxu Ma and Mingxuan Yang,
\href{https://arxiv.org/abs/2403.19815v2}{\textit{Anisotropic capillary hypersurfaces in a wedge}},
arXiv preprint arXiv:2403.19815v2 (2024).

			\bibitem[Mag17]{Mag17}
Rolando Magnanini,
\href{https://doi.org/10.6092/issn.2240-2829/7800}{\textit{Alexandrov, Serrin, Weinberger, Reilly: Simmetry and stability by integral identities}},
Bruno Pini Math. Anal. Semin. 8 (2017), 121--141.

			\bib{MP19}{article}{ 	author={Magnanini, Rolando},
				author={Poggesi, Giorgio},
				title   = {\href{https://doi.org/10.1007/s11854-019-0058-y}{On the Stability for Alexandrov's Soap Bubble Theorem}},
				journal = {Journal d'Analyse Math{\'e}matique},
				volume  = {139},
				number  = {1},
				pages   = {179--205},
				year    = {2019},
				doi     = {10.1007/s11854-019-0058-y}}

			\bib{MP20a}{article}{author={Magnanini, Rolando},
					author={Poggesi, Giorgio},title   = {\href{https://doi.org/10.1007/s00526-019-1689-7}{Nearly Optimal Stability for Serrin's Problem
						and the Soap Bubble Theorem}},
					journal = {Calculus of Variations and Partial Differential Equations},
					volume  = {59},
					number  = {1},
					pages   = {Paper No. 35},
					year    = {2020},
					doi     = {10.1007/s00526-019-1689-7}}

			\bib{MP20b}{article}{author={Magnanini, Rolando},
					author={Poggesi, Giorgio},title   = {\href{https://doi.org/10.1512/iumj.2020.69.7925}{Serrin's Problem and Alexandrov's Soap Bubble Theorem:
						Enhanced Stability via Integral Identities}},
					journal = {Indiana University Mathematics Journal},
					volume  = {69},
					number  = {4},
					pages   = {1181--1205},
					year    = {2020},
					doi     = {10.1512/iumj.2020.69.7925}}

			\bib{MP24}{article}{
				author={Magnanini, Rolando},
				author={Poggesi, Giorgio},
				title     = {\href{https://doi.org/10.1007/s00526-023-02629-w}{Quantitative symmetry in a mixed Serrin-type problem for a constrained torsional rigidity}},
		        journal={Calculus of Variations and Partial Differential Equations},
			    year      = {2024}
			}

			\bibitem[McC97]{McC97}
John McCuan,
\href{https://arxiv.org/abs/math/9509220}{\textit{Symmetry via spherical reflection and spanning drops in a wedge}},
Pacific J. Math. 180 (1997), 291--323.

			\bib{Mil67}{article}{ author  = {Miller, Keith},
				title   = {\href{https://doi.org/10.1007/BF02412230}{Barriers on Cones for Uniformly Elliptic Operators}},
				journal = {Annali di Matematica Pura ed Applicata},
				volume  = {76},
				pages   = {93--105},
				year    = {1967}}

			\bibitem[PPR24]{PPR24}
Filomena Pacella, Giorgio Poggesi and Alberto Roncoroni,
\href{https://doi.org/10.1007/s00209-024-03555-z}{\textit{Optimal quantitative stability for a Serrin-type problem in convex cones}},
Math. Z. 307 (2024), Paper No. 79.

			\bibitem[PT20]{PT20}
			Filomena Pacella and Giulio Tralli,
			\newblock \href{https://doi.org/10.4171/RMI/1151}{Overdetermined problems and constant mean curvature surfaces in cones},
			\newblock \emph{Rev. Mat. Iberoam.} \textbf{36} (2020), no.~3, 841--867.

			\bibitem[Par05]{Par05}
Sung-Ho Park,
\href{https://doi.org/10.1007/s00208-005-0476-2}{\textit{Every ring type spanner in a wedge is spherical}},
Math. Ann. 332 (2005), 475--482.

			\bib{Pfe09}{article}{
				author  = {Pfeffer, Washek F.},
				title   = {\href{https://doi.org/10.32219/isms.69.3_341}{H{\"o}lder Conditions in the Divergence Theorem}},
				journal = {Scientiae Mathematicae Japonicae},
				volume  = {69},
				number  = {3},
				pages   = {341--352},
				year    = {2009},
				doi     = {10.32219/isms.69.3\_341}
			}

			\bib{Poh 65}{article}{
			
			author  = {Pohozaev, Stanislav Ivanovich},
			title   = {\href{https://www.mathnet.ru/eng/dan31757}{On the Eigenfunctions of the Equation
				$\Delta u+\lambda f(u)=0$}},
			journal = {Soviet Mathematics Doklady},
			volume  = {6},
			pages   = {1408--1411},
			year    = {1965}
			
			}

			\bib{PS86}{article}{ author  = {Pucci, Patrizia},
				author={Serrin, James},
				title   = {\href{https://iumj.org/article/3245/}{A General Variational Identity}},
				journal = {Indiana University Mathematics Journal},
				volume  = {35},
				number  = {3},
				pages   = {681--703},
				year    = {1986}}

			\bibitem[Pyo19]{Pyo19}
Juncheol Pyo,
\href{https://doi.org/10.2140/pjm.2019.299.489}{\textit{Rigidity theorems of hypersurfaces with free boundary in a wedge in a space form}},
Pacific J. Math. 299 (2019), 489--510.

			\bibitem[Rei77]{Rei77}
Robert C. Reilly,
\href{https://doi.org/10.1512/iumj.1977.26.26036}{\textit{Applications of the Hessian operator in a Riemannian manifold}},
Indiana Univ. Math. J. 26 (1977), 459--472.

			\bibitem[Ros87]{Ros87}
Antonio Ros,
\href{https://doi.org/10.4171/RMI/58}{\textit{Compact hypersurfaces with constant higher order mean curvatures}},
Rev. Mat. Iberoam. 3 (1987), 447--453.

			\bibitem[RS97]{RS97}
Antonio Ros and Rabah Souam,
\href{https://doi.org/10.2140/pjm.1997.178.345}{\textit{On stability of capillary surfaces in a ball}},
Pacific J. Math. 178 (1997), 345--361.

			\bib{Ser69}{article}{
				author  = {Serrin, James},
			title   = {\href{https://doi.org/10.1098/rsta.1969.0033}{The problem of Dirichlet for quasilinear elliptic
				differential equations with many independent variables}},
			journal = {Philosophical Transactions of the Royal Society
				of London. Series A, Mathematical and Physical Sciences},
			volume  = {264},
			pages   = {413--496},
			year    = {1969}
		}

			\bib{Ser71}{article}{
			author  = {Serrin, James},
			title   = {\href{https://doi.org/10.1007/BF00250468}{A Symmetry Problem in Potential Theory}},
			journal = {Archive for Rational Mechanics and Analysis},
			volume  = {43},
			pages   = {304--318},
			year    = {1971},
			doi     = {10.1007/BF00250468}
			
			}

			\bib{Spr07}{article}{ author  = {Spruck, Joel},
				title   = {\href{https://doi.org/10.4310/PAMQ.2007.v3.n3.a6}{Interior Gradient Estimates and Existence Theorems
					for Constant Mean Curvature Graphs in $M^n\times\mathbb{R}$}},
				journal = {Pure and Applied Mathematics Quarterly},
				volume  = {3},
				number  = {3},
				pages   = {785--800},
				year    = {2007},
				doi     = {10.4310/PAMQ.2007.v3.n3.a6}}

			\bibitem[Tang13]{Tang13}
			Chunquan Tang,
			\href{https://doi.org/10.31274/ETD-180810-3228}{\emph{Mixed boundary value problems for quasilinear elliptic equations}},
			Ph.D. thesis, Iowa State University, Ames, Iowa, 2013.

			\bib{Wei71}{article}{
			 author  = {Weinberger, Hans F.},
			title   = {\href{https://doi.org/10.1007/BF00250469}{Remark on the Preceding Paper of Serrin}},
			journal = {Archive for Rational Mechanics and Analysis},
			volume  = {43},
			pages   = {319--320},
			year    = {1971},
			doi     = {10.1007/BF00250469}
			}

			\bib{Wen80}{article}{author  = {Wente, Henry C.},
				title   = {\href{https://doi.org/10.2140/pjm.1980.88.387}{The Symmetry of Sessile and Pendent Drops}},
				journal = {Pacific Journal of Mathematics},
				volume  = {88},
				number  = {2},
				pages   = {387--397},
				year    = {1980},
				doi     = {10.2140/pjm.1980.88.387}}

			\bibitem[You05]{You05}
				Thomas Young,
				\href{https://doi.org/10.1098/rstl.1805.0005}{\textit{An essay on the cohesion of fluids}},
				Philosophical Transactions of the Royal Society of London
				95 (1805), 65--87,
				DOI: 10.1098/rstl.1805.0005.
		\end{biblist}
	\end{bibdiv}
\end{document}